\documentclass[11pt,reqno]{amsart}
\usepackage[T1]{fontenc}
\usepackage{lmodern}
\usepackage{amsmath,amssymb,mathtools,booktabs,array}
\usepackage[letterpaper,margin=1.12in,headheight=14pt,headsep=17pt]{geometry}
\usepackage{xcolor}
\definecolor{linkblue}{RGB}{20,64,102}
\usepackage[unicode,colorlinks=true,linkcolor=linkblue,citecolor=linkblue,urlcolor=linkblue]{hyperref}
\hypersetup{pdftitle={Positive tableau formulas for the Schur coefficients of modified Macdonald and vertical-strip LLT polynomials},
 pdfauthor={Ziyang Jiang, Naihuan Jing, Ning Liu},
 pdfsubject={Algebraic combinatorics and symmetric functions}}
\numberwithin{equation}{section}
\newtheorem{theorem}{Theorem}[section]
\newtheorem{lemma}[theorem]{Lemma}
\newtheorem{corollary}[theorem]{Corollary}
\newtheorem{proposition}[theorem]{Proposition}
\theoremstyle{definition}
\newtheorem{example}[theorem]{Example}

\newcommand{\Q}{\mathbb{Q}}
\newcommand{\F}{\mathcal{F}}
\newcommand{\T}{\mathcal{T}}
\newcommand{\E}{\mathcal{E}}
\newcommand{\HH}{\widetilde H}
\newcommand{\KK}{\widetilde K}
\newcommand{\Sym}{\mathfrak{S}}

\DeclareMathOperator{\SYT}{SYT}
\DeclareMathOperator{\Des}{Des}
\DeclareMathOperator{\Frob}{Frob}
\DeclareMathOperator{\Hom}{Hom}
\DeclareMathOperator{\Span}{span}
\DeclareMathOperator{\sgn}{sgn}

\newcommand{\fil}{\mathsf X}
\newcommand{\bfil}{\mathsf Y}
\newcommand{\hor}{\mathsf H}
\newcommand{\ver}{\mathsf V}
\newcommand{\gr}{\operatorname{gr}}
\newcommand{\museams}{\E_\mu}
\newcommand{\segrec}{R^{\circ}}

\newcommand{\xideg}{\deg_{\xi}}
\newcommand{\etadeg}{\deg_{\eta}}
\newcommand{\X}{\mathcal X}
\newcommand{\Y}{\mathcal Y}
\newcommand{\A}{\mathcal A}
\newcommand{\B}{\mathcal B}
\newcommand{\C}{\mathcal C}
\newcommand{\Hor}{\mathcal H}
\newcommand{\Ver}{\mathcal V}
\newcommand{\Z}{\mathbb Z}
\newcommand{\net}{\operatorname{net}}
\newcommand{\pr}{\mathbb P}
\newcommand{\ex}{\mathbb E}
\newcommand{\inv}{\operatorname{inv}}
\newcommand{\maj}{\operatorname{maj}}
\newcommand{\SSYT}{\operatorname{SSYT}}

\newcommand{\resp}[2]{[#1,#2]}
\DeclareMathOperator{\im}{im}

\newcommand{\para}[1]{\par\smallskip\noindent\emph{#1.}\enspace}
\allowdisplaybreaks[2]
\title[Tableau formulas for modified Macdonald and vertical-strip LLT polynomials]
 {Positive tableau formulas for the Schur coefficients of\\
  modified Macdonald and \mbox{vertical-strip LLT} polynomials}
\author{Ziyang Jiang}
\author{Naihuan Jing}
\address{Department of Mathematics, North Carolina State University,
  Raleigh, NC 27695, USA}
\email[Ziyang Jiang]{zjiang29@ncsu.edu}
\email[Naihuan Jing]{jing@ncsu.edu}

\author{Ning Liu}
\address{School of Mathematics, Hefei University of Technology,
  Hefei, Anhui 230009, China}
\email[Ning Liu]{mathliu123@outlook.com}


\begin{document}

\begin{abstract}
Macdonald asked how to assign the monomials of the
Macdonald--Kostka polynomial $K_{\lambda\mu}(q,t)$ to the
standard tableaux of shape $\lambda$. For $\lambda,\mu\vdash n$
we construct a permutation $\pi_\mu$ of $\SYT(\lambda)$ such that
\[
 K_{\lambda\mu}(q,t)=
 \sum_{T\in\SYT(\lambda)}q^{A_\mu(T)}t^{\,n(\mu)-A_{\mu'}(\pi_\mu T)}.
\]
Here $A_\mu$ is a weighted descent statistic and
$\pi_{\mu'}=\pi_\mu^{-1}$. We compare marked placements in the
rows and columns of $\mu$, without using the coefficients as input.
We give two proofs, one by degree filtrations on a finite orbit
and one by signed matchings.

A second correspondence preserves the entire descent set of a
filling and its inversion number. Summing with the descent weights
gives another Macdonald--Kostka formula, which recovers the hook
product tableau by tableau. Keeping the descent set fixed and
extracting the highest power of one letter gives the Schur
coefficients of LLT polynomials indexed by arbitrary tuples of
vertical strips. Each semistandard tableau of prescribed shape
and content contributes one power of $q$. Applied to the shuffle
theorem, the rule counts each Schur coefficient of $\nabla e_n$
in every bidegree by pairs consisting of a Dyck path and a tableau.
The comparisons used to assign the weights are global.
\end{abstract}
\maketitle

\section{Introduction}\label{sec:introduction}
\subsection{Two questions about tableau weights}
The charge formula of Lascoux and Sch\"utzenberger~\cite{LS,LS79}
expresses the Kostka--Foulkes polynomial $K_{\lambda\mu}(t)$
as a sum of powers of $t$, one for each semistandard tableau
of shape $\lambda$ and content $\mu$.\footnote{This formula settles
a conjecture of Foulkes~\cite{Fou74}. For a detailed account
see Butler~\cite{But94}. See also~\cite[\S7]{HHL}.}
What is the analogue of charge for the two-parameter Kostka polynomials?

For $\mu\vdash n$ let $J_\mu$ be the integral form of the Macdonald
polynomial. In plethystic notation, Macdonald's
definition~\cite[(6.9)]{Mac88} reads
\begin{equation}\label{eq:K}
 J_\mu[X/(1-t);q,t]
    =\sum_{\lambda\vdash n}K_{\lambda\mu}(q,t)s_\lambda[X].
\end{equation}
Macdonald~\cite[\S6]{Mac88} conjectured that
$K_{\lambda\mu}(q,t)\in\mathbb Z_{\ge0}[q,t]$. He observed that
\[
 K_{\lambda\mu}(0,t)=K_{\lambda\mu}(t)
 \qquad\text{and}\qquad K_{\lambda\mu}(1,1)=|\SYT(\lambda)|.
\]
Thus $\mu$, which prescribes the content in the charge formula,
disappears from the count at $(1,1)$. Macdonald asked for a natural
assignment of the monomials of $K_{\lambda\mu}(q,t)$, counted with
multiplicity, to the standard tableaux of shape
$\lambda$~\cite[\S6, p.~163, item~(3)]{Mac88}.
See also~\cite[Chapter~VI, \S8, p.~356]{Mac}.

Haiman~\cite[Theorem~3.2]{Hai} proved positivity using the geometry
of the Hilbert scheme of points in the plane. In the modified
normalization the coefficients are bigraded multiplicities in the
Garsia--Haiman module~\cite{GH}. As Zabrocki~\cite{Zab98} already
observed, positivity together with the value at $(1,1)$ implies the
existence of two statistics on standard tableaux. Indeed, one could
list all monomials with their multiplicities and assign them in
any order.

Our assignment compares marked placements in the rows and columns
of $\mu$. The specializations $t=1$ and $q=1$ prescribe the two
multisets of exponents separately. The placements tell us which
exponents to pair. Interchanging rows and columns inverts the pairing.

Let $G_{\boldsymbol\nu}(X;q)$ be the LLT polynomial of an ordered
tuple of vertical strips with $n$ cells in all. Each strip has at
most one cell in each row. List the nonempty column lengths
$\delta=\delta(\boldsymbol\nu)$ in component order, from right to
left within each strip. At $q=1$ the columns can be filled
independently. By the Pieri rule,
\[
 G_{\boldsymbol\nu}(X;1)=\prod_j e_{\delta_j}[X],
 \qquad [s_\lambda]G_{\boldsymbol\nu}(X;1)
           =|\SSYT(\lambda',\delta)|.
\]
Which power of $q$ should we assign to each semistandard tableau
of conjugate shape $\lambda'$ and content $\delta$?

To relate the two questions we retain the entire descent set in
the filling formula of Haglund, Haiman and Loehr~\cite[Theorem~2.2]{HHL}.
Summing with the descent weights gives a second Macdonald--Kostka
rule. Keeping a fixed descent set and deleting a first row of
maximal length gives the LLT rule and hence a Schur expansion
for each path in the shuffle theorem.

\subsection{The Macdonald--Kostka formula}\label{sec:rule}
The two statistics we use are most easily described
in the modified normalization
\[
 \KK_{\lambda\mu}(q,t)=t^{n(\mu)}K_{\lambda\mu}(q,t^{-1}),\qquad
 \HH_\mu[X;q,t]=\sum_{\lambda\vdash n}\KK_{\lambda\mu}(q,t)s_\lambda[X],
\]
where $n(\mu)=\sum_i(i-1)\mu_i$. We write $\mu'$ for the conjugate
partition.

Divide $1,\ldots,n$ into consecutive blocks of lengths
$\mu_1,\mu_2,\ldots$, and let $m_r=\mu_1+\cdots+\mu_r$, with $m_0=0$.
A descent of $T$ is an $i$ for which $i+1$ occurs in a lower row
than $i$. Weight a descent by its distance to the end of its block,
so that
\begin{equation}\label{eq:comaj}
 A_\mu(T)=\sum_{r=1}^{\ell(\mu)}
          \sum_{\substack{i\in\Des(T)\\m_{r-1}<i<m_r}}(m_r-i).
\end{equation}
Thus $A_\mu(T)$ is the sum of the comajor indices of the successive
blocks. Macdonald gave a tableau formula for $K_{\lambda\mu}(1,t)$
in~\cite[Chapter~VI, \S8, Example~7, pp.~364--365]{Mac}. In the
comajor form of Haglund~\cite[(2.25)--(2.26)]{Hag}, this formula
and its conjugate read
\begin{equation}\label{eq:marginals}
 \KK_{\lambda\mu}(q,1)=\sum_{T\in\SYT(\lambda)}q^{A_\mu(T)},\qquad
 \KK_{\lambda\mu}(1,t)=\sum_{T\in\SYT(\lambda)}t^{A_{\mu'}(T)}.
\end{equation}
For the first identity transpose the fillings in
$\HH_{\mu'}[X;1,q]$. Reverse a finite alphabet and apply RSK row
insertion~\cite[\S7.11]{Sta} to the word read across the rows of
$\mu$. Ascents become descents of the recording tableau. The
insertion tableaux of each shape $\lambda$ contribute $s_\lambda$,
unchanged by reversal. Use
$\HH_\mu[X;q,t]=\HH_{\mu'}[X;t,q]$~\cite[(4)]{HHL}.

Which term in the second sum should we pair with a given term
in the first? We use marked placements in the rows and columns
of $\mu$.

Write $w_i(T)$ for the row containing $i$ in $T$, numbering rows
from the top. Order the tableaux lexicographically by
$(A_\mu(T),w(T))$, where $w(T)=w_1(T)\cdots w_n(T)$.
For a filling $f$ of $\mu$ of content $\lambda$, place the numbers
of block $r$ bijectively in row $r$, requiring the cell receiving
$i$ to have color $w_i(T)$. For each $i$, choose $d_i$ cells
strictly to its left in that row, where $d_i$ is the number of
descents preceding $i$ in its block. Choices for different $i$ may
overlap. Let $R_T(f)$ count these marked placements. Define $C_U(f)$
by the same rule on the transposed filling with blocks of lengths
$\mu'_c$.

Compare two finite multisets of fillings of content $\lambda$.
For each $1\le j<\ell(\lambda)$ require that changing one $j+1$ to
$j$ in all possible ways gives the same multiset on both sides.
Let $T$ be the first tableau at which the total row counts differ,
and $U$ the first at which the total column counts differ, using
the order for $\mu'$ on the column side. Among comparisons with both
indices defined and $T$ fixed, take the \emph{last} possible $U$
in the column order and put $\pi_\mu T=U$.
Section~\ref{sec:witness} bounds the multiplicities needed for
this comparison. The rule uses no coefficients as input. The
word order resolves ties and can affect individual weights.
We give no polynomial-time bound and make no claim of a
$\#\mathrm{P}$ interpretation in the sense of Pak and
Robichaux~\cite{PR}.

\begin{theorem}[Tableau formula]\label{thm:main}
For every $\lambda,\mu\vdash n$ the rule above defines a permutation
$\pi_\mu$ of $\SYT(\lambda)$, with $\pi_{\mu'}=\pi_\mu^{-1}$. We have
\begin{equation}\label{eq:tableau-modified}
 \KK_{\lambda\mu}(q,t)=
 \sum_{T\in\SYT(\lambda)} q^{A_\mu(T)}t^{A_{\mu'}(\pi_\mu T)} .
\end{equation}
Equivalently, in Macdonald's original normalization,
\begin{equation}\label{eq:positive}
 K_{\lambda\mu}(q,t)=
 \sum_{T\in\SYT(\lambda)} q^{A_\mu(T)}t^{\,n(\mu)-A_{\mu'}(\pi_\mu T)} .
\end{equation}
\end{theorem}

Each block of length $d$ contributes at most $\binom d2$.
Thus $A_{\mu'}\le\sum_c\binom{\mu'_c}{2}=n(\mu)$, and both
exponents in~\eqref{eq:positive} are nonnegative.

\noindent\emph{Example.}
Suppose $\lambda=\mu=(2,1)$. The two tableaux $T_0,T_1$ have row
words $112,121$ and degrees $0,1$, respectively. Both $1+qt$ and
$q+t$ have the specializations in~\eqref{eq:marginals}. To decide
between them, write each filling in row order. All three fillings
recolor to $111$, and the counts are
\[
 \begin{array}{c@{\quad}rr@{\quad}rr}
 \toprule
 f & R_{T_0} & R_{T_1} & C_{T_0} & C_{T_1} \\ \midrule
 112 &2&0&0&1\\
 121 &0&1&2&0\\
 211 &0&0&0&0\\
 \bottomrule
 \end{array}
\]
Comparing $112$ with $211$ gives the first row index $T_0$ and
the last column index $T_1$. Hence $\pi_\mu$ interchanges the tableaux,
giving $\KK_{(2,1),(2,1)}=q+t$ and $K_{(2,1),(2,1)}=1+qt$.

For a positive integral filling $f$ of $\mu$, let $Q(f)$ and $I(f)$
be the major index and inversion number of its transpose in the
French diagram of $\mu'$~\cite[(13), (18)]{HHL}. The filling formula reads
\begin{equation}\label{eq:hhl}
 \HH_\mu[X;q,t]=\sum_f q^{Q(f)}t^{I(f)}X^f,\qquad
 X^f=\prod_{u\in\mu}X_{f(u)} .
\end{equation}
Write $\F_\alpha$ for the fillings of content $\alpha$ and
$\SSYT(\lambda,\alpha)$ for the semistandard tableaux of
shape $\lambda$ and content $\alpha$. Each term of
\eqref{eq:tableau-modified} accounts for a full Schur summand
in~\eqref{eq:hhl}.

\begin{theorem}[Weight-preserving correspondence]\label{thm:path}
For each content $\alpha$, the construction in
Section~\ref{sec:pathspec} gives, for any allowed choice of witnesses
and matchings, a bijection
\begin{equation}\label{eq:path}
 \F_\alpha\ \longleftrightarrow\
 \bigsqcup_{\lambda\vdash n}\SSYT(\lambda,\alpha)\times\SYT(\lambda),
 \qquad f\longleftrightarrow(P,T),
\end{equation}
such that
\[
        Q(f)=A_\mu(T),\qquad I(f)=A_{\mu'}(\pi_\mu T).
\]
\end{theorem}

\subsection{Keeping the descent set}
A weighted sum of descents loses the positions of the descents.
For the second rule we retain those positions. In the English
diagram of $\mu$ let
\[
 \museams=\{(r,c):1\le r\le\ell(\mu),\ 1\le c<\mu_r\},\qquad
 D(f)=\{(r,c)\in\museams:f_{r,c}<f_{r,c+1}\}.
\]
We call these positions descents because they are descents of the
transposed filling in the convention of~\cite{HHL}. Write
$D_\mu(T)=D(w(T))$, placing the letters of $w(T)$ in $\mu$ in row
order. Thus $A_\mu(T)=\sum_{(r,c)\in D_\mu(T)}(\mu_r-c)$.

Why change the pairing? Take $\lambda=(4,2)$ and $\mu=(3,3)$.
The row words $112112$ and $121211$ both give $A_\mu=2$. Their
descent sets are $\{(1,2),(2,2)\}$ and $\{(1,1)\}$, respectively.
For the first set $D$ the coefficient of $s_{(4,2)}$ in
$\sum_{D(f)=D}t^{I(f)}X^f$ is $1$. Restricting the sum in
\eqref{eq:tableau-modified} to this set and dropping $q^2$
gives $t$. See Section~\ref{sec:refinement}.

Cut each row of $\mu$ at the gaps in $D_\mu(T)$. Replace $R_T(f)$
by the indicator that $f$ and $w(T)$ have the same multiset of colors
in every resulting segment. Compare these indicators first by the
membership bits of $D_\mu(T)$ in row order, with $0<1$, and then
by $w(T)$. Keep the original column counts and their order. The same
first-difference rule now defines $\rho_\mu$. For $\sigma=\pi,\rho$ put
\[
 \beta_\sigma(T)=A_{\mu'}(\sigma_\mu T).
\]

\begin{theorem}[Descent-preserving correspondence]\label{thm:descentpath}
For all $\lambda,\mu\vdash n$, the map $\rho_\mu$ is a permutation
of $\SYT(\lambda)$. For each content $\alpha$ there is a second
bijection between the sets in~\eqref{eq:path}, given in
Section~\ref{sec:descentmatching}, under which
\[
 f\longleftrightarrow(P,T)\quad\Longrightarrow\quad
 D(f)=D_\mu(T),\qquad I(f)=\beta_\rho(T).
\]
In particular, for every $D\subseteq\museams$,
\[
 \mathcal G_{\mu,D}(X;t):=\sum_{D(f)=D}t^{I(f)}X^f
 =\sum_{\lambda\vdash n}s_\lambda[X]
    \sum_{\substack{T\in\SYT(\lambda)\\D_\mu(T)=D}}t^{\beta_\rho(T)}.
\]
\end{theorem}

For the two words above the column degrees are $1,0$ under
$\pi_\mu$ and $0,1$ under $\rho_\mu$. The two rules agree on
all tableaux with $A_\mu(T)=0$, but can differ even on hooks.

Weighting each descent $(r,c)$ by $q^{\mu_r-c}$ and summing over
$D$ gives~\eqref{eq:tableau-modified} with $\rho_\mu$ in place of
$\pi_\mu$. For a hook this recovers Macdonald's
product~\cite[\S6, item~(6)]{Mac88} tableau by tableau.

Let $\lambda=(n-k,1^k)$, $0\le k<n$, and $o=(1,1)$. Write $S(T)$
for the set of cells of $\mu$ occupied by letters other than $1$ in
$w(T)$. These letters are $2,\ldots,k+1$ in that order. Thus
$T\mapsto S(T)$ is a bijection onto the $k$-subsets of
$\mu\setminus\{o\}$.

\begin{theorem}[Hook weights]\label{thm:hook}
For every partition $\mu$ and every standard tableau $T$ of hook
shape $(n-k,1^k)$,
\[
 A_\mu(T)=\sum_{\substack{(r,c)\in S(T)\\c>1}}(\mu_r-c+1),\qquad
 \beta_\rho(T)=\sum_{(r,c)\in S(T)}(r-1).
\]
\end{theorem}

\subsection{Vertical strips and the shuffle theorem}
Now keep $D$ fixed. The letter immediately after a descent cannot
be the least letter. If every other position carries the least
letter, each string of consecutive descents gives one strictly
increasing column. We place the strings so as to recover the
attacks in the given tuple.

More precisely, given $\boldsymbol\nu$ with $n$ cells, we construct
a partition $\gamma$, a set $D\subseteq\E_\gamma$ and an integer
$\Delta$ such that, for $M=|\gamma|-n$,
\[
 [z^M]\mathcal G_{\gamma,D}(z,X;q)=q^\Delta G_{\boldsymbol\nu}(X;q).
\]
Here $z$ marks the least letter and $M$ is its largest possible
multiplicity. On the Schur side this extraction
deletes a first row of length $M$.

Let $\delta=\delta(\boldsymbol\nu)$ and let
$\A_\lambda(\delta)$ consist of the $T\in\SYT(\lambda)$ for which
$w(T)$, cut into successive blocks of lengths $\delta_1,\delta_2,\ldots$,
increases strictly within every block. Equivalently,
\[
 \A_\lambda(\delta)=
 \{(\operatorname{std}U)':U\in\SSYT(\lambda',\delta)\}.
\]

\begin{theorem}[Vertical strips]\label{thm:vstrips}
For every $\lambda\vdash n$ with $n>0$, the rule~\eqref{eq:vweight}
assigns a nonnegative integer
$\operatorname{wt}_{\boldsymbol\nu}(T)$ to each
$T\in\A_\lambda(\delta)$ and gives, in the inversion convention,
\[
 [s_\lambda]G_{\boldsymbol\nu}(X;q)
  =\sum_{T\in\A_\lambda(\delta)}q^{\operatorname{wt}_{\boldsymbol\nu}(T)}.
\]
For each content $\alpha$ there is a bijection from semistandard
fillings of $\boldsymbol\nu$ of content $\alpha$ to
\[
 \bigsqcup_{\lambda\vdash n}
       \SSYT(\lambda,\alpha)\times\A_\lambda(\delta).
\]
The inversion number of a filling sent to $(U,T)$ equals
$\operatorname{wt}_{\boldsymbol\nu}(T)$.
\end{theorem}

Schur positivity follows from Grojnowski and
Haiman~\cite[Corollary~6.9]{GroHai}. For vertical strips,
Alexandersson and Sulzgruber~\cite[\S6.1, Corollary~6.2]{ASvertical}
give a Schur expansion in powers of $q-1$ with Kostka numbers
as multiplicities. In our rule we insert $1$'s in
the row word, increasing its old letters by one, and apply
$\rho_\gamma$ for a larger diagram $\gamma$. The extra cells can
be chosen in several ways. Proposition~\ref{prop:vstable} shows
that the degree of each tableau is independent of this choice.

For a Dyck path $P$ of positive semilength $n$ above or on the diagonal,
read its vertical runs from right to left. Each run gives one column,
with a cell of content $x-y$ for each north step starting at $(x,y)$.
Let $\boldsymbol\nu(P)$ be the resulting tuple. Abbreviate its column
lengths and weight by $\delta(P)$ and $\operatorname{wt}_P$.

\begin{corollary}[Schur coefficients in the shuffle theorem]\label{cor:shuffle}
For $n\ge 1$, $\lambda\vdash n$ and $a,b\ge0$,
\[
 [t^a q^b s_\lambda]\,\nabla e_n
   =\#\{(P,T):\operatorname{area}(P)=a,\ T\in\A_\lambda(\delta(P)),
                            \ \operatorname{wt}_P(T)=b\}.
\]
\end{corollary}

Haglund~\cite[Open Problem~6.6]{Hag} asked for a combinatorial
interpretation with the path fixed. Proposition~\ref{prop:onepath}
gives such a rule. Summing over paths by the shuffle theorem of
Carlsson and Mellit~\cite{CMshuffle} gives the count asked for by
van Willigenburg~\cite[\S4.1(1)]{vW}. We can also prescribe the
contacts with the diagonal. The comparisons are again global.

\subsection{Two proofs of the Macdonald--Kostka formula}\label{sec:proofoutlines}
We prove Theorems~\ref{thm:main} and~\ref{thm:path} in two ways.
The first proof, which uses linear algebra, also leads to
Theorem~\ref{thm:descentpath}.

\subsubsection{The algebraic proof}
For the finite orbit of Garsia and Haiman~\cite[(1.6)--(1.7)]{GHorb},
give cell $(r,c)$ rational coordinates $(x_c,y_r)$, distinct
within each list. Let $M$ be the algebra of functions on bijective
labelings of $\mu$. Let $\fil_a,\bfil_b$ consist of functions
represented by polynomials of horizontal degree at most $a$,
respectively vertical degree at most $b$, in the coordinates
of the labels. The two bounds may be attained by different
representatives~\cite[Remark~3.1]{GHorb}. For $H_\alpha$ permuting labels within
successive blocks of sizes $\alpha_i$ we prove
\begin{equation}\label{eq:orbitcount}
 \dim(\fil_a\cap\bfil_b)^{H_\alpha}
   =\#\{f\in\F_\alpha: Q(f)\le a,\ I(f)\le b\}.
\end{equation}
This identity also follows from Garsia and
Haiman~\cite[Theorem~3.2 and (3.29)]{GHorb},
Haiman's $n!$ and character theorems~\cite{Hai}, and~\eqref{eq:hhl}.
We go directly from the orbit to the filling count. Let $\delta_k$
be the least total horizontal degree of a basis of
$M^{H_\alpha}/\bfil_{k-1}^{H_\alpha}$. For suitable coordinates
we find $\delta_k\le\sum_{f\in\F_\alpha,\,I(f)\ge k}Q(f)$.
Summing over $k\ge1$ gives the mixed moment $\sum_f Q(f)I(f)$
as an upper bound. Letting pairs of coordinates coalesce gives
the same lower bound. Thus each inequality is sharp.

At $x_c=c-1$, $y_r=r-1$ the marked counts give bases adapted
to the two filtrations on the multiplicity space for $\lambda$.
Their relative position gives $\pi_\mu$. Taking differences
in~\eqref{eq:orbitcount} and using~\eqref{eq:hhl} then
gives~\eqref{eq:tableau-modified}.

For $\rho_\mu$ we prove the analogue of~\eqref{eq:orbitcount}
for each initial segment of the order on descent sets. Taking
differences gives the coefficient formula of
Theorem~\ref{thm:descentpath}. One perfect matching gives the
correspondence.

\subsubsection{The signed matching proof}
Haglund, Haiman and Loehr~\cite[Introduction, item~(vii)]{HHL}
suggested that passing from the filling formula~\cite{Hag04} to
the Schur expansion might yield a combinatorial proof of positivity.
We follow this suggestion for the first pairing.

At each threshold $k\ge0$ a nonzero signed count supplies a
perfect matching between fillings with $I(f)\ge k$ and pairs
with $A_{\mu'}(\pi_\mu T)\ge k$. On each matched edge
$Q(f)\ge A_\mu(T)$. Equality of the totals forces equality on
each matched edge. From a filling with $I(f)=k$, follow the
matching at $k$ forward and
the one at $k+1$ backward, alternately. The path ends at a pair
of column degree $k$. Reversing the path gives the inverse.
Section~\ref{sec:deterministic} specifies deterministic choices.

Summing over the semistandard tableaux gives Theorem~\ref{thm:main}
from~\eqref{eq:hhl}. We can also derive~\eqref{eq:hhl} itself.
The correspondence gives symmetry in $X$ and
$\pi_{\mu'}=\pi_\mu^{-1}$ exchanges $q,t$ under conjugation.
Together with the involution of~\cite[Lemma~5.2]{HHL} these
give the triangular characterization of $\HH_\mu$, without
assuming LLT symmetry.

\subsection{Related work}

For special shapes of $\mu$, Stembridge~\cite{Ste94} treated
hooks, Fishel~\cite{Fis} and Zabrocki~\cite{Zab98} treated two
columns, and Lapointe and Morse~\cite{LM} gave tableau statistics
for two rows. See also Zabrocki~\cite{Zab} for $(3,2^a,1^b)$ and
$(4,2^a,1^b)$.

The fixed descent sets give ribbon LLT polynomials up to monomial
factors~\cite[Proposition~3.4]{HHL}. Their Schur positivity gives
Grojnowski and Haiman's proof of Macdonald
positivity~\cite[Corollaries~6.9--6.10]{GroHai}.
Gordon~\cite{Gor} used Ginzburg's work on the Harish-Chandra
$\mathcal D$-module~\cite{Gin}. For the $k$-Schur problem of
Lapointe, Lascoux and Morse~\cite{LLM} see Chen~\cite{Chen},
Bai, Guo, Su and Xiong~\cite[Theorem~C]{BGSX} and
Kato~\cite[Corollary~C]{Kato}, in their respective normalizations.

Several approaches to the Schur expansion start from Haglund's
formula. For $\mu_1\le3$ and $\mu_2\le2$, Roberts~\cite{Rob}
obtained a Schur expansion by dual equivalence and
Loehr~\cite{LoeRSK} gave a bijective proof using variants of RSK.
For two columns see~\cite[\S9]{HHL}
and~\cite[Corollary~5.4]{Ass08}. Blasiak~\cite{Blasiak} proved
Haglund's three-column conjecture by treating LLT polynomials
indexed by triples of skew shapes. Assaf~\cite{Assaf} treated
all $\mu$ with $\mu_2\le2$. Vetter~\cite[Theorem~4.1.2]{Vetter}
gave another tableau rule for $(a,2,1^b)$.

Assaf's preprint~\cite{AssPre} proposes a combinatorial proof of
LLT and Macdonald positivity using dual equivalence graphs.
The general criterion for Schur positivity appears
in~\cite{AssDE}, and transformations of locally Schur positive
graphs are studied in~\cite{AssII}. Corteel, Haglund, Mandelshtam,
Mason and Williams~\cite[p.~1 of the 2020 preprint]{CHMMW}
distinguish a combinatorial proof of positivity from a positive
formula for the coefficients. For the tableau question see
also~\cite[(2.21)]{Hag} and~\cite[\S5.2]{LOR}. Kim and Oh~\cite[Problem~1.1]{KO}
discuss the Schur coefficient problem and its relation to LLT
polynomials.

We learned of the work of Gu, Guo, Qiu, and Zhang~\cite{GGQZ} on December 21, 2026 after posting the first version of this paper on Hexagon on December 19, 2026. Their Theorem~1.11 also gives a positive
standard-tableau formula for the modified Macdonald--Kostka
polynomials for arbitrary partitions. Both approaches start from
the Haglund--Haiman--Loehr filling formula and yield a refinement by the full descent set, but they assign weights to tableaux
differently. We pair row and column statistics using marked
placements and give proofs via degree filtrations and signed
matchings. Gu et al. use Hecke modules to count odd fillings and
reindex the resulting sum by standard tableaux using cocharge.
Moreover, we use our descent-preserving
correspondence to obtain a positive tableau formula for the Schur
coefficients of LLT polynomials indexed by arbitrary tuples of
vertical strips (Theorem~\ref{thm:vstrips}). Applied to the shuffle theorem,
this gives a Schur expansion for each fixed Dyck path and a
positive formula for the Schur coefficients of $\nabla e_n$ in
all bidegrees (Proposition~\ref{prop:onepath} and Corollary~\ref{cor:shuffle}).

\subsection{Organization}
After Sections~\ref{sec:common} and~\ref{sec:mixed} one can follow
the algebraic proof in Sections~\ref{sec:two}--\ref{sec:paths}
or the signed matching proof in Appendices~\ref{sec:matching}
and~\ref{sec:integral}. Section~\ref{sec:refinement} gives the
descent refinement and Section~\ref{sec:hooks} treats hooks and
the Hall--Littlewood specialization. For the LLT formula one can pass from
Theorem~\ref{thm:refined} to Section~\ref{sec:strips}. The
bijection there also uses Section~\ref{sec:descentmatching}.
Section~\ref{sec:shuffle} applies the rule to the classical and
compositional shuffle theorems.

\section{First responses, marked counts and paths}\label{sec:common}

Use English diagrams, with rows numbered from the top and columns
from the left. We read the cells in row order and write
\[
 h=n(\mu')=\sum_r\binom{\mu_r}{2},\qquad
 v=n(\mu)=\sum_c\binom{\mu'_c}{2}.
\]
A content $\alpha=(\alpha_1,\ldots,\alpha_m)$ consists of nonnegative
integers summing to $n$. Identify each filling in $\F_\alpha$ with
its word in row order. Zero parts may be deleted by relabeling the
used colors in order. Semistandard tableaux have weakly increasing
rows and strictly increasing columns.

Write $f_{rc}$ for the entry in $(r,c)$ and $[P]$ for the indicator
of a condition. Set
\begin{align}
 \museams&=\{(r,c):1\le r\le\ell(\mu),\ 1\le c<\mu_r\},
 \qquad D(f)=\{(r,c)\in\museams:f_{rc}<f_{r,c+1}\},\notag\\
 Q(f)&=\sum_{(r,c)\in D(f)}(\mu_r-c),\label{eq:cuts}\\
 I(f)&=\sum_{i<j}\sum_{c=1}^{\mu_j}
 \bigl([f_{ic}>f_{jc}]+[f_{jc}>f_{i,c-1}]-[f_{ic}>f_{i,c-1}]\bigr),
 \qquad f_{i,0}=0. \label{eq:triple}
\end{align}
The last two terms cancel at $c=1$. To compare with~\eqref{eq:hhl},
send $(r,c)$ to row $c$ from the bottom and column $r$ of the French
diagram of $\mu'$. Then $Q=\maj$ and $I=\inv$ in the conventions
of Haglund, Haiman and Loehr~\cite[(13), (18)]{HHL}. For $c>1$ the
three terms in~\eqref{eq:triple} count same-row attacks, adjacent-row
attacks and the arm correction.

For $T\in\T_\lambda=\SYT(\lambda)$, divide the row word
$w(T)=w_1\cdots w_n$ into blocks of lengths $\mu_1,\mu_2,\ldots$.
Set $d_i=0$ at the beginning of each block and, within a block, put
\begin{equation}\label{eq:d}
 d_{i+1}=d_i+[w_i<w_{i+1}],\qquad
 A_\mu(T)=\sum_{i=1}^n d_i=Q(w(T)).
\end{equation}
Indeed, each ascent contributes one to every later $d_i$ in its
block, as in~\eqref{eq:comaj}. The same recurrence gives
$\sum_i d_i=Q(w)$ for any word $w$. Write
$B_\mu(T)=v-A_{\mu'}(\pi_\mu T)$. Then
$0\le A_\mu(T)\le h$ and $0\le B_\mu(T)\le v$.
Write $\prec_\mu$ for the increasing lexicographic order of
$(A_\mu(T),w(T))$. For the column counts we use $\prec_{\mu'}$,
recomputing both the block lengths and the order for $\mu'$.

\subsection{First responses}
For $1\le j<\ell(\lambda)$ and $f\in\F_\lambda$, let $E_j(f)$ be
the multiset obtained by changing a single $j+1$ to $j$ in all
possible ways. The same operation applies to any content with a
letter $j+1$.

A \emph{packet} $z$ is a finite signed multiset of words. We keep
only its net multiplicities $z(f)\in\Z$. A test $D$ gives an integer
number of signed choices $D(f)$ at each word. Its response is
$\resp{D}{z}=\sum_f D(f)z(f)$. Extend multiset-valued counts in
the same way. A packet is \emph{balanced} if $E_i(z)=0$ for all $i$.
A balanced packet is the difference of two multisets with the same
recoloring counts. For $z$ of content $\lambda$, let $r(z)$ and
$c(z)$ be the first tableau indices at which the responses to
$R_T$ and $C_U$, respectively, are nonzero. In this notation the
rule of Section~\ref{sec:rule} is
\begin{equation}\label{eq:max}
 \pi_\mu T=\max_{\prec_{\mu'}}\{c(z):z\text{ balanced},\ r(z)=T\}.
\end{equation}
Only packets with both first responses defined enter the maximum.
The bounds in~\eqref{eq:bound} and the algorithm in
Section~\ref{sec:deterministic} each give a finite rule.

To apply the next lemma to~\eqref{eq:max}, we must show that each list
detects every nonzero balanced packet and that each tableau occurs as
a first response. We verify these assertions in
Section~\ref{sec:records} and independently in Appendix~\ref{sec:matching}.

\begin{lemma}[First responses]\label{lem:first}
Let $D_1,\ldots,D_m$ and $E_1',\ldots,E_m'$ be two ordered lists of
tests on a family of packets closed under signed integer combinations.
Suppose that each list detects every nonzero packet and that each
index of either list occurs as a first response. With $r,c$ now
referring to these lists, the prescription $j(i)=\max_{r(z)=i}c(z)$
gives a permutation. Interchanging the lists gives its inverse.
\end{lemma}
\begin{proof}
Suppose $i<i'$ and maximizing packets $z,z'$ give the same $j$.
For $u=\resp{E_j'}{z'}z-\resp{E_j'}{z}z'$ we get
\[
 \resp{D_i}{u}=\resp{E_j'}{z'}\resp{D_i}{z}\ne0,\qquad
 r(u)=i,\qquad c(u)>j.
\]
This contradicts maximality. Thus both the forward and reverse maps
are permutations. The reverse maximum at $j(i)$ is at least $i$,
and summing over $i$ forces equality in each case.
\end{proof}

As a check on the normalization, the sole tableaux of shapes $(n)$
and $(1^n)$ have row words $1^n$ and $12\cdots n$, respectively.
Each permutation on a singleton is forced. The pairs of block
sums are $(0,0)$ and $(h,v)$, so~\eqref{eq:positive} reads
\[
 K_{(n),\mu}=t^v,\qquad K_{(1^n),\mu}=q^h .
\]
Both give $1$ when $n=1$.

\begin{example}\label{ex:three}
In the example following Theorem~\ref{thm:main}, the two balanced
packets for $\lambda=\mu=(2,1)$ can be taken to be
\[
 z_{T_0}=\{112\}-\{211\},\qquad z_{T_1}=\{121\}-\{211\}.
\]
The first gives $(r(z_{T_0}),c(z_{T_0}))=(T_0,T_1)$. If $r(z)=T_1$,
then $z(121)\ne0$, so $c(z)=T_0$. The second packet realizes this
pair of indices.
\end{example}

\begin{example}\label{ex:five}
For $\lambda=\mu=(3,2)$, we have $\mu'=(2,2,1)$ and $v=2$.
The two orders and the pairing can be read from the following table,
whose rows are ordered by $\prec_\mu$.
\[
\begin{array}{ccccc}
\toprule
 w(T)&A_\mu(T)&w(\pi_\mu T)&A_{\mu'}(\pi_\mu T)&q^{A_\mu(T)}t^{B_\mu(T)}\\
\midrule
 11122&0&12121&2&1\\
 11221&1&12112&1&qt\\
 11212&2&11122&1&q^2t\\
 12121&2&11221&0&q^2t^2\\
 12112&3&11212&0&q^3t^2\\
\bottomrule
\end{array}
\]
For the first row take $P=\{11122,22111\}$ and $Q=\{12121,21112\}$.
Their common recoloring multiset is $\{11112,11121,12111,21111\}$.
In the two prescribed orders the differences of row and column counts
are $(12,-2,0,-2,0)$ and $(0,0,0,0,1)$. Thus $P,Q$ realize the first
row of the table, since the last column test is the latest possible
one. Notice also that $11212$ and $12121$ have the same $A_\mu$ and
different $B_\mu$.
We check all five partners in Example~\ref{ex:fivecheck}.
\end{example}

\subsection{The column order}
Read columns from left to right, each from top to bottom. In column
one use the usual increasing order of colors. In a later column let
$z$ be the color on the left of the current cell. Read the colors
greater than $z$ in increasing order, then those at most $z$ in
increasing order. The contribution of the current cell to $I$ is
the number of remaining entries of this column strictly preceding
the chosen color, counted with multiplicity.
For an upper entry $u$ and a lower one $w$, the contribution is
$[u>w]+[w>z]-[u>z]$ with $z=0$ in column one. This proves
\eqref{eq:triple} including ties and gives $0\le I\le v$.

For example, take $\mu=\alpha=(2,2)$ and $f=2112$, with rows $21$
and $12$. The only ascent is in the second row, so $Q(f)=1$.
The first column contributes one to $I$. In the second column the
upper cell has left neighbor $2$, so $1$ precedes $2$ and this column
contributes zero. Thus $I(f)=1$ as well.

We use this order on colors to order the fillings. With respect to
the resulting order, the leading terms of the row tests and the
column tests in~\eqref{eq:lists} will form a single triangular array.
Order fillings first by their lists of column multisets from left
to right. Within each multiset list the colors in weakly decreasing
order and put the lexicographically larger list first. Within a
fixed list of multisets, at the first differing cell prefer the
earlier color in the order just defined. All choices determining
that order belong to the common prefix.

\subsection{Row and column tests}\label{sec:tests}
Fix $\alpha$ and write $W=\F_\alpha$, $N=|W|$. At column $c$
give each cell a set of $x_c$ labels, where the $x_c$ are distinct
nonnegative integers. A row test prescribes distinguishable particles
in each row, one per cell, each with a prescribed color and an
arbitrary nonnegative number of distinguishable marks. Place the
particles bijectively in their row on matching colors. Each mark
receives independently a label of the landing cell. The price is the
total number of marks. Keep all tests of price at most $h$, with a
fixed numbering of particles and marks, to form $\X$. Define $\Y$
similarly in columns, with $y_r$ labels in row $r$, distinct
nonnegative $y_r$, and prices at most $v$. The empty choice for
zero marks is always allowed. Our final sizes will be
\begin{equation}\label{eq:sizes}
 x_c=c-1,\qquad y_r=r-1 .
\end{equation}

Recall that $D(f)$ is the set of gaps at which $f$ has an ascent.
We write $D_f$ for the row test whose particle colors are the letters
of $f$ in row order and whose mark counts are the $d_i$
of~\eqref{eq:d}. Its price is $Q(f)$. At~\eqref{eq:sizes} each particle
chooses an ordered list of $d_i$ cells to its left, allowing
repetitions. The counts $R_T$ instead choose unordered subsets.
For instance, if $\mu=(3)$ and $w(T)=123$, then $(d_1,d_2,d_3)=(0,1,2)$.
On the target $123$ the last particle contributes $2^2$ to the first
count and $\binom22$ to the second. Thus $D_{123}(123)=4$ and
$R_T(123)=1$.

Let $B_f$ be the indicator prescribing the segment contents of $f$
with cuts at $D(f)$, and put
$\beta(f)=\prod_{J,j}m_j(J)!$, over the resulting segments $J$
and colors $j$ with multiplicities $m_j(J)$.

For the word $2112$ above, the marked particle in the second row
must land on the right at~\eqref{eq:sizes}. Thus $D_{2112}$ agrees
with $B_{2112}$, taking the value one on $1212$ and $2112$ and zero
elsewhere.

For $\mu=(n)$ and $\alpha=(1^n)$ the placement is unique on each
target. Write $\sigma=(f_n,\ldots,f_1)$. Let $\xi_i=x_c$ if the target cell containing
$i$ lies in column $c$. The test becomes the Garsia--Stanton descent monomial
\cite{Gar,GS}, with the convention of~\cite[(5.1)]{HRS},
\[
 D_f=\prod_{i=1}^n \xi_{f_i}^{d_i}
 =\prod_{i:\,f_i<f_{i+1}}\ \prod_{k=i+1}^n\xi_{f_k}
 =\prod_{j:\,\sigma_j>\sigma_{j+1}}
       (\xi_{\sigma_1}\cdots\xi_{\sigma_j}).
\]
Indeed an ascent at $i$ increases every later exponent by one,
and $j=n-i$ is the corresponding descent.

\begin{lemma}[Row tests]\label{lem:long}
At $x_c=l^c$ a label is a string of length $c$ on an alphabet of
size $l$. Maximize the total string length over all placements for
$D_f$ on all target words. The number of maximizing placements
on a target $g$, before writing the strings, is $\beta(f)B_f(g)$.
The word $f$ is first in this support in the column
order and last in ordinary row lexicographic order.
\end{lemma}
\begin{proof}
If two particles in a row have unequal numbers of marks, putting the
one with more marks farther to the right increases the total length.
Thus equal mark counts occupy the consecutive segments indicated.
In each segment the particles of a given color can be assigned to
their landing places in any order, giving the same positive factor
at every such target. Each segment of $f$ is weakly decreasing,
so $f$ is lexicographically largest in row order. In the first
column where a target differs from $f$, every changed entry becomes
smaller, since the preceding part of each segment agrees. Sorting
the column therefore decreases its multiset word.
\end{proof}

\begin{lemma}[Column tests]\label{lem:columns}
For distinct nonnegative integers $y_r$, each $g$ has a signed
union $G_g$ of column tests of price at most $I(g)$ which is
nonzero at $g$ and zero on all earlier targets. For distinct
rational $y_r$ the same assertion holds with rational linear
combinations of column tests.
\end{lemma}
\begin{proof}
Require the column multisets of $g$. In a column, at the step for
row $r$, consider each distinct color $j$ still available in $g$
that precedes $g_{r,c}$ in the cyclic list. For a target $f$ let
$A$ be the set of rows occupied by $j$ in that column of $f$, and
let $B$ be the rows above $r$ occupied by $j$ in the column of $g$.
Put $m=|A|-|B|$, the prescribed remaining multiplicity of $j$.
For this step and color make two successive choices.
\begin{itemize}
 \item Take a subset $U$ of $A$ and a multiset $V$ on $B$
 with $|U|+|V|\le m$, with sign $(-1)^{|U|}$.
 \item For every occurrence of $s$ in either choice take one of
 $y_s$ labels, and take a list of $m-|U|-|V|$ labels from row $r$.
\end{itemize}
Repeated occurrences in $V$ carry a list of labels in occurrence
order. When the preceding entries agree, $B\subseteq A$.
At the first $s\in B$ used on either side, move the subset occurrence
to the front of the multiset list at $s$ if present, or move the
first multiset occurrence to the subset otherwise. The label travels
with it. This sign reversal leaves exactly the count
\begin{equation}\label{eq:labels}
 \prod_{s\in A\setminus B}(y_r-y_s).
\end{equation}
It is nonzero at $g$. At a first disagreement going to an earlier
target, take $j$ to be the chosen color of that target. Then $r$
belongs to $A\setminus B$ and this factor vanishes.

Multiply the counts for all steps and all earlier colors. To
implement the product by column tests, place all distinguishable
particles of each required color in its column. Choose the subsets
on their particle indices, giving a mark to a selected particle
each time it is chosen. All choices on $B$ and at $r$ are fixed
external multiplicities. For a given placement the subsets correspond
bijectively to subsets of the actual positions. The extra factor
from all placements is just the product of the factorials of the
color multiplicities in the columns, independent of the target with
these column contents. Use the count including this factor for $G_g$.
The number of marks is at most the sum of the $m$'s, which is
exactly $I(g)$.
\end{proof}

The argument for $G_g$ works for any order on the remaining colors
determined by the fixed column contents and the prefix. The price
bound then uses the corresponding counts of earlier colors. There is a useful
algebraic reading of the same calculation. For the sets $A,B$
and integer $m$ in Lemma~\ref{lem:columns}, the signed sum for one
step, with $h_d$ denoting the complete symmetric polynomial, is
\begin{align}
 \sum_{a+b\le m}(-1)^a e_a(y_A)h_b(y_B)y_r^{m-a-b}
 &= [u^m]\frac{\prod_{s\in A}(1-y_su)}
                 {(1-y_ru)\prod_{s\in B}(1-y_su)}
  =\prod_{s\in A\setminus B}(y_r-y_s)\quad(B\subseteq A).
 \label{eq:colseries}
\end{align}
The coefficient formula holds for arbitrary $A,B$. Only the last
equality requires a correct prefix. The polynomial expression
extends the counts to arbitrary rational coordinates.

For later use form the lists
\begin{equation}\label{eq:lists}
 \mathcal L_k=(D_f:I(f)\ge k)\ \cup\ (G_g:I(g)<k),\qquad
 U_k=\sum_{I(f)\ge k}Q(f)\qquad(k\ge0).
\end{equation}
To count the choices of greatest total string length at $x_c=l^c$,
replace each $D_f$ by its leading coefficient $\beta(f)B_f$. The $G_g$ rows
are unchanged. With tests and targets in the same column order,
the resulting array is triangular, with nonzero diagonal entries
$\beta(f)$ for $I(f)\ge k$ and $G_g(g)$ for $I(g)<k$.

\subsection{The path construction}\label{sec:pathspec}
From now through the end of this section take~\eqref{eq:sizes}.
For the moment, suppose that in each shape we have chosen balanced
packets $z_T$ realizing the maxima in~\eqref{eq:max}, so that
$(r(z_T),c(z_T))=(T,\pi_\mu T)$. For $P\in\SSYT(\lambda,\alpha)$,
let $\mathcal R_P$ recolor the occurrences of each color $i$ by
the multiset in row $i$ of $P$, in every distinct way, preserving
the sign. Put
\begin{equation}\label{eq:Z}
 Z_{P,T}=\mathcal R_Pz_T,\qquad
 (a_{P,T},b_{P,T})=(A_\mu(T),A_{\mu'}(\pi_\mu T)).
\end{equation}
Put an edge from $f$ to $(P,T)$ precisely when
\begin{equation}\label{eq:graph}
 \resp{D_f}{Z_{P,T}}\ne0 .
\end{equation}
The edge test involves no equality of degrees. For each $k\ge0$ we
shall need a perfect matching $M_k$ in the graph restricted to
$I(f)\ge k$ and $b_{P,T}\ge k$. The empty graph on two empty sets has
the empty matching. Section~\ref{sec:paths} and
Appendix~\ref{sec:recolors} give independent proofs that these
matchings exist and that every such matching preserves the first degree.

\begin{lemma}[Alternating paths]\label{lem:paths}
Assume the matchings $M_k$ exist and every matched edge has
$Q(f)=a_{P,T}$. Then~\eqref{eq:path} is obtained as follows. For
$I(f)=k$ go forward along $M_k$. If the pair has $b=k$, stop.
Otherwise go back along $M_{k+1}$ and repeat.
\end{lemma}
\begin{proof}
In the union of $M_k$ directed forward and $M_{k+1}$ directed
backward, each vertex strictly above the threshold has indegree
and outdegree one. At the threshold each filling is a source and
each pair is a sink. The path from a source cannot enter a cycle,
since that would require a second incoming edge or an incoming
edge at the source. Finiteness forces it to end at a sink.
Reversing all arrows gives the inverse. The first degree is
constant on the path, and both endpoints have second degree $k$.
Taking all $k$ proves~\eqref{eq:path}.
\end{proof}

The next observation will allow us to transfer the vanishing of
low-price tests from $z_T$ to $Z_{P,T}$ in Proposition~\ref{prop:certificate}.
\begin{lemma}[Recoloring a test]\label{lem:pull}
Pulling a row or column test back through $\mathcal R_P$ gives a
sum of tests of the same direction and price on $\F_\lambda$.
\end{lemma}
\begin{proof}
Pull a row test on $\F_\alpha$ back through $\mathcal R_P$.
Assign old colors to its distinguishable particles so that for
each old color $i$ the prescribed new colors on those particles
give precisely row $i$ of $P$. For each such assignment we have
a row test on $\F_\lambda$ of the same price, with the same
marks. Placing its particles recovers exactly one recoloring
and the tested placement, and conversely.
For a column test, assign old colors to all the particles subject
to the same global condition, and place them within their columns.
\end{proof}

\subsection{Balanced packets and column permutations}\label{sec:ballot}
Fix a partition $\lambda$ and write $m=|\T_\lambda|$. For
$S\in\T_\lambda$ let
\begin{equation}\label{eq:polyt}
 p_S=\sum_{\tau\in\operatorname{Col}(S)}
             \sgn(\tau)\,\tau w(S),
\end{equation}
where the group permutes word positions belonging to each column
of $S$. Its smallest word is $w(S)$, of multiplicity one. Each
$p_S$ is balanced. In a recoloring $i+1\mapsto i$ the original
column also contains $i$. Interchanging their positions and changing
the other occurrence gives the same result with opposite sign.

\begin{lemma}[Ballot words]\label{lem:ballot}
Every balanced packet of content $\lambda$ is uniquely a signed
integer combination of the $p_S$.
\end{lemma}
\begin{proof}
Take the lexicographically smallest word $w$ of nonzero multiplicity.
Fix the positions and values of all colors except $i,i+1$ as in $w$.
Call the two remaining colors small and large, and let $k$ be
the number of large letters. Prescribing that any $d<k$ specified
positions be large gives net zero. Indeed apply the change $E_i$
exactly $k-d$ times and keep the word with just the specified
large positions. Each original word counted occurs $(k-d)!$ times.
By inclusion-exclusion the net is still zero for a mixed
prescription of fewer than $k$ small or large positions.

If a prefix of $w$ contains $a$ small and $b>a$ large letters,
prescribe its $a$ small positions and all $k-b$ large positions
outside the prefix. Any different word meeting the prescription
has an extra small letter in the prefix and is earlier than $w$.
This contradicts zero net. Hence $w$ is ballot, so it is $w(S)$
for a unique standard tableau, constructed by appending entry $j$
to row $w_j$. Subtract its multiplicity times $p_S$ and continue.
The first word increases at every step, and distinct first words
give uniqueness.
\end{proof}

We shall need the total degree of the marked row counts, both in
Section~\ref{sec:markeddegree} and in Appendix~\ref{sec:packets}.
If $g=\#\{T\in\T_\lambda:w_1(T)<w_2(T)\}$ for $n>1$, and $g=0$
for $n=1$, then
\begin{equation}\label{eq:g}
 \#\{T:w_i(T)<w_{i+1}(T)\}=g,\qquad
 \sum_T A_\mu(T)=hg .
\end{equation}
For $n>1$, the inequality $w_i(T)<w_{i+1}(T)$ means that $i$ is
a descent of $T$. The first equality follows from
Stanley~\cite[Proposition~7.19.9]{Sta}. For a bijective proof see
\cite[Exercise~7.90(b)]{Sta} and the Bender--Knuth
involutions~\cite{BK}. Summing over the gaps within the rows gives
\[
 \sum_T A_\mu(T)
   =g\sum_r\sum_{c=1}^{\mu_r-1}(\mu_r-c)
   =g\sum_r\binom{\mu_r}{2}=hg .
\]

The following triangularity will give a nonzero signed count for
the recolored packets in the proof of Lemma~\ref{lem:Recolor}.
\begin{lemma}[A triangular array of recolorings]\label{lem:recoltri}
Fix $T_0\in\T_\lambda$. For each $Q\in\SSYT(\lambda,\alpha)$ let
$f_Q$ be the word obtained by using the entries of $T_0$ to index
the cells of $Q$. With semistandard tableaux ordered by their
row-by-row readings, one has
\[
 (\mathcal R_Pp_{T_0})(f_Q)=0\quad(P<Q),\qquad
 (\mathcal R_Qp_{T_0})(f_Q)=1 .
\]
\end{lemma}
\begin{proof}
A contribution to $f_Q$ requires a permutation within each column
of $Q$ giving the row multisets of $P$. In the topmost changed row,
every changed entry increases by strictness in columns. Sorting that
row therefore increases it lexicographically. Only the identity
can contribute at equality, with sign $+1$.
\end{proof}

\section{The mixed moment of the filling statistics}\label{sec:mixed}

The row test $D_f$ occurs in precisely $I(f)$ of the lists $\mathcal L_k$
with $k\ge1$. Thus the total price of the row tests in these lists is
\[
 \sum_{k\ge1}U_k
   =\sum_{k\ge1}\ \sum_{I(f)\ge k}Q(f)
   =\sum_{f\in\F_\alpha}Q(f)I(f).
\]
We compute this sum in a form that will allow us to compare it with
the local contributions of pairs of swaps.

Choose a uniformly random word of content $\alpha$ and write
$N=|\F_\alpha|$. Let $x,y,z,w$ denote the colors at distinct specified
positions. Set unavailable probabilities equal to zero. We use
\begin{align*}
 s&=\pr(x>y), & r&=\pr(x>y>z), &p&=\pr(x>y,\ z>w),\\
 u&=\pr(x>y,\ x>z), & u'&=\pr(x<y,\ x<z).
\end{align*}
By exchangeability, $\ex Q=hs$ and $\ex I=vs$, since the last
two expectations in~\eqref{eq:triple} cancel. For $n\ge3$,
\begin{equation}\label{eq:uu}
 u+u'=s+r,
\end{equation}
as conditioning on one, two or three different colors gives,
respectively, $0,1/3,2/3$ on both sides.

\begin{lemma}[Mixed moment of the fillings]\label{lem:overlap}
With $m=\mu_i,\ k=\mu_j$ in each summand,
\begin{equation}\label{eq:psi}
 \frac1N\sum_{f\in\F_\alpha}Q(f)I(f)=\ex(QI)
 =hvp+\sum_{i<j}\left(k(m-k)(r-p)+\binom{k}{2}(s+4r-5p)\right).
\end{equation}
\end{lemma}
\begin{proof}
If $hv=0$ the claim is immediate. Otherwise $n\ge3$. Fix $i<j$
and denote the entries of the two rows by $a_1,\ldots,a_m$ and
$b_1,\ldots,b_k$. Use the local notation
\begin{align*}
 D_c&=[a_c>b_c],& E_c&=[b_c>a_{c-1}],&
 U_l&=[a_{l+1}>a_l],& W_l&=[b_{l+1}>b_l].
\end{align*}
In~\eqref{eq:triple} these rows contribute
$I_{ij}=\sum_{c=1}^k D_c+\sum_{c=2}^k(E_c-U_{c-1})$.
For a comparison $Z$ in a third row,
$\ex(ZI_{ij})=kp+(k-1)(p-p)=kp$. Start with this value for
$U_l,W_l$ too. Every overlapping comparison contributes its actual
product expectation minus $p$, with the sign it has in $I_{ij}$.

Here is the full list of overlaps. The fourth column gives the
means of the products before applying the signs in the third.
\[
\begin{array}{ccll}
\toprule
 Z & \text{condition} &\text{terms of } I_{ij}&
                  \text{unsigned means}\\ \midrule
 U_l &l\le k &D_l&r\\
     &2\le l\le k&-U_{l-1}&r\\
     &l<k&D_{l+1},\, E_{l+1},\, -U_l&u,\,u',\,s\\
     &l+2\le k&E_{l+2},\, -U_{l+1}&r,\,r\\ \midrule
 W_l &l<k &D_l,\,D_{l+1},\,E_{l+1}&u',\,r,\,u\\
     &2\le l<k&E_l&r\\
\bottomrule
\end{array}
\]
For instance $U_lD_l$ requires $a_{l+1}>a_l>b_l$, whereas
$U_lD_{l+1}$ requires $a_{l+1}>\max(a_l,b_{l+1})$ and
$U_l E_{l+1}$ requires $\min(a_{l+1},b_{l+1})>a_l$.
These cases give $r,u,u'$ respectively. An overlapping pair of
identical comparisons gives $s$. Subtracting the baseline with
the indicated signs gives
\begin{align*}
 \ex(U_l I_{ij})-kp
   &=(r-p)([l\le k]-[2\le l\le k])\\
   &\quad+\bigl((u-p)+(u'-p)-(s-p)\bigr)[l<k]
          +(r-r)[l+2\le k]\\
   &=(r-p)([l=1]+[l<k]),\qquad 1\le l<m,\\
 \ex(W_l I_{ij})-kp
   &=u'+r+u-3p+(r-p)[l\ge2]\\
   &=s+3r-4p-(r-p)[l=1],\qquad 1\le l<k.
\end{align*}
Here we used~\eqref{eq:uu}. With the respective weights $m-l,k-l$
the total correction for this row pair becomes
\begin{align*}
 \ex(QI_{ij})-hkp
 &= (r-p)\left(m-1+\sum_{l=1}^{k-1}(m-l)-(k-1)\right)
       +(s+3r-4p)\binom{k}{2}\\
 &= (r-p)\left(km-k-\binom{k}{2}\right)
       +(s+3r-4p)\binom{k}{2}\\
 &= k(m-k)(r-p)+\binom{k}{2}(s+4r-5p).
\end{align*}
This includes $k=1$. Summing over $i<j$ gives~\eqref{eq:psi},
since $\sum_{i<j}\mu_j=v$.
\end{proof}

\subsection{Corners and squares}\label{sec:corners}
\begin{figure}[ht]
\centering
\setlength{\unitlength}{1pt}
\begin{picture}(318,80)
\put(44,62){\line(1,0){54}}
\put(44,62){\line(0,-1){34}}
\put(44,62){\circle*{4}}\put(98,62){\circle*{4}}
\put(44,28){\circle*{4}}
\put(34,68){\makebox(20,10){$c$}}\put(88,68){\makebox(20,10){$e$}}
\put(23,57){\makebox(12,10){$i$}}\put(23,23){\makebox(12,10){$j$}}
\put(4,1){\makebox(132,13){\small Corner, one edge pair}}
\put(216,62){\line(1,0){54}}\put(216,28){\line(1,0){54}}
\put(216,62){\line(0,-1){34}}\put(270,62){\line(0,-1){34}}
\put(216,62){\circle*{4}}\put(270,62){\circle*{4}}
\put(216,28){\circle*{4}}\put(270,28){\circle*{4}}
\put(206,68){\makebox(20,10){$c$}}\put(260,68){\makebox(20,10){$e$}}
\put(195,57){\makebox(12,10){$i$}}\put(195,23){\makebox(12,10){$j$}}
\put(170,1){\makebox(146,13){\small Square, four edge pairs}}
\end{picture}
\caption{Each edge represents a swap. The rows and columns need not be adjacent.}
\label{fig:local}
\end{figure}
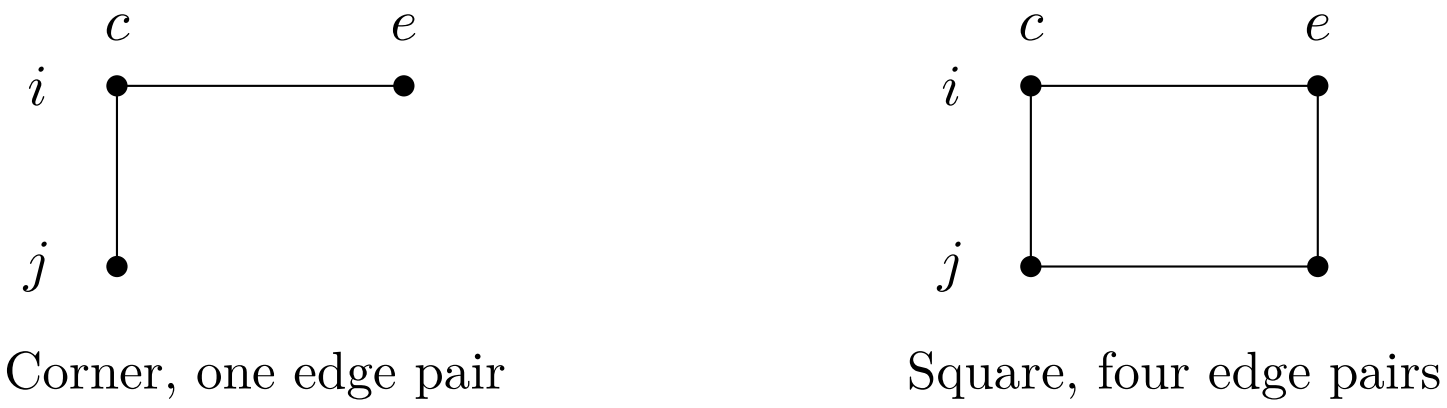

For $c<e$ join the cells of columns $c,e$ in every common row.
For $i<j$ join the cells of rows $i,j$ in every common column.
A cell incident to both kinds of edge is in the chosen two rows
and columns. The partition property leaves just the two possible
mixed components in Figure~\ref{fig:local}. The remaining components
are single edges or isolated cells.

To interpret~\eqref{eq:psi}, start with $p$ for each of the $hv$
pairs of a horizontal and a vertical edge. In rows of lengths
$m\ge k$ there are $k(m-k)$ corners, given by $c\le k<e\le m$,
and $\binom{k}{2}$ squares, given by $c<e\le k$. The corrections
in~\eqref{eq:psi} replace $p$ by $r$ in a corner and $4p$ by
$s+4r-p$ in a square.

Fix the color multiset of a square. Until we average over these
multisets, $s,r,p$ denote the corresponding conditional probabilities.
Let $N_0$ count arrangements, $d_0$ possible top-row multisets,
$d_2$ those for which neither row has a repetition, and $R$ the
number of complementary classes of top-row multisets minus one.
Let $\delta$ indicate four distinct colors. If the multiplicities
are $a=(a_1,\ldots,a_l)$, the counts are
\begin{align*}
 N_0&=\frac{4!}{\prod_j a_j!},&
 d_0&=[z^2]\prod_j(1+z+\cdots+z^{a_j}),\\
 d_2&=[z^2]\prod_j
           \left(\sum_{\substack{0\le i\le1\\0\le a_j-i\le1}}z^i\right),&
 R&=\tfrac12\bigl(d_0+[\text{all }a_j\text{ even}]\bigr)-1,\\
 s&=\frac{e_2(a)}{4\cdot3},&
 r&=\frac{e_3(a)}{4\cdot3\cdot2},\qquad p=\frac{d_2}{N_0}.
\end{align*}
The exponents chosen in the two products specify the top row.
Complementation fixes one choice exactly when all multiplicities
are even. For a prescribed decreasing pair or triple, choose distinct
colors and then one occurrence of each, in the forced order. This
gives the elementary symmetric polynomials $e_2,e_3$. For two
disjoint decreasing pairs, place each row in its forced order.
Put $L_\square=N_0-2d_0+1+2(d_2-R)+\delta$.
\begin{equation}\label{eq:table}
\begin{array}{crrrrrrrr}
\toprule
 \text{type}&N_0&d_0&d_2&R&L_\square&N_0s&N_0r&N_0p\\
\midrule
 4    &1 &1&0&0&0 &0 &0&0\\
 31   &4 &2&0&0&1 &1 &0&0\\
 22   &6 &3&1&1&1 &2 &0&1\\
 211  &12&4&2&1&7 &5 &1&2\\
 1111 &24&6&6&2&22&12&4&6\\
\bottomrule
\end{array}
\end{equation}
For example, type $211$ gives $d_0=[z^2](1+z+z^2)(1+z)^2=4$,
$d_2=[z^2]z(1+z)^2=2$ and $R=1$. Thus
$L_\square=12-8+1+2(2-1)=7=5+4\cdot1-2$.
Every row gives $L_\square=N_0(s+4r-p)$.

For $\mu=\alpha=(2,2)$ the entire diagram is a square of type $22$.
Here $s=1/3$, $r=0$ and $p=1/6$, so $6(s+4r-p)=1$. Indeed, $2112$
is the only word of this content for which $Q(f)I(f)$ is nonzero.

We shall meet the same corners and squares twice, in the proof of
Lemma~\ref{lem:swap} and again in the proof of Lemma~\ref{lem:signedlocal}.
In both arguments we average over the component multisets, weighted by
the number of fillings, to obtain a lower bound for the sum of the
minimum costs.

\section{Degrees on a quotient and collisions of coordinates}\label{sec:two}

Put $G=\Sym_n$. Let $\Omega$ be the set of bijections
$\sigma:\mu\to[n]$ and let $M=\Q^\Omega$, with $G$ permuting labels.
Give $(r,c)$ coordinates $(x_c,y_r)$, distinct within each of the
two lists of rational numbers. Write $\xi_i,\eta_i$ for the
coordinates of the cell labeled $i$. On $M$ put
\begin{align}
 \fil_a&=\{p|_\Omega:\xideg p\le a\},&
 \bfil_b&=\{p|_\Omega:\etadeg p\le b\},
 \quad p\in\Q[\xi,\eta],\label{eq:filtrations}\\
 \gr_{ab}(F,F')&=
 \frac{F_a\cap F'_b}
 {(F_{a-1}\cap F'_b)+(F_a\cap F'_{b-1})}.\label{eq:graded}
\end{align}
All degree indices are integral. Here $F,F'$ are increasing filtrations,
zero in negative degrees.
Each bound in~\eqref{eq:filtrations} is on the total degree in the
specified variables and leaves the other degree unrestricted.
Both filtrations exhaust $M$, since the pairs of coordinates separate
the cells and one can interpolate on the finite set of labelings.

For a content $\alpha=(\alpha_1,\ldots,\alpha_m)$ of nonnegative
integers summing to $n$, color consecutive blocks of
$\alpha_i$ labels by $i$. Write $H_\alpha$ for the subgroup
permuting the labels of each color. Thus $M^{H_\alpha}=\Q^{\F_\alpha}$,
where $\F_\alpha$ consists of fillings of $\mu$ of content $\alpha$.

For the orbit construction see also~\cite[\S4.1, (76)]{HaiSurvey}
and Chou~\cite[\S3.1]{Chou}. Chou constructs monomial bases
in the top $t$-degree of the Garsia--Haiman module.

The orbit and the associated bigraded algebra are those of Garsia
and Haiman~\cite[(1.6)--(1.7), (3.24)]{GHorb}, with the two coordinate
lists interchanged. In their notation
$\bigoplus_{a,b}\gr_{ab}(\fil,\bfil)=\operatorname{bigr}R_J$
up to this exchange.

For $x_c=c-1$ and $y_r=r-1$, the two lists of coordinates are the
diagonals of the semisimple pair in~\cite[\S5, before (5.10)]{GinPairs}.
After extension of scalars the intersection of the two filtrations
on this grid is Ginzburg's $F^{\max}_{a,b}$ on the orbit algebra
in type~$A$~\cite[\S\S1.7, 7.1--7.2]{Gin}.

\subsection{Functions on a fiber}
Fix a content $\alpha$. Write $M_\alpha=M^{H_\alpha}=\Q^{\F_\alpha}$
and use the filtration symbols also for their restrictions to $M_\alpha$.
Throughout the linear proof a mark landing in column $c$ contributes
a factor $x_c$ and a vertical mark in row $r$ contributes $y_r$.
This extends the particle tests to rational coordinates.

\begin{lemma}[Generators on fibers]\label{lem:fiber}
On $M_\alpha$, the steps $\fil_a,\bfil_b$ are spanned by the row
and column particle tests of prices at most $a,b$, respectively.
In this statement one may initially allow arbitrary prices.
The row filtration is independent of the vertical coordinates and
the column filtration is independent of the horizontal coordinates.
\end{lemma}
\begin{proof}
Prescribe a row $r_i$ for each label $i$, using row $r$ exactly
$\mu_r$ times. Denote the resulting fiber by $\Omega_{\mathbf r}$.
For $\sum_i k_i\le a$ we have
\begin{align*}
 \mathbf1_{\Omega_{\mathbf r}}
 &=\prod_{i=1}^n\prod_{s\ne r_i}\frac{\eta_i-y_s}{y_{r_i}-y_s},\\
 \sum_{\tau\in H_\alpha}
    \Bigl(\mathbf1_{\Omega_{\mathbf r}}\prod_i\xi_i^{k_i}\Bigr)
                       (\tau\sigma)
 &=\sum_{\text{placements on }f}\ \prod_i x_{c(i)}^{k_i}.
\end{align*}
Here $f$ is the color word of $\sigma$. In the last sum particle
$i$ has the color of label $i$, belongs to row $r_i$, carries $k_i$
marks, and lands in column $c(i)$. Each such placement yields a
unique labeling of the word, hence a unique $\tau\in H_\alpha$.
The first line has horizontal degree zero. On each fiber the
$\eta_i$ are constant, so the restricted monomials span the
horizontal step. Summing over the group gives the asserted
generators, and every row test arises in this way. Transposition gives the column
version. The indicators of the fibers used here are fixed functions
as the coordinates in the other direction vary.
\end{proof}

\subsection{Two flags and a mixed moment}
We seek bounds for the dimensions of intersections of two
filtrations. At fixed marginals the mixed moment below counts each
intersection dimension with coefficient one, as we shall see
in~\eqref{eq:moment}. Its expression in terms of quotients allows us
to estimate it by a determinant.
Let $F,F'$ be exhaustive increasing filtrations of a finite-dimensional
space $W$ with zero negative steps. For a quotient $P$ of $W$ put
\begin{align}
 d(F;P)&=\sum_{a\ge0}(\dim P-\dim\im(F_a\to P)),\notag\\
 m_{ab}&=\dim\gr_{ab}(F,F'),\qquad
 \mathcal I(F,F')=\sum_{a,b\ge0} ab\,m_{ab}.\label{eq:momentdef}
\end{align}
If $u_i\in\im(F_{a_i}\to P)$ form a basis of $P$, then
\begin{equation}\label{eq:greedy}
 \sum_i a_i=\sum_{a\ge0}\bigl(\dim P-\#\{i:a_i\le a\}\bigr)
     \ge d(F;P).
\end{equation}
Equality holds exactly when the basis is adapted, meaning that
the members with $a_i\le a$ span the image at each $a$. Extending
bases at successive degrees attains equality. For the simultaneous
splitting of two flags used below, see also
Ginzburg~\cite[proof of Corollary~7.1.5]{Gin}.

\begin{lemma}[Simultaneous bases and quotient degrees]\label{lem:adapt}
The two filtrations admit a common adapted basis with $m_{ab}$
vectors of bidegree $(a,b)$. With $d=\dim W$ one has
\begin{align}
 \mathcal I(F,F')
 &=\sum_{a\ge0}d(F';W/F_a)=\sum_{b\ge0}d(F;W/F'_b)
    \label{eq:quotients}\\
 &=\sum_{a,b\ge0}\bigl(d-\dim F_a-\dim F'_b+\dim(F_a\cap F'_b)\bigr).
    \label{eq:moment}
\end{align}
\end{lemma}
\begin{proof}
Lift a basis of each~\eqref{eq:graded} inside $F_a\cap F'_b$.
By induction on $a+b$, the lifts through $(a,b)$ span this
intersection, since the denominator is spanned by earlier lifts.
Their number is its dimension by telescoping the mixed differences.
This proves simultaneous adaptation. The last summand in
\eqref{eq:moment} is
\[
 \dim W/(F_a+F'_b)=\dim(W/F'_b)-\dim\im(F_a\to W/F'_b)
                 =\sum_{i>a,\,j>b}m_{ij}.
\]
Summing first over either threshold and then over the other counts
each $m_{ij}$ exactly $ij$ times.
\end{proof}

For the filtrations on $M_\alpha$, the minimum degree sum
$\delta_k$ of Section~\ref{sec:proofoutlines} thus satisfies
\[
 \delta_k=d(\fil;M_\alpha/\bfil_{k-1}),\qquad
 \mathcal I(\fil,\bfil)=\sum_{k\ge1}\delta_k .
\]
The mixed moment alone does not determine the intersections.
For instance, pairing $(0,1,2)$ with either $(0,2,1)$ or $(1,0,2)$
gives the same sum of products, namely $4$. What matters here is
that we have an upper bound for each $\delta_k$. A lower bound
for their sum equal to the sum of the upper bounds forces equality
at every threshold.

\begin{example}[The two-by-two diagram]\label{ex:22}
Take $\mu=\alpha=(2,2)$ and $x=y=(0,1)$. Number the words as in
the table and write $e_i$ for their indicator functions.
\[
\begin{array}{c|rrrrrr}
 i&1&2&3&4&5&6\\ \hline
 f&1122&1212&1221&2112&2121&2211\\
 Q&0&2&1&1&0&0\\
 I&1&0&0&1&0&2
\end{array}
\]
In each direction there are two singleton fibers and one fiber of
four words. The latter has two independent binary choices. On it
degree zero gives the constants, degree one adds the two coordinate
functions, and degree two adds their product. Hence, writing
$\mathbf1=\sum_i e_i$, we obtain
\begin{align*}
 \fil_0&=\Span(\mathbf1,e_1,e_6),&
 \bfil_0&=\Span(\mathbf1,e_2,e_5),\\
 \fil_1&=(e_2-e_3-e_4+e_5)^\perp,&
 \bfil_1&=(e_1-e_3-e_4+e_6)^\perp,\\
 \fil_2&=M_\alpha,&\bfil_2&=M_\alpha.
\end{align*}
The two zero steps meet in the constants. Each displayed functional
cuts the opposite zero step by one dimension, and the two functionals
are independent. Thus, with indices $0,1,2$,
\begin{align*}
 \bigl(\dim(\fil_a\cap\bfil_b)\bigr)_{a,b}
 &=\begin{pmatrix}1&2&3\\2&4&5\\3&5&6\end{pmatrix},
 & (m_{ab})_{a,b}
 &=\begin{pmatrix}1&1&1\\1&1&0\\1&0&0\end{pmatrix},\\
 \mathcal I(\fil,\bfil)&=1=\sum_f Q(f)I(f),
 &\sum_{a,b} m_{ab}q^at^b&=1+q+t+q^2+qt+t^2 .
\end{align*}
In particular the common moment is the entry $L_\square=1$ in
the row of type $22$ in~\eqref{eq:table}. To see the quotient
calculation directly, write the rows and columns of $\mathcal L_1$
in the same word order. This gives
\[
 \mathcal L_1=
 \begin{pmatrix}
 4&0&0&0&0&0\\
 0&4&0&0&0&0\\
 1&0&1&1&0&1\\
 0&1&0&1&0&0\\
 0&0&0&0&4&0\\
 0&0&0&0&0&4
 \end{pmatrix},
 \qquad
 \begin{aligned}
  \det\mathcal L_1&=4^4,\\
  U_1&=0+1+0=1,\\
  U_k&=0\qquad(k\ge2).
 \end{aligned}
\]
Rows $2,3,5$ are the column tests with $I(g)=0$. They are the
three column-content indicators multiplied by the factorials of
the column color multiplicities. Rows $1,4,6$ are $D_f$. In row
$4$ the marked particle must land on the right in the second row
of the diagram, so the allowed words are $1212$ and $2112$.
Modulo $\bfil_0$ the two indicators $e_1,e_6$ give independent
degree-zero images and row $4$ gives the missing degree-one image.
Modulo $\bfil_1$ only one image is needed and $e_6$ suffices.
Thus $d(\fil;M_\alpha/\bfil_0)+d(\fil;M_\alpha/\bfil_1)=1+0$.
\end{example}

\subsection{Swap filtrations}
For rows $i<j$, in each column common to these two rows, take the
transposition of their cells. The transpositions act on $M_\alpha$
by permuting cells. They commute, since their supports are disjoint.
In the simultaneous eigenspace decomposition, assign to an eigenspace
the number of negative signs. Let $\ver^{ij}_b$ be the sum of the
eigenspaces of degree at most $b$. For columns $c<e$ define
$\hor^{ce}_a$ in the same way, using the swaps in the common rows.

\begin{lemma}[Disjoint swaps]\label{lem:marglin}
For the filtration $H$ of $l$ disjoint swaps on $M_\alpha$,
$d(H;M_\alpha)=Nls$.
\end{lemma}
\begin{proof}
Each simultaneous eigenvector pays once per negative sign. If
$\tau$ is one of the swaps, then
\[
 \dim\ker(1+\tau)=\tfrac12\#\{f:\tau f\ne f\}=Ns,
\]
since every nontrivial orbit has size two and one strictly decreasing
orientation. Sum this equality over the swaps.
\end{proof}

\begin{lemma}[Collision bound]\label{lem:collision}
Let $P=M_\alpha/W_0$, where $W_0$ is independent of all the
vertical coordinates that will vary. For arbitrary fixed horizontal
coordinates one has
\begin{equation}\label{eq:divbound}
 d(\bfil;P)\ \ge\ \sum_{i<j}d(\ver^{ij};P).
\end{equation}
No swap stability of $W_0$ is required. If equality holds and a
given list of vertical particle tests projects to a basis of $P$
of total price $d(\bfil;P)$, the same list projects to an adapted
basis at every choice of pairwise distinct vertical coordinates.
The horizontal version holds with $W_0$ independent of the
horizontal coordinates.
\end{lemma}
\begin{proof}
By Lemma~\ref{lem:fiber} and~\eqref{eq:greedy}, one can choose
particle tests of minimum total price by successively taking
independent images in order of price. Keep any such list fixed,
replace $y_i$ by variables $z_i$ and take the determinant $D_P(z)$
of the images in a fixed basis of $P$. It is nonzero at the initial
choice and homogeneous of degree $d(\bfil;P)$. The empty determinant
is one.

\para{One pair of rows}
Substitute $z_i=z_j+s_0$. In any common column the constant term of
a test on that column is fixed by the swap, since both landing
positions now have coordinate $z_j$. The test factors by columns.
A term of order $u$ has positive order in at most $u$ common
columns, so it is fixed by the remaining swaps. Consequently,
for every test $D$ in the list,
\[
 [s_0^u]D\ \in\ \ver^{ij}_u\otimes_\Q\Q[z_l:l\ne i].
\]
The exceptional columns may vary from term to term. Each term
belongs to the same filtration step before we pass to the quotient.
Write $\pi:M_\alpha\to P$, $p=\dim P$ and
$v_{\nu,u}=\pi([s_0^u]D_\nu)$. Multilinearity gives
\[
 [s_0^k] D_P
   =\sum_{u_1+\cdots+u_p=k}
      \det(v_{1,u_1},\ldots,v_{p,u_p}).
\]
In a nonzero summand the images are independent over the field
of the other variables. Scalar extension preserves the dimensions
of the images of the steps of $\ver^{ij}$ in the fixed quotient.
Thus~\eqref{eq:greedy} gives $k=\sum_\nu u_\nu\ge d(\ver^{ij};P)$.

\para{All pairs}
Distinct unordered pairs give relatively prime linear factors. Hence
\begin{align}
 \prod_{i<j}(z_i-z_j)^{d(\ver^{ij};P)}
 &\mid D_P(z),\qquad
 \sum_{i<j}d(\ver^{ij};P)\le \deg D_P=d(\bfil;P).
 \label{eq:divides}
\end{align}
In case of equality the remaining factor is a nonzero constant.
The same list is therefore still a basis at every distinct
specialization. Its price is unchanged and the lower bound still
applies, so~\eqref{eq:greedy} proves adaptation. Transpose for the
horizontal version.
\end{proof}

\begin{example}\label{ex:strict}
Strict inequality can occur for a fixed quotient. Take
$\mu=(1,1,1)$ and $\alpha=(2,1)$, and index the three fillings by
the position of color $2$. Quotient $\Q^3$ by the plane spanned
by $(1,1,1)$ and $(0,1,2)$. Each swap-fixed plane maps onto this
quotient, so the right side of~\eqref{eq:divbound} is zero.
The degree-one step of $\bfil$ is spanned by the constants and
$(y_1,y_2,y_3)$. Thus the left side is one at $(0,1,3)$ and two at
$(0,1,2)$. In the latter case the vector of coordinate squares
projects nontrivially.
\end{example}

\section{The intersection theorem}\label{sec:local}

We now prove~\eqref{eq:orbitcount} for the horizontal filtration
of~\eqref{eq:filtrations} and for a second filtration defined as follows.
Cut rows at a set $J\subseteq\museams$ of gaps. Let $S_J$ be the
span of the indicators specifying the set of labels in each resulting
segment. Put
\begin{equation}\label{eq:segfil}
 \fil^\circ_a=\sum_{J:\,\sum_{(r,c)\in J}(\mu_r-c)\le a} S_J .
\end{equation}
All these spaces are $G$-stable. We write $\Frob$ for Frobenius
characteristic, with $\Frob(S^\lambda)=s_\lambda$.

\begin{theorem}[Intersection dimensions and positivity]\label{thm:dimension}
For $F=\fil$ or $\fil^\circ$, every $\alpha$, all $a,b\ge0$, and
all choices of coordinates as in Section~\ref{sec:two},
\begin{align}
 \dim (F_a\cap\bfil_b)^{H_\alpha}
   &=\#\{f\in\F_\alpha:Q(f)\le a,\ I(f)\le b\},\label{eq:joint}\\
 \sum_{a,b\ge0}q^at^b\Frob\bigl(\gr_{ab}(F,\bfil)\bigr)
   &=\HH_\mu[X;q,t].\label{eq:character}
\end{align}
In particular $K_{\lambda\mu}(q,t)\in\mathbb Z_{\ge0}[q,t]$.
\end{theorem}

For $F=\fil$, the character identity also follows from
Garsia and Haiman~\cite[Theorem~3.2 and (3.29)]{GHorb} and
Haiman's $n!$ and character theorems~\cite[Theorem~3.2]{Hai}.
Here we construct bases modulo each vertical step for every
content and all distinct coordinates. The proof makes no assertion
about the dimension of the space of derivatives of the lattice determinant.

For the ordinary filtration, put $P_k=M_\alpha/\bfil_{k-1}$, so
that $P_0=M_\alpha$. We shall show that the images of the $D_f$
with $I(f)\ge k$ form a basis of $P_k$ adapted to $\fil$.
Comparing the cases $k=0$ and $k=b+1$ then gives~\eqref{eq:joint}.
The point is to prove that no basis of $P_k$ has smaller total
horizontal degree.

\subsection{Lower bound from two collisions}\label{sec:lower}
For each $b$ the space $\bfil_b$ is independent of $x$, and the
swap spaces are independent of both lists of coordinates. Apply
Lemma~\ref{lem:collision} first horizontally, then vertically, using
Lemma~\ref{lem:adapt} between applications. We obtain
\begin{align}
 \mathcal I(\fil,\bfil)
 &=\sum_{b\ge0}d(\fil;M_\alpha/\bfil_b)
 \ge \sum_{c<e}\mathcal I(\hor^{ce},\bfil)\notag\\
 &=\sum_{c<e}\sum_{a\ge0} d(\bfil;M_\alpha/\hor^{ce}_a)
 \ge \sum_{c<e,\ i<j}\mathcal I(\hor^{ce},\ver^{ij}).
 \label{eq:lower}
\end{align}

\begin{lemma}[Local swap count]\label{lem:swap}
For every content,
\begin{equation}\label{eq:localidentity}
 \sum_{c<e,\ i<j}\mathcal I(\hor^{ce},\ver^{ij})
   =\sum_{f\in\F_\alpha}Q(f)I(f).
\end{equation}
\end{lemma}
\begin{proof}
\para{Reduction to connected components}
Fix $c,e,i,j$. Use the graph of Section~\ref{sec:corners} and
let $L$ run over its components. Partition the fillings by the color
multisets $\gamma_L$ of the components. Every swap preserves this
partition, so both filtrations split over its fibers. On one fiber
the set of words is a Cartesian product, and the space of functions
is $\bigotimes_L M_L$ with $M_L=\Q^{\F_{\gamma_L}(L)}$.
Here $\F_{\gamma_L}(L)$ denotes fillings of $L$ of the prescribed
content.

On each $M_L$ choose a simultaneously adapted basis as in
Lemma~\ref{lem:adapt}, with degree pairs $(a_L,b_L)$. Write
$H^L,V^L$ for the component filtrations and $M_\gamma=\bigotimes_L M_L$.
On this fiber,
\[
 \hor^{ce}_a\cap M_\gamma
   =\sum_{\sum a_L\le a}\bigotimes_L H^L_{a_L},\qquad
 \ver^{ij}_b\cap M_\gamma
   =\sum_{\sum b_L\le b}\bigotimes_L V^L_{b_L}.
\]
For the first equality use horizontal eigenbases. Each swap acts
in just one factor, so the number of negative signs adds. Vertical
eigenbases give the second equality. Each right side depends only
on the steps in its factors. Thus products of our chosen
vectors form a common adapted basis, with degrees
$(\sum_L a_L,\sum_L b_L)$. Dividing the mixed moment of this fiber
by its dimension gives
\begin{equation}\label{eq:factor}
 \ex_\gamma\!\left[\left(\sum_L a_L\right)
                     \left(\sum_K b_K\right)\right]
 =\sum_L\ex_\gamma(a_Lb_L)
      +\sum_{L\ne K}\ex_\gamma(a_L)\ex_\gamma(b_K),
\end{equation}
because the factor basis vectors are chosen independently and
uniformly. By Lemma~\ref{lem:marglin} the means in the second sum
count strict inversions on their respective edges. Averaging with
weights equal to fiber sizes divided by $N$ gives $p$ for each
pair of edges in different components.

\para{The mixed component}
In a corner the only nonzero product of degrees is $1\cdot1$.
Its multiplicity is the codimension of the sum of the two fixed
spaces, hence the dimension of the space negated by both swaps.
They generate $\Sym_3$. The alternating space has dimension one
for distinct colors and zero otherwise. After division by the orbit
size and averaging, the contribution is $r$.

For a square use the notation of~\eqref{eq:table} and write
$H_0,H_1,V_0,V_1$ for the horizontal and vertical steps through
degrees zero and one. The dimensions of $H_0,H_1^\perp$ are
$d_0,d_2$ by counting row orbits, with $d_2$ counting orbits on
which both swaps act freely. The same holds vertically.
For the two vertical swaps $\tau_1,\tau_2$ put
$P_-=(1-\tau_1)(1-\tau_2)/4$. This is orthogonal projection onto
$V_1^\perp$. We claim $\dim P_-H_0=R$. Indeed the
indicators of complementary top rows have identical projections
under antisymmetrization in the two columns. Their total sum projects
to zero, giving the upper bound $R$. For types $4,31$ it is zero.
For $22,211$ the indicator putting both equal letters in the top
row has nonzero projection. For $1111$ the projections of the
indicators for $\{1,2\}$ and $\{1,3\}$ are independent. On a filling
with first column $\{1,2\}$ the former vanishes and the latter can
be nonzero. Interchanging $2,3$ reverses these roles.

All four swaps generate $\Sym_4$. Their common fixed space consists
of constants, and the common negative space has dimension $\delta$.
Projection, transposition and orthogonal complementation now give
\begin{align*}
 \dim(H_0\cap V_0)&=1,\qquad
 \dim(H_0\cap V_1)=\dim(H_1\cap V_0)=d_0-R,\\
 \dim(H_1\cap V_1)&=N_0-2d_2+\delta,\\
 \mathcal I(H,V)
 &=\sum_{a,b=0}^1\dim M_L/(H_a+V_b)\\
 &=(N_0-2d_0+1)+(d_2-R)+(d_2-R)+\delta\\
 &=N_0-2d_0+1+2(d_2-R)+\delta
   =L_\square=N_0(s+4r-p).
\end{align*}
The last line uses~\eqref{eq:moment} at the four threshold pairs and
then~\eqref{eq:table}. Here the probabilities are conditional.
Averaging gives $s+4r-p$ for the whole square. The count at the end
of Section~\ref{sec:corners} and Lemma~\ref{lem:overlap} finish the
proof.
\end{proof}

\subsection{Upper bounds and equality at every threshold}\label{sec:upper}
We now prove the assertion about the images of the row tests
in each quotient $P_k$.

\begin{lemma}[Mixed bases]\label{lem:mixedbasis}
For every $k\ge0$ and all distinct coordinates, $\mathcal L_k$
is a basis of $M_\alpha$. The $G_g$ with $I(g)<k$ form a basis
of $\bfil_{k-1}$. The $D_f$ with $I(f)\ge k$ project to a basis
of $P_k$ adapted to $\fil$, with degrees $Q(f)$. In particular
$d(\fil;P_k)=U_k$.
\end{lemma}
\begin{proof}
\para{The vertical filtration}
The triangular family $(G_g)$ is a basis for all distinct $y_r$.
Lemmas~\ref{lem:columns}, \ref{lem:fiber}, \ref{lem:collision}
and~\ref{lem:marglin} give
\begin{equation}\label{eq:verticalmargin}
 Nvs=\sum_{i<j}d(\ver^{ij};M_\alpha)
 \le d(\bfil;M_\alpha)\le\sum_g I(g)=Nvs .
\end{equation}
By~\eqref{eq:greedy} this basis is adapted.

\para{Large horizontal coordinates}
Fix $y$. At $x_c=l^c$ the highest power of $l$ in the determinant
of $\mathcal L_k$ has coefficient
\[
 \prod_{I(f)\ge k}\beta(f)\prod_{I(g)<k}G_g(g)\ne0
\]
when the tests and targets are in the same column order. This is
the triangular array following~\eqref{eq:lists}. There are at most
$v+2$ distinct lists. For all sufficiently large $l$ they are
therefore bases simultaneously, and~\eqref{eq:greedy} gives
$d(\fil;P_k)\le U_k$. Summing the upper bounds over $k\ge1$
gives precisely the mixed moment computed in Lemma~\ref{lem:overlap}.
The two collision bounds and Lemma~\ref{lem:swap} give the reverse
inequality.
\begin{align}
 \sum_{k\ge1}U_k
 &\ge\sum_{k\ge1}d(\fil;P_k)
   =\mathcal I(\fil,\bfil)
 \ge\sum_{c<e,\ i<j}\mathcal I(\hor^{ce},\ver^{ij})\notag\\
 &=\sum_f Q(f)I(f)=\sum_{k\ge1}U_k.
 \label{eq:saturate}
\end{align}
These steps use~\eqref{eq:quotients}, \eqref{eq:lower},
Lemma~\ref{lem:swap} and the definition of $U_k$, respectively.
Every individual defect in the two inequalities of~\eqref{eq:lower}
and the first inequality of~\eqref{eq:saturate} is nonnegative.
Thus for every $k\ge1$,
\begin{equation}\label{eq:ksat}
 U_k=d(\fil;P_k)=\sum_{c<e}d(\hor^{ce};P_k).
\end{equation}
For $k=0$, the same conclusion follows from
$U_0=Nhs=\sum_{c<e}d(\hor^{ce};M_\alpha)$ and the collision
bound.

\para{Changing coordinates}
Keep $y$ fixed. Both $P_k$ and the last side of~\eqref{eq:ksat} are
independent of $x$. At the large coordinates the specific projected
list $(D_f:I(f)\ge k)$ has total price $U_k$ and realizes equality
in the horizontal collision bound. Its members are homogeneous
particle tests. By the equality clause of Lemma~\ref{lem:collision}
this very list is an adapted basis at every distinct $x$. Reattaching
the fixed $G_g$ gives, with tests and targets in the same order,
\begin{equation}\label{eq:listdet}
 \det\mathcal L_k=
 \prod_{I(f)\ge k}\beta(f)\prod_{I(g)<k}G_g(g)
 \prod_{c<e}(x_e-x_c)^{d(\hor^{ce};P_k)} .
\end{equation}
Indeed the full determinant differs from the projected one by a
factor independent of $x$. The powers in~\eqref{eq:divides} exhaust
its degree $U_k$ by~\eqref{eq:ksat}. At $x_c=l^c$ the last product
is monic in $l$, so the previously computed leading coefficient
fixes the factor, including its sign. Since $y$ was arbitrary,
the conclusion holds in both directions.
\end{proof}

\begin{proof}[Proof of Theorem~\ref{thm:dimension}]
Take $k=0$ and $k=b+1$ in Lemma~\ref{lem:mixedbasis}. Subtracting
the two basis counts gives
\begin{align}
 \dim(\fil_a\cap\bfil_b)
 &=\dim\fil_a-\dim\im(\fil_a\to P_{b+1})\notag\\
 &=\#\{Q\le a\}-\#\{Q\le a,\ I>b\}
   =\#\{Q\le a,\ I\le b\}.\label{eq:rankdif}
\end{align}
All dimensions here are on $M_\alpha$.

For the segment filtration, averaging the indicators defining $S_J$
over $H_\alpha$ gives the indicators of segment contents up to
nonzero factors. On $M_\alpha$,
\begin{equation}\label{eq:segments}
 S_J=\Span\{B_f:D(f)\subseteq J\},\qquad
 \fil^\circ_a=\Span\{B_f:Q(f)\le a\}.
\end{equation}
Indeed the indicated $B_f$ belong to $S_J$ by subdivision and are
independent by Lemma~\ref{lem:long}. Sorting the contents of each
segment in weakly decreasing order counts exactly these $f$, giving
the dimension. Summing over $J$ proves the second equality.

Normalize each $D_f$ at $x_c=l^c$ by its leading power of $l$ and
by $\beta(f)$. By Lemma~\ref{lem:long} it tends to $B_f$. In the
projection to $P_k$, the limiting vectors $B_f$ of $Q(f)\le a$
have rank at most that for large $l$, since a nonzero minor at the
limit stays nonzero. Those with $I(f)\ge k$ are still independent
modulo $\bfil_{k-1}$, by triangularity with the $G_g$ for $I(g)<k$.
They already number the rank at large $l$, so both ranks agree.
This proves~\eqref{eq:rankdif} with $\fil^\circ$ as well.

We return to the full space $M$. In characteristic zero, taking
invariants is exact. By Young's rule and Frobenius
reciprocity, for $F$ as in the theorem,
\begin{align*}
 [X^\alpha]\Frob(\gr_{ab}(F,\bfil))
 &=\dim\gr_{ab}(F,\bfil)^{H_\alpha}\\
 &=\nabla_a\nabla_b\dim(F_a\cap\bfil_b)^{H_\alpha}
   =\#\{f\in\F_\alpha:(Q(f),I(f))=(a,b)\},
\end{align*}
where $\nabla$ denotes the backward difference. The second equality
uses the intersection of the two denominator spaces in~\eqref{eq:graded},
and the last uses~\eqref{eq:joint}. This proves~\eqref{eq:character}
from~\eqref{eq:joint} and~\eqref{eq:hhl}. Since $I\le v$, the
identity $K_{\lambda\mu}(q,t)=t^v\KK_{\lambda\mu}(q,t^{-1})$
preserves nonnegative exponents and gives positivity.
\end{proof}

\section{The marked tableau bases}\label{sec:records}

Theorem~\ref{thm:dimension} determines the bigraded character. To read
off the coefficient of $s_\lambda$, we pass to the multiplicity space
of $S^\lambda$. The row and column counts of Section~\ref{sec:common}
will give two ordered bases of this space, and their relative
position will recover the permutation in~\eqref{eq:max}.

\subsection{Multiplicity spaces}
For any content $\alpha$ let $W_\alpha$ be the vector space over $\Q$
with basis $\F_\alpha$. Its dual $W_\alpha^*=M^{H_\alpha}$ consists
of functions on the same words. Extend the counts
linearly over $\Q$, taking
$E_j:W_\lambda\to W_{\lambda+\varepsilon_j-\varepsilon_{j+1}}$
with $\varepsilon_j$ the $j$th unit vector. Put
$V_\lambda=\bigcap_j\ker E_j$, with
the empty intersection equal to $W_\lambda$.

For the rest of the tableau arguments take the coordinates
$x_c=c-1,\ y_r=r-1$ of~\eqref{eq:sizes}. Permute the positions of
words by $gf=f\circ g^{-1}$. The $p_S$ in~\eqref{eq:polyt} are
the standard polytabloids in $W_\lambda$. Lemma~\ref{lem:ballot}
and clearing denominators give
\[
 V=V_\lambda=\bigcap_j\ker E_j
    =\Span_\Q\{p_S:S\in\T_\lambda\}=S^\lambda .
\]
This is also James's kernel description of the Specht module
\cite[Definition~17.10 and Corollary~17.18]{James}. Indeed,
$E_j^r=r!\,\psi_{j,\lambda_{j+1}-r}$ on $W_\lambda$ for
$1\le r\le\lambda_{j+1}$, since the $r$ changes can be made in
any order. For the standard basis and the integrality assertion
of Lemma~\ref{lem:ballot}, see~\cite[Theorem~8.4 and Corollary~8.9]{James}.

\begin{lemma}[Restriction and recoloring]\label{lem:restrict}
For a $G$-submodule $Z\subseteq M$, let
$Z[\lambda]\subseteq V_\lambda^*$ be the image of $Z^{H_\lambda}$
by restriction to $V_\lambda$. Then
\begin{equation}\label{eq:rest}
 Z[\lambda]\simeq\Hom_G(V_\lambda,Z),\qquad
 (Z\cap Z')[\lambda]=Z[\lambda]\cap Z'[\lambda].
\end{equation}
For every content $\alpha$ there is a simultaneous identification
\begin{equation}\label{eq:allmult}
 Z^{H_\alpha}\ \xrightarrow{\ \sim\ }\
 \bigoplus_{\lambda\vdash n}\ 
 \bigoplus_{P\in\SSYT(\lambda,\alpha)} Z[\lambda],\qquad
 F\longmapsto \bigl((F\circ\mathcal R_P)|_{V_\lambda}\bigr)_{\lambda,P}.
\end{equation}
\end{lemma}
\begin{proof}
Let $f_\alpha=1^{\alpha_1}2^{\alpha_2}\cdots$, with stabilizer
$H_\alpha$. Use the action $(gF)(\sigma)=F(g^{-1}\sigma)$.
By Frobenius reciprocity, $F\in Z^{H_\alpha}$
corresponds to the map $\phi_F\in\Hom_G(W_\alpha,Z)$ given by
$\phi_F(gf_\alpha)=gF$. Evaluation at the identity identifies
$\Hom_G(V_\lambda,M)$ with $V_\lambda^*$. Writing $\widehat F$ for
the function on words corresponding to $F$, we have
\[
 \phi_F(gf_\alpha)(1)=(gF)(1)=F(g^{-1})
   =\widehat F(f_\alpha\circ g^{-1})=\widehat F(gf_\alpha).
\]
We henceforth suppress the hat. For $\alpha=\lambda$, every
$G$-map $V_\lambda\to Z$ extends to $W_\lambda$ by semisimplicity.
Thus evaluation identifies $\Hom_G(V_\lambda,Z)$ with $Z[\lambda]$
inside $V_\lambda^*$. This identification is the same for every
$Z$, giving both assertions of~\eqref{eq:rest}.

The maps $\mathcal R_P|_{V_\lambda}$ are James's semistandard
homomorphisms. Indeed the tabloid of a word is its list of color
classes, and the image assigns row $i$ of $P$ to class $i$ in all
distinct ways. By the semistandard basis theorem
\cite[Theorem~13.13]{James} over $\Q$, these maps form a basis of
$\Hom_G(V_\lambda,W_\alpha)$. Thus, by semisimplicity and the
absolute irreducibility of the Specht modules,
\begin{align*}
 W_\alpha&\simeq\bigoplus_{\lambda,P} V_\lambda
     &&\text{with inclusions }\mathcal R_P|_{V_\lambda},\\
 Z^{H_\alpha}&\simeq\Hom_G(W_\alpha,Z)
       \simeq\bigoplus_{\lambda,P}\Hom_G(V_\lambda,Z)
       \simeq\bigoplus_{\lambda,P}Z[\lambda].
\end{align*}
Evaluating each composite $\phi_F\circ\mathcal R_P$ at the identity
gives~\eqref{eq:allmult}.
\end{proof}

We shall use~\eqref{eq:rest} to take the intersection of the two
filtrations inside $V_\lambda^*$. The simultaneous identification
in~\eqref{eq:allmult} will be needed in Section~\ref{sec:paths},
where we return to fillings of arbitrary content.

\subsection{A degree bound for marked placements}\label{sec:markeddegree}
Let $\operatorname{Row}(\mu)$ permute positions within the rows of $\mu$.
We give the cells separate variables $z_1,\ldots,z_n$ so that two
positions in one row may be made to coincide without changing the
variables in any other row. Write $e_w\in V^*$ for extraction of the
coefficient of $w$. For a row test with particle colors $w_i$ and
mark counts $k_i$ the corresponding polynomial on $V$ is
\begin{align}
 F_{w,k}(z)&=\sum_{\tau\in \operatorname{Row}(\mu)}
           \left(\prod_i z_{\tau(i)}^{k_i}\right)e_{\tau w},\notag\\
 F_T(z)&=\sum_{\tau\in \operatorname{Row}(\mu)}\left(\prod_i
              \binom{z_{\tau(i)}}{d_i(T)}\right)e_{\tau w(T)} .
             \label{eq:covariant}
\end{align}
In the second line evaluation at $z_i=c-1$ for position $i$ in
column $c$ gives $R_T|_V$. Both polynomials are $\operatorname{Row}(\mu)$-equivariant
by reindexing the sum. Their respective degree bounds are
$\sum k_i$ and $A_\mu(T)$.

The homogeneous part of degree $A_\mu(T)$ in $F_T$ is
$F_{w(T),d(T)}/\prod_i d_i(T)!$. We shall use this observation to
show that the marked counts form a basis. To prove that the basis
is adapted to the filtration, we need a degree bound that still
applies when one of the marked counts is replaced by a row test
of smaller price.

\begin{lemma}[Alternating coordinates]\label{lem:alt}
For any list of $m=\dim V$ equivariant polynomials $F_j$ as above,
the determinant of their values on $(p_S)$ is divisible by
\begin{equation}\label{eq:same}
 \prod_{\substack{i<j\\ i,j\ \mathrm{in\ one\ row\ of}\ \mu}}
             (z_j-z_i)^g .
\end{equation}
In particular, it vanishes identically if the sum of the degree
bounds is smaller than $gh$.
\end{lemma}
\begin{proof}
For $n>1$ there are $g$ independent $p_S$ negated by $(1,2)$,
since $1,2$ lie in the same column in those tableaux. Conjugating
gives $g$ independent vectors negated by each $(i,j)$. In a basis
beginning with these vectors the first $g$ rows vanish whenever
$z_i=z_j$, by equivariance. This gives the indicated power for
each pair. The factors are pairwise relatively prime and their
total degree is $gh$. For $n=1$ the product is empty.
\end{proof}

\begin{lemma}[Marked bases]\label{lem:basis}
The two lists $(R_T|_V)$ and $(C_U|_V)$ are bases of $V^*$ and
\begin{align}
 \fil_a[\lambda]&=\Span\{R_T|_V:A_\mu(T)\le a\},
       \label{eq:rowspan}\\
 \bfil_b[\lambda]&=\Span\{C_U|_V:A_{\mu'}(U)\le b\}.
       \label{eq:colspan}
\end{align}
\end{lemma}
\begin{proof}
Order both indices in $\det[F_T(z)(p_S)]_{S,T}$ by increasing row
word. Substitute $l^c$ at each position in column $c$.
The highest-degree parts of the binomials are the monomials in
the first line of~\eqref{eq:covariant} divided by $\prod_i d_i(T)!$.
By Lemma~\ref{lem:long}, the coefficient at the greatest possible
power of $l$ in column $T$ is
$c_T(B_{w(T)}(p_S))_S$, where $c_T=\beta(w(T))/\prod_i d_i(T)!$.
The largest word in the support of $B_{w(T)}$ is $w(T)$ and the
smallest in $p_S$ is $w(S)$. It follows that
\begin{equation}\label{eq:triangular}
 B_{w(T)}(p_S)\ne0\ \Longrightarrow\ w(S)\le_{\rm lex}w(T),
 \qquad B_{w(T)}(p_T)=1 .
\end{equation}
Consequently the determinant is nonzero. Its degree is at most
$\sum_T A_\mu(T)=gh$ by~\eqref{eq:g}. Lemma~\ref{lem:alt} exhausts
this degree. To compute the constant, let $d_{rc}(T)$ be the
exponent on the position $(r,c)$. Since it counts the preceding
ascents of the block,~\eqref{eq:g} gives
\begin{align*}
 \sum_T d_{rc}(T)&=(c-1)g,\\
 \sum_T\sum_{(r,c)\in\mu}c\,d_{rc}(T)
 &=g\sum_{(r,c)\in\mu}c(c-1)
   =\deg_l\prod_r\prod_{1\le c<e\le\mu_r}(l^e-l^c)^g .
\end{align*}
The left side of the second line is the total maximal string length.
The product on the right is monic in $l$, whereas
\eqref{eq:triangular} gives leading coefficient $\prod_T c_T$ for
the determinant. Thus
\begin{equation}\label{eq:markeddet}
 \det[F_T(z)(p_S)]_{S,T}
   =\left(\prod_T c_T\right)
      \prod_{\substack{i<j\\ i,j\ \mathrm{in\ one\ row\ of}\ \mu}}
             (z_j-z_i)^g .
\end{equation}
This remains nonzero at the chosen coordinates.

Each $R_T$ belongs to $\fil_{A_\mu(T)}$ by expanding the binomials.
For a particle test of price $a<A_\mu(T)$, replacing its target
column $F_T$ by $F_{w,k}$ drops the degree bound below $gh$.
The replacement determinant vanishes by Lemma~\ref{lem:alt}.
After restriction to $V_\lambda$, Cramer's rule therefore expresses
any row particle test of price $a$ in the span of the $R_T|_{V_\lambda}$
with $A_\mu(T)\le a$. Apply Lemma~\ref{lem:fiber}
for~\eqref{eq:rowspan}. Transpose and transport
the positions back to the original words for~\eqref{eq:colspan}.
\end{proof}

\para{The one-row case}
For $\mu=(n)$ the highest homogeneous part gives the higher Specht
polynomial of~\cite{TY,ATY} up to a factorial, in the convention
of~\cite[(1)]{GR}.
In fact, put $a=A_{(n)}(T)$, denote the degree-$a$ component by
$[\,\cdot\,]_a$ and let $b$ send $T(u)$ to $S(u)$ for every cell
$u\in\lambda$. With $\tau z_i=z_{\tau(i)}$,
\begin{align*}
 \left(\prod_i d_i!\right)[F_T(z)(p_S)]_a
 &=\sum_{\kappa\in\operatorname{Col}(S)}\sgn(\kappa)
      \sum_{\tau:\,\tau w(T)=\kappa w(S)}
              \prod_i z_{\tau(i)}^{d_i}\\
 &=\sum_{\kappa\in\operatorname{Col}(S)}
         \sum_{\gamma\in\operatorname{Row}(S)}
       \sgn(\kappa)\,\kappa\gamma
             \prod_{u\in\lambda}z_{S(u)}^{d_{T(u)}} .
\end{align*}
The first equality takes the leading terms of the binomials.
For the second, $bw(T)=w(S)$, so the allowed permutations are
exactly $\tau=\kappa\gamma b$ with $\gamma$ stabilizing $w(S)$.
Read the English tableau $T$ by rows from bottom to top, left to
right in each row. The letter $i+1$ precedes $i$ precisely when
$w_i<w_{i+1}$, hence the $d_i$ are its cocharge labels.
For general $\mu$ the labels restart in each block and the sum
in~\eqref{eq:covariant} is restricted to $\operatorname{Row}(\mu)$.
For hook-shaped Garsia--Haiman modules, Adin, Remmel and
Roichman~\cite{ARR} constructed monomial bases, including a
descent basis. Gillespie~\cite{Gil} constructed a higher Specht
basis in two alphabets.

\subsection{Relative position and the tableau formula}
How late can the first column response occur if the first row
response is prescribed? The answer is the first column prefix
that accounts for the new row test modulo its predecessors.
\begin{lemma}[Relative position]\label{lem:flags}
For ordered bases $R_1,\ldots,R_m$ and $C_1,\ldots,C_m$ of $V^*$,
let $U_i,W'_j$ be the corresponding prefix spans, including the
zero prefixes. For $r,c$ the two first nonzero responses,
\begin{align}
 j(i)&=\min\{j:R_i\in U_{i-1}+W'_j\}
       =\max_{r(z)=i}c(z),\label{eq:pivot}\\
 \#\{i\le k:j(i)\le l\}&=\dim(U_k\cap W'_l).\label{eq:prefixrank}
\end{align}
The maxima can be taken on integral balanced packets when $V=V_\lambda$
and the bases are rational.
\end{lemma}
\begin{proof}
Let $j$ be the minimum. If $r(z)=i$, some element of $W'_j$ must
be nonzero on $z$. Conversely $R_i\notin U_{i-1}+W'_{j-1}$, so
there is a rational vector annihilating the latter sum with
$R_i(z)=1$. It realizes both responses. In the word model multiply
by a common denominator. Now
\[
 \dim(U_i\cap W'_l)-\dim(U_{i-1}\cap W'_l)
   =[R_i\in U_{i-1}+W'_l]=[j(i)\le l].
\]
Indeed growth occurs precisely when $W'_l$ contains $R_i+u$ with
$u\in U_{i-1}$. Summing over $i\le k$ gives~\eqref{eq:prefixrank}.
\end{proof}

On $V_\lambda$ write $U_{\prec T}$ for the span of the $R_S$ with $S\prec_\mu T$,
and $W_{\preceq U}'$ for the span of the $C_{U'}$ with
$U'\preceq_{\mu'} U$. In this notation the linear characterization
of the pairing is
\begin{equation}\label{eq:pi}
 \pi_\mu T=\min_{\prec_{\mu'}}\{U:R_T|_{V_\lambda}
                     \in U_{\prec T}+W_{\preceq U}'\}.
\end{equation}

\begin{proof}[Proof of Theorem~\ref{thm:main}]
Lemmas~\ref{lem:basis} and~\ref{lem:flags} identify~\eqref{eq:pi}
with~\eqref{eq:max}. By Lemma~\ref{lem:first} it is a permutation.
Transposing the filling interchanges the two lists and preserves
the recolorings, proving $\pi_{\mu'}=\pi_\mu^{-1}$. Taking the
prefixes at degrees $a,b$ gives
\begin{align*}
 &\#\{T:A_\mu(T)\le a,\ A_{\mu'}(\pi_\mu T)\le b\}\\
 &\quad=\dim(\fil_a[\lambda]\cap\bfil_b[\lambda])
       =\dim\Hom_G(S^\lambda,\fil_a\cap\bfil_b)\\
 &\quad=\sum_{i\le a,\,j\le b}
                [\gr_{ij}(\fil,\bfil):S^\lambda].
\end{align*}
The first equality uses~\eqref{eq:prefixrank} and the marked bases,
the second uses Lemma~\ref{lem:restrict}, and the last takes
successive differences using exactness of $\Hom_G(S^\lambda,-)$.
It follows by Theorem~\ref{thm:dimension} that
\begin{align}
 \sum_{T\in\T_\lambda}q^{A_\mu(T)}t^{A_{\mu'}(\pi_\mu T)}
 &=\sum_{a,b} q^at^b[\gr_{ab}(\fil,\bfil):S^\lambda]
   =[s_\lambda]\HH_\mu[X;q,t]=\KK_{\lambda\mu}(q,t).
 \label{eq:tildeform}
\end{align}
Apply $t\mapsto t^{-1}$ and multiply by $t^v$. Each block of
length $d$ contributes at most $\binom d2$ to~\eqref{eq:d}, giving
the bounds and~\eqref{eq:positive}.
\end{proof}

\subsection{Integer witnesses and computation}\label{sec:witness}
Lemma~\ref{lem:ballot} reduces the search for a witness
in~\eqref{eq:max} to the $m=|\T_\lambda|$ integer coefficients
in $z=\sum_S k_Sp_S$. We first bound these coefficients.
Put
\begin{equation}\label{eq:bound}
 C_0=\max\left\{2^h\prod_r\mu_r!,\ 2^v\prod_c\mu'_c!\right\},
 \qquad L=m!\,C_0^{m-1}.
\end{equation}
Each placement fixes its target word, with coefficient $0,\pm1$
in $p_S$. The total over all words of the row count is at most
$\prod_r\mu_r!$ placements times $2^h$ subset choices. Transposition
gives the other bound, so $|R_T(p_S)|,|C_U(p_S)|\le C_0$.
This also bounds the segment tests in Theorem~\ref{thm:refined},
whose support has size at most $\prod_r\mu_r!$.

Impose the earlier vanishings in both lists and $R_T(z)=1$.
By Lemma~\ref{lem:flags} this system is consistent. At rank $s$,
solve on a nonsingular $s$-row, $s$-column submatrix and set the
other unknowns to zero. The normalization row is necessary since
all other equations are homogeneous. Clearing the determinant gives
an integral witness whose coefficients are signed minors of order
$s-1$, hence
\[
 |z(f)|\le\sum_{S}|k_S|\le s(s-1)!\,C_0^{s-1}\le L .
\]
Balance is automatic by Lemma~\ref{lem:ballot}.

\para{Computing the permutation}
Form the two count matrices on the basis $p_S$, with rows indexed
by $S$ and columns by the tests in their prescribed orders.
Use the same row operations on both matrices to turn the
first into the identity matrix. Process the columns of the second
in order, clearing previously used lowest nonzero positions.
If a column has lowest remaining nonzero position $i$ at step $j$,
then $j(i)=j$. Indeed, the processed columns have distinct lowest
positions, so the number at most $k$ equals the dimension of their
span intersected with the first $k$ coordinate directions.
This is~\eqref{eq:prefixrank}. Clearing denominators permits integer
arithmetic throughout.

\par\smallskip\noindent\emph{Which choices affect a weight?}\enspace
Let $r_T$ be any ordered row basis of $V_\lambda^*$, let $U_{<T}$
be the span of its predecessors, and use the column basis of
Lemma~\ref{lem:basis}. If $\sigma_\mu$ is the resulting pairing, then
\eqref{eq:colspan} and~\eqref{eq:pivot} give
\begin{equation}\label{eq:weightcriterion}
 \beta_\sigma(T)=A_{\mu'}(\sigma_\mu T)
       =\min\{b:r_T\in U_{<T}+\bfil_b[\lambda]\}.
\end{equation}
Indeed, the column prefix through the last test of degree at most
$b$ spans $\bfil_b[\lambda]$. Thus reordering columns of equal degree
can change a partner without changing its degree. This criterion
also allows one to evaluate a weight without finding the entire
permutation, although the spaces in the test can be large.

Reordering the rows within a fixed $A_\mu$-degree for $\pi_\mu$,
or within a fixed descent set for $\rho_\mu$, preserves the spans
at the ends of these groups. By~\eqref{eq:prefixrank}, subtracting
the intersection dimensions at consecutive ends preserves the
multiset of column degrees in each group. Individual weights may
change. We return to this distinction in
Sections~\ref{sec:extensions} and~\ref{sec:hookorders}.

\begin{example}[Checking all five partners in Example~\ref{ex:five}]
\label{ex:fivecheck}
Use the row order in that example for $p_S$ and for the columns
of $A=(R_T(p_S))_{S,T}$. The columns of $C=(C_U(p_S))_{S,U}$
are indexed by $11212,11221,11122,12112,12121$. Direct placement
in the two diagrams gives
\[
 A=\begin{pmatrix}
 12&-2&0&-2&0\\0&4&0&2&0\\0&4&4&2&2\\
 0&2&0&2&0\\0&2&2&2&2
 \end{pmatrix},\qquad
 C=\begin{pmatrix}
 0&0&0&0&1\\-2&0&0&2&0\\0&0&2&0&0\\
 -2&0&0&0&0\\-2&4&0&0&0
 \end{pmatrix}.
\]
For instance $p_{11122}=11122-21112-12121+22111$ gives
exactly the two first rows. For $0\le j\le5$ put
$D_j=\det[A_1,\ldots,A_{5-j},C_1,\ldots,C_j]$. Then
\[
 (D_0,\ldots,D_5)=(192,-192,-768,-384,384,32).
\]
Consequently the first $5-j$ row tests and the first $j$ column
tests have complementary spans for every $j$. In~\eqref{eq:pivot}
the $i$th row test therefore first enters the sum when $j=6-i$.
This gives the five displayed partners, including the two of equal
row degree.
\end{example}

\section{A basis proof of the correspondence}\label{sec:paths}

By Lemma~\ref{lem:paths} it remains to find, for each $k$, a perfect
matching between the fillings with $I(f)\ge k$ and the pairs with
$b_{P,T}\ge k$, and to prove $Q(f)=a_{P,T}$ on every matched edge.
We obtain the matching from a nonzero term in a determinant.

Use the word basis to write a list of tests $D$ and a list of packets $Z$ as matrices with one member
per row. For a set of columns $S$, denote the corresponding minor
on all rows by $\Delta_D(S)$ when it is square.

\begin{lemma}[Evaluation and replacement]\label{lem:evaluation}
For lists of the same length $m$ on $N$ words, and for $D$ square
invertible in the second line, one has
\begin{align*}
 \det(\resp{D_i}{Z_j})_{i,j}
  &=\det(DZ^{\mathsf t})=\sum_{|S|=m}\Delta_D(S)\Delta_Z(S),\\
 D D_i^*&=(\det D)e_i,\qquad
 (\det D)u=\sum_i\resp{u}{D_i^*}D_i ,
\end{align*}
where $D_i^*$ is column $i$ of $\operatorname{adj}(D)$ and $u$ is any
row vector.
\end{lemma}
\begin{proof}
These are Cauchy--Binet and the two adjugate identities.
\end{proof}

The first identity will give the matching. The two lines of the
lemma are the linear counterparts of the switchings in
Lemmas~\ref{lem:compose} and~\ref{lem:blank}, respectively.

\begin{lemma}[Degrees of the dual basis]\label{lem:duallin}
The packets $Z_{P,T}$ form a basis of $W_\alpha$. Its dual basis
is simultaneously adapted to $\fil,\bfil$, with degrees
$(a_{P,T},b_{P,T})$. In particular, a row test of price $<a_{P,T}$
or a column test of price $<b_{P,T}$ misses $Z_{P,T}$.
\end{lemma}
\begin{proof}
The $z_T$ form a basis of $V_\lambda$, since their first row
responses are distinct. Their dual basis is adapted to the row
and column prefixes. Indeed the first $i$ tests annihilate the vectors
with first response after $i$, and both spaces of functionals
have dimension $i$. Use Lemma~\ref{lem:basis} and apply
\eqref{eq:allmult} to $M,\fil_a,\bfil_b$. In the coordinates dual
to the $z_T$ the resulting entries are exactly
$(F\circ\mathcal R_P)(z_T)=\resp{F}{Z_{P,T}}$. This proves both
basis assertions. Lemma~\ref{lem:fiber} gives the vanishing.
In particular, counting by bidegree gives
\begin{align}
 \sum_{P,T}q^{a_{P,T}}t^{b_{P,T}}
   &=\sum_{a,b}q^at^b\dim\gr_{ab}(\fil,\bfil)^{H_\alpha}
     =\sum_{f\in\F_\alpha}q^{Q(f)}t^{I(f)}.
 \label{eq:fees}
\end{align}
The last equality is the mixed difference of~\eqref{eq:joint}.
\end{proof}

\begin{proof}[Proof of Theorem~\ref{thm:path}]
By Lemmas~\ref{lem:mixedbasis}, \ref{lem:duallin}
and~\ref{lem:evaluation},
\[
 \det\bigl(\resp{D}{Z_{P,T}}\bigr)_{D\in\mathcal L_k,\,(P,T)}
   =\det(\mathcal L_k)\det(Z_{P,T})\ne0 .
\]
A nonzero term matches every $G_g$ with $I(g)<k$ to a pair with
$b<k$, by Lemmas~\ref{lem:columns} and~\ref{lem:duallin}. The two
low sets have equal size by~\eqref{eq:fees}. The other edges give
the matching $M_k$ of~\eqref{eq:graph}. In any such matching
$Q(f)\ge a_{P,T}$ on each edge, while
$\sum_{I(f)\ge k}Q(f)=\sum_{b_{P,T}\ge k}a_{P,T}$ by~\eqref{eq:fees}.
Every inequality is therefore an equality. Apply Lemma~\ref{lem:paths}.
\end{proof}

\begin{example}[A path of length three]\label{ex:path}
Take $\mu=(2,1)$ and content $(1,1,1)$. For the shape $(2,1)$
use the two packets of Example~\ref{ex:three}, and for the other
two shapes the unique column packet $p_T$. Write $P$ by rows,
separating rows by a slash, and $T$ by its row word. Order the
pairs as follows.
\[
\begin{array}{c|cccccc}
 j&1&2&3&4&5&6\\\hline
 P&123&12/3&12/3&13/2&13/2&1/2/3\\
 w(T)&111&112&121&112&121&123\\
 (a,b)&(0,0)&(0,1)&(1,0)&(0,1)&(1,0)&(1,1)
\end{array}
\]
The six middle columns in the next table are the responses
in~\eqref{eq:graph}. The last two columns give possible matchings,
indexed by $j$.
\[
\begin{array}{cc|rrrrrr|cc}
 f&(Q,I)&1&2&3&4&5&6&M_0&M_1\\\hline
 123&(1,0)&1&1&0&0&1&1&5&-\\
 132&(1,0)&1&0&1&1&0&-1&3&-\\
 213&(0,0)&2&2&0&-1&0&0&2&-\\
 231&(1,1)&1&0&1&-1&-1&1&6&6\\
 312&(0,1)&2&-1&0&2&0&0&1&2\\
 321&(0,1)&2&-1&0&-1&0&0&4&4
\end{array}
\]
The entry in row $123$ and column $1$ is nonzero, although
$Q(123)=1$ and $a_1=0$. This edge belongs to the graph but cannot
occur in a perfect matching at threshold zero.

For another entry, observe that $D_{213}$ accepts $123$ and $213$ once each.
Packet $2$ consists of $123+213-312-321$, giving response $2$.
The path from $213$ is
\[
 213\ \xrightarrow{M_0}\ (12/3,112)\
      \xrightarrow{M_1^{-1}}\ 312\
      \xrightarrow{M_0}\ (123,111).
\]
Its first degree is zero throughout. The second degree is zero at
both ends and one at both intermediate vertices.
\end{example}

\section{Schur coefficients at a fixed descent set}\label{sec:refinement}

The segment description~\eqref{eq:segments} suggests keeping track
of the entire set $D(f)$ in the formula for $\HH_\mu$.
For $D\subseteq\museams$ put
\[
 \mathcal G_{\mu,D}(X;t)=\sum_{D(f)=D}t^{I(f)}X^f,
 \qquad D_\mu(T)=D(w(T)).
\]
Does the formula of Theorem~\ref{thm:main} refine to a prescribed
descent set simply by restricting the sum to the tableaux with
$D_\mu(T)=D$?

Consider $\lambda=(4,2)$, $\mu=(3,3)$ and $D=\{(1,2),(2,2)\}$.
Over the alphabet $\{1,2\}$ both rows are forced to be $112$, and
the resulting filling has $I=0$. Since $\mathcal G_{\mu,D}$ is
symmetric by~\cite[Theorem~3.3 and Proposition~3.4]{HHL}, we get
\[
 [s_{(4,2)}]\mathcal G_{\mu,D}
    =\bigl([X_1^4X_2^2]-[X_1^5X_2]\bigr)\mathcal G_{\mu,D}(X;t)=1.
\]
Indeed, the first monomial occurs once in each of $s_{(6)}$,
$s_{(5,1)}$ and $s_{(4,2)}$, and the second once in each of $s_{(6)}$
and $s_{(5,1)}$. No other Schur function contributes. Yet the only standard tableau of shape $(4,2)$ with
$D_\mu(T)=D$ has row word $112112$, and $\pi_\mu$ pairs it with
itself, giving $t$.

We use the second rule of the introduction. In~\eqref{eq:pi} replace
the row tests by the segment indicators, in the order
$(D_\mu(T),w(T))$ with the bits read in row order and $0<1$.
The column tests and their order stay fixed. We first prove the
coefficient assertion of Theorem~\ref{thm:descentpath}.

\begin{theorem}[Descent sets]\label{thm:refined}
The map $\rho_\mu$ is a permutation of $\T_\lambda$. Simultaneously
for all $D\subseteq\museams$,
\begin{equation}\label{eq:refined}
 [s_\lambda]\mathcal G_{\mu,D}(X;t)
  =\sum_{\substack{T\in\T_\lambda\\D_\mu(T)=D}}
               t^{A_{\mu'}(\rho_\mu T)}.
\end{equation}
\end{theorem}

The polynomial $\mathcal G_{\mu,D}(X;t)$ in
Theorem~\ref{thm:refined} is a shifted LLT polynomial. We use the
inversion convention of~\cite[Definition~3.2]{HHL}, introduced
in~\cite[\S5.2]{HHLRU}. For the relation to the original ribbon
formulation of Lascoux, Leclerc and Thibon~\cite{LLT}, see the
remark after Theorem~3.3 of~\cite{HHL}.
Put $\widehat D=\{(c+1,r):(r,c)\in D\}$ in French coordinates
on $\mu'$. In the notation of~\cite[Proposition 3.4]{HHL},
\begin{equation}\label{eq:ribbonshift}
 \mathcal G_{\mu,D}(X;t)
  =t^{-\sum_{(r,c)\in D}(\mu'_{c+1}-r)}
    G_{\nu(\mu',\widehat D)}(X;t).
\end{equation}
Indeed, the LLT statistic counts the attacking inversions before
subtracting the arms of the descents. The arm of the cell $(c+1,r)$
in $\mu'$ is $\mu'_{c+1}-r$. We use the filling definition on the
left throughout, so its nonnegative exponents also follow directly
from the column order of Section~\ref{sec:common}.

Schur positivity of each of these summands follows from
Grojnowski and Haiman~\cite[Corollary~6.9]{GroHai}.
When $\mu'$ has at most two columns, Haglund, Haiman and
Loehr~\cite[final remark of \S9]{HHL} observed that their
crystal operators preserve the descent set, so their Schur
rule applies to each summand separately.
Blasiak's rule for triples of skew shapes~\cite{Blasiak}
applies in the three-column case. Here we describe the
Schur coefficients for arbitrary $\mu$ and $D$ in terms of
a permutation of standard tableaux.

In the notation of the theorem the new tests are
\begin{equation}\label{eq:simplerecord}
 \segrec_T(f)=B_{w(T)}(f).
\end{equation}
The row order on these tests is the lexicographic order of
$(D_\mu(T),w(T))$ with the membership bits specified above.

Attach an independent variable $z_{r,c}$ to each gap of $\mu$
and put $\mathbf z^D=\prod_{(r,c)\in D}z_{r,c}$. The point of
using a single permutation for all $D$ is that
\[
 \sum_f \mathbf z^{D(f)}t^{I(f)}X^f
 =\sum_{\lambda\vdash n}s_\lambda[X]
       \sum_{T\in\T_\lambda}\mathbf z^{D_\mu(T)}t^{\beta_\rho(T)}.
\]
Putting $z_{r,c}=q^{\mu_r-c}$ gives $\HH_\mu[X;q,t]$ on the
left by~\eqref{eq:hhl}. On the right we get the formula of
Theorem~\ref{thm:main} with $\rho_\mu$ in place of $\pi_\mu$.
Corollary~\ref{cor:direct} gives a version for a single $T$ using
tests indexed entirely by filling data. In Section~\ref{sec:strips}
we take the coefficient of $\mathbf z^D$ instead and retain the
summands of maximal first row.

For the corresponding multivariate refinement compare the
multi-$t$ Macdonald polynomial of Lee, Oh and Rhoades~\cite[(2.1)]{LOR}
for the shape $\mu'$. In their notation the LLT parameter is our $t$,
and the variable for a gap $(r,c)$ is replaced by
$t_i^{\,\mu_r-c}$, where $c_i=(c+1,r)$.

\subsection{Which sets of cuts attain the dimension bound?}
Fix $\alpha,b$ and use the column order of Section~\ref{sec:common}.
The leading word of a function is its first nonzero position.
For $L\subseteq\F_\alpha$ write
\[
 U(L)=\Span\{B_f:f\in L\},\qquad
 T_b=\{g:I(g)\le b\},\qquad d(L)=\dim(U(L)\cap\bfil_b).
\]
Row reduction identifies the dimension of any space of functions
with the number of its possible leading words. By the triangular
bases in Lemmas~\ref{lem:long} and~\ref{lem:mixedbasis},
the leading words of $U(L)$ and $\bfil_b$ are $L$ and $T_b$,
respectively. Hence
\begin{equation}\label{eq:costineq}
 d(L)\le |L\cap T_b|,
\end{equation}
with equality precisely when every $f\in L\cap T_b$ leads some
function in $U(L)\cap\bfil_b$.

For Theorem~\ref{thm:refined} we need equality for every initial
segment of the order on descent sets. It need not hold for an
arbitrary restriction on the allowed descents, even for a square.

There is a useful projection associated with this bound. With all
spaces taken on $M_\alpha$, set
\[
 N_b=\Span\{B_g:I(g)>b\},\qquad M_\alpha=\bfil_b\oplus N_b,\qquad
 p_b:M_\alpha\longrightarrow\bfil_b\quad\text{along }N_b.
\]
Indeed, the $G_g$ for $I(g)\le b$ give a triangular basis of
$\bfil_b$, and the remaining $B_g$ supply precisely the missing
leading words.

\begin{lemma}[Unions and intersections]\label{lem:lattice}
Equality holds in~\eqref{eq:costineq} if and only if
$p_b U(L)\subseteq U(L)$. Consequently the sets attaining equality
are closed under finite unions and intersections.
\end{lemma}
\begin{proof}
In the $B$-basis, $U(L)\cap N_b=U(L\setminus T_b)$. Hence
\begin{align*}
 d(L)=|L\cap T_b|&\quad\Longleftrightarrow\quad
 U(L)=(U(L)\cap\bfil_b)\oplus U(L\setminus T_b)\\
 &\quad\Longleftrightarrow\quad p_b U(L)\subseteq U(L).
\end{align*}
The direct sum is always contained in $U(L)$ and has dimension
$d(L)+|L\setminus T_b|$, proving the first equivalence. For the
second, write $u=p_bu+(u-p_bu)$ in the ambient direct sum. Sums and
intersections of $p_b$-stable spaces are $p_b$-stable, and for the
coordinate spaces $U(L)$ these operations correspond to unions and
intersections of the index sets.
\end{proof}

\begin{example}\label{ex:cost}
For $\mu=(2,2)$ and $\alpha=(3,1)$ take $L$ to forbid a strict
ascent in the bottom row. Then $U(L)$ imposes invariance under
the bottom swap by~\eqref{eq:segments}, and $\bfil_0$ under both
column swaps. These swaps generate $\Sym_4$, so $d(L)=1$ at $b=0$,
whereas $L\cap T_0=\{1211,1121\}$. Forbidding the ascent in the
top row instead still gives $d(L)=1$, but now $L\cap T_0=\{1121\}$.
The latter restriction allows the initial segment $00,01$ in the bit
order, whereas the former allows $00,10$.
\end{example}

For $e=(R,C)\in\museams$ put
$n_e(J)=\#\{(r,c)\in J:r\le R,\ c\le C\}$.
\begin{lemma}[Northwest rectangles]\label{lem:nw}
For every gap $e=(R,C)\in\museams$ and every integer $a\ge0$, the set
$L_e(a)=\{f:n_e(D(f))\le a\}$ attains equality in~\eqref{eq:costineq}.
\end{lemma}
\begin{proof}
\para{Encoding the rectangle}
We first truncate the diagram. We then add cells so that a single
extra ascent in the rectangle outweighs every possible change in $Q$
on the truncated diagram, while $I$ on that diagram is preserved.
By~\eqref{eq:segments} we have
$U(L_e(a))=\sum_{n_e(J)\le a} S_J$.
Truncate the diagram after column $C+1$, obtaining $\nu$.
Since $C<\mu_R$, its first $R$ rows all have length $C+1$. Append $M>h_\nu=n(\nu')$
cells to each of them to get $\theta$. For a filling $f$ of $\nu$
let $\bar f$ fill all added cells with a new smallest color. Then
\begin{align}
 I_\theta(\bar f)&=I_\nu(f),\qquad
 Q_\theta(\bar f)=Q_\nu(f)+M n_e(D(f)),\notag\\
 Q_\theta(\bar f)\le Ma+h_\nu
 &\quad\Longleftrightarrow\quad n_e(D(f))\le a.
 \label{eq:augcost}
\end{align}
There is no ascent across the boundary, and the new columns
contribute zero to $I$. The equivalence uses $0\le Q_\nu\le h_\nu<M$.

For $f\in L_e(a)\cap T_b$ on $\nu$, take the content of $\bar f$
and the same vertical coordinates on $\theta$ as on $\mu$.
Theorem~\ref{thm:dimension} with $F=\fil^\circ$ gives equality
in~\eqref{eq:costineq} for the bound $Q_\theta\le Ma+h_\nu$.
Hence $\bar f$ leads a function
in $\fil^\circ_{Ma+h_\nu}\cap\bfil_b$ on $\theta$. Restrict to
fillings having the prescribed added cells. The induced order is
the old order on $\nu$, so $f$ still leads. Each segment indicator
restricts to zero or to a segment indicator after deleting the new
letters, with at most $a$ cuts in the rectangle since each such cut
costs at least $M$. For a column test each deleted column supplies
only a scalar, so by Lemma~\ref{lem:fiber} the column degree cannot
increase. This proves equality on $\nu$ for every content and $b$.

\para{Restoring the omitted columns}
For a target filling $fg$ of $\mu$,
write $f$ for the left part on $\nu$ and $g$ for the right part.
Take a left function $u_f$ leading at $f$ as just constructed, using
column degree at most $I_\nu(f)$. On the right take the test
$G_g$ of Lemma~\ref{lem:columns}. In the first right column we
keep the boundary colors of the target $f$ fixed, even when
evaluating $u_fG_g$ at a different filling. Extend the product by
zero off the prescribed division of the content. Products of column
tests on the two parts are column tests on the whole diagram, so
\[
 \deg_{\bfil}(u_f G_g)
 \le \deg_{\bfil}u_f+\deg_{\bfil}G_g
 \le I_\nu(f)+\bigl(I_\mu(fg)-I_\nu(f)\bigr)=I_\mu(fg),
\]
where degree means the least step containing the function.
Expanding $G_g$ in singleton indicators, each product with a left
segment indicator is obtained by cutting at the boundary and at
every gap to its right. Those cuts do not meet the rectangle.
Thus $u_fG_g\in U(L_e(a))$. It leads at $fg$. Indeed the right column
multisets are fixed, so an earlier filling in its support would
first give an earlier left word or, with the left word fixed,
an earlier right word. Both are excluded. This constructs every
required leading word on $\mu$.
\end{proof}

\begin{example}
Let $\mu=(5,4,2)$ and $e=(2,2)$. Write a slash between rows.
Truncating $12321/2131/12$ gives $f=123/213/12$ of shape
$\nu=(3,3,2)$. The first two rows contain three ascents, the last
row one. With $h_\nu=7$ choose $M=8$. Raising all old letters by
one and appending $1$'s gives
\[
 \bar f=(234\,1^8)/(324\,1^8)/23,\qquad
 \begin{aligned}
 Q_\theta(\bar f)&=(10+9)+9+1=5+8\cdot3=29,\\
 I_\theta(\bar f)&=1=I_\nu(f).
 \end{aligned}
\]
Thus the bound $8a+7$ first admits $\bar f$ at $a=3$. When we
restore $g=21/1$, the column $2,1$ is read with left neighbor $3$
at its first step. The lower $1$ precedes $2$ in that order, so
this column adds one and the last adds zero, giving $I_\mu(fg)=2$.
\end{example}

\para{The order on descent sets}
Compare two subsets of $\museams$ by
\[
 D\unlhd_\mu E\quad\Longleftrightarrow\quad
 n_e(D)\le n_e(E)\quad\text{for every }e\in\museams.
\]
Only rectangles whose southeast corner is a gap enter the definition.
At the first differing bit $e$ in row order, all other bits of its
northwest rectangle agree. Hence $D\unlhd_\mu E$ and $D\ne E$ force
$D_e=0$ and $E_e=1$. This proves antisymmetry and shows that the
bit order is a linear extension. The comparison also contains set
inclusion.

Let $\mathcal I$ be a lower ideal of this order. On the full labeling
space put $S(\mathcal I)=\sum_{E\in\mathcal I}S_E$. On content
$\alpha$ we have
\begin{equation}\label{eq:lex}
 L(\mathcal I)=\{f:D(f)\in\mathcal I\}
   =\bigcup_{E\in\mathcal I}\ \bigcap_{e\in\museams}L_e(n_e(E)),
 \qquad S(\mathcal I)^{H_\alpha}=U(L(\mathcal I)).
\end{equation}
The first equality of sets uses the lower ideal condition, taking
$E=D(f)$ in one direction. The intersection for an empty gap set is
$\F_\alpha$. The space identity follows from~\eqref{eq:segments} and
closure under taking subsets. In characteristic zero, averaging makes
invariants commute with sums of submodules. By Lemmas~\ref{lem:lattice}
and~\ref{lem:nw},
\begin{equation}\label{eq:idealdim}
 \dim\bigl(S(\mathcal I)\cap\bfil_b\bigr)^{H_\alpha}
   =\#\{f\in\F_\alpha:D(f)\in\mathcal I,\ I(f)\le b\}.
\end{equation}

\begin{proof}[Proof of Theorem~\ref{thm:refined}]
We identify the row basis on $V^*=V_\lambda^*$. On $M_\lambda$,
$S_J$ consists of the invariants for the group permuting positions
inside each segment cut out by $J$. This group acts on the positions
of the color words, whereas $H_\lambda$ acts on the labels of
$\Omega$. Restriction gives the full fixed space in $V^*$, since we
can extend a fixed functional and average its extensions. Let
$\gamma$ be the composition of segment lengths in row order. Its
proper partial sums are the cuts in $J$ together with the row
boundaries. By Young's rule and standardization~\cite[Proposition~7.18.7
and Exercise~7.90(a)]{Sta}, the dimension of this fixed space is
\[
 |\SSYT(\lambda,\gamma)|=\#\{T\in\T_\lambda:D_\mu(T)\subseteq J\}.
\]
The indicated $\segrec_T$ belong to this space by subdivision and
are independent by~\eqref{eq:triangular}. Summing over
$J\in\mathcal I$ gives
\begin{equation}\label{eq:idealbasis}
 S(\mathcal I)[\lambda]=\Span\{\segrec_T|_V:D_\mu(T)\in\mathcal I\}.
\end{equation}
With all descent sets allowed, the two lists are bases by this identity
and Lemma~\ref{lem:basis}. Lemmas~\ref{lem:first} and~\ref{lem:flags}
therefore give a permutation.

For the initial ideal $\mathcal I_J=\{E:E\le_{\rm lex}J\}$, put
$S_{\le J}=S(\mathcal I_J)$. Using~\eqref{eq:idealdim}, Frobenius
reciprocity, Lemma~\ref{lem:restrict} and~\eqref{eq:prefixrank} in
turn, we obtain
\begin{align*}
 \sum_{\substack{D(f)\le_{\rm lex}J\\I(f)\le b}}X^f
 &=\sum_\alpha X^\alpha\dim(S_{\le J}\cap\bfil_b)^{H_\alpha}
     =\Frob(S_{\le J}\cap\bfil_b)\\
 &=\sum_{\lambda\vdash n}s_\lambda[X]\,
     \dim\bigl(S_{\le J}[\lambda]\cap\bfil_b[\lambda]\bigr)\\
 &=\sum_{\lambda\vdash n}s_\lambda[X]\,
     \#\{T\in\T_\lambda:D_\mu(T)\le_{\rm lex}J,\ \beta_\rho(T)\le b\}.
\end{align*}
The sum over $\alpha$ is over weak compositions of $n$ in any fixed
finite alphabet. Subtract the preceding initial segment and then the
step $b-1$, using zero before each first step. The resulting equality
counts $D=J$ and second degree exactly $b$. Multiplication by $t^b$
and summation over $b$ give~\eqref{eq:refined}.
\end{proof}

\subsection{A matching that preserves the descent set}\label{sec:descentmatching}
We now use the projections from Lemma~\ref{lem:lattice} to build
the bijection. The construction does not require the Schur
coefficients in~\eqref{eq:refined}.

\begin{proof}[Proof of Theorem~\ref{thm:descentpath}]
The permutation assertion was proved above. For $f\in\F_\alpha$ put
\begin{equation}\label{eq:projected}
 H_f=p_{I(f)}B_f=B_f+\sum_{I(g)>I(f)}a_{fg}B_g.
\end{equation}
These functions form a basis by unitriangularity in $I$. For each
$e\in\museams$, apply Lemmas~\ref{lem:nw} and~\ref{lem:lattice} to
$L_e(n_e(D(f)))$. The projection preserves the span of this set
of $B$-vectors, so
\[
 a_{fg}\ne0\quad\Longrightarrow\quad D(g)\unlhd_\mu D(f)
        \quad\Longrightarrow\quad D(g)\le_{\rm lex}D(f).
\]
Consequently $H_f\in S_{\le D(f)}^{H_\alpha}\cap\bfil_{I(f)}$.
For a row prefix the $H_f$ with $D(f)\le_{\rm lex}J$ form a basis
of $S_{\le J}^{H_\alpha}$, by~\eqref{eq:lex} and independence.
Likewise the $H_f$ with $I(f)\le b$ form a basis of $\bfil_b$
on $M_\alpha$, by Lemma~\ref{lem:mixedbasis}.

For each $T$ take an integral balanced packet $z_T^\circ$ whose
first responses are $T$ for the segment tests and $\rho_\mu T$ for
the column tests. Such packets exist by Lemma~\ref{lem:flags}.
Set $Z^\circ_{P,T}=\mathcal R_P z_T^\circ$.
As in Lemma~\ref{lem:duallin}, the $z_T^\circ$ are a basis of
$V_\lambda$ with dual basis adapted to both prefix orders.
Apply~\eqref{eq:allmult} to $M,S_{\le J},\bfil_b$,
using~\eqref{eq:idealbasis} and~\eqref{eq:colspan}. It follows
that the $Z^\circ_{P,T}$ form a basis of $W_\alpha$ and that the
dual vectors with $D_\mu(T)\le_{\rm lex}J$, respectively
$\beta_\rho(T)\le b$, form bases of the same two steps as above.
In particular
\begin{equation}\label{eq:descentedge}
 \resp{H_f}{Z^\circ_{P,T}}\ne0\quad\Longrightarrow\quad
 D_\mu(T)\le_{\rm lex}D(f),\qquad \beta_\rho(T)\le I(f).
\end{equation}

Join $f$ to $(P,T)$ exactly when the response is nonzero.
The response matrix pairs two bases, so a nonzero term of its
determinant gives a perfect matching. The two descriptions of each
row prefix give equal numbers of vertices on the two sides through
every $J$. Thus no edge of a perfect matching can cross a row prefix
strictly downwards, since no edge crosses it upwards. Applying the
same argument to the column steps forces equality also in the second
comparison in~\eqref{eq:descentedge}. Every perfect matching therefore
gives the required bijection. Summing over $P$ gives the stated
identity.

For a deterministic choice, use the elimination of
Section~\ref{sec:deterministic} with the ordered segment tests in
place of the marked row tests. Its two elimination steps apply
because both lists are bases on $V_\lambda$. Use the augmenting
path convention of the same section on this single graph, with
the segment order for $T$.
\end{proof}

\noindent\emph{Example.}
Take $\mu=\alpha=(2,1)$, with coordinates in the order $112,121,211$.
Here $I=(0,0,1)$ and the rows of the first matrix below are the
$B_f$. Since $\bfil_0=\{(u,v,u):u,v\in\Q\}$ and $N_0=\Q(0,1,1)$,
the projected rows are obtained by adding the last row to the first.
The three pairs $(P,w(T))$ are $(112,111),(11/2,112),(11/2,121)$,
with a slash between rows. For the first pair recolor the unique
one-row word. For the other two use $112-211$ and $121-211$ as
witnesses. We obtain
\[
 B=\begin{pmatrix}1&0&0\\0&1&0\\0&1&1\end{pmatrix},\quad
 HZ^\circ=
 \begin{pmatrix}1&1&1\\0&1&0\\0&1&1\end{pmatrix}
 \begin{pmatrix}1&1&0\\1&0&1\\1&-1&-1\end{pmatrix}
 =\begin{pmatrix}3&0&0\\1&0&1\\2&-1&0\end{pmatrix}.
\]
The unique matching takes the rows to columns $1,3,2$. The three
labels $(D,I)$, with $D$ written as a single bit, are
$(0,0),(1,0),(0,1)$ on both sides in this matching.

\subsection{Which orders give the same weights?}\label{sec:extensions}
An order on the descent sets specifies the order of whole groups of
row tests. The order within each group is a separate choice.

\begin{proposition}\label{prop:extensions}
Choose any linear extension of $\unlhd_\mu$ for the groups and any
order within each group. The refined formula~\eqref{eq:refined} holds
with the resulting pairing. If the orders within the groups are kept
fixed, the degree of each individual tableau is independent of the
linear extension.
\end{proposition}
\begin{proof}
Every initial segment of the extension is a lower ideal, so
\eqref{eq:idealdim} and~\eqref{eq:idealbasis} give the first assertion
by the same two differences as before.

Write $r_T=\segrec_T|_{V_\lambda}$, $F=\bfil_b[\lambda]$,
$W_{\mathcal I}=S(\mathcal I)[\lambda]$ and
$E_D=\Span\{r_T:D_\mu(T)=D\}$. Let $\operatorname{pr}_D$ be
coordinate projection onto $E_D$ in the $r_T$-basis. If $\mathcal I$
is the set of groups preceding $D$, then
\[
 \dim\operatorname{pr}_D\bigl(F\cap(W_{\mathcal I}+E_D)\bigr)
  =\dim\bigl(F\cap(W_{\mathcal I}+E_D)\bigr)-\dim(F\cap W_{\mathcal I})
  =\sum_{j\le b}[s_\lambda t^j]\mathcal G_{\mu,D}.
\]
The first equality computes the kernel. The second follows
from~\eqref{eq:prefixrank} and the first assertion. The strict
predecessors of $D$ in the partial order form the smallest possible
$\mathcal I$, since one may place them first and then $D$. The
projected spaces all contain the one for this smallest choice, and all
have the same dimension. They therefore coincide. For $T$ in group
$D$, let $E_{<T}$ be the span of its predecessors within that group.
By~\eqref{eq:weightcriterion}, the new degree is at most $b$ exactly
when
\[
 r_T\in E_{<T}+\operatorname{pr}_D\bigl(F\cap(W_{\mathcal I}+E_D)\bigr).
\]
Indeed one obtains this criterion by projecting along $W_{\mathcal I}$,
and conversely one lifts the projected vector with an error in
$W_{\mathcal I}$. This proves the second assertion for every $b$.
\end{proof}

\begin{example}[A row end is not a gap]\label{ex:rowend}
Let $\mu=(3,2)$. For the gaps $(1,1),(1,2),(2,1)$, in this order,
\[
 \begin{array}{cccccc}
 \toprule
 w(T)&D_\mu(T)&n_{11}&n_{12}&n_{21}&|D_\mu(T)|\\
 \midrule
 11212&011&0&1&1&2\\
 12121&100&1&1&1&1\\
 \bottomrule
 \end{array}
\]
Thus $011\unlhd_\mu100$. Counting also the rectangle ending at
$(2,2)$ would add the last column as a comparison and make the two
groups incomparable. To see the effect of interchanging them, take
$\lambda=(3,2)$. In the order $11122,11212,11221,12112,12121$
of the packets $p_S$, write $e_i$ for the coordinate vectors.
The first two row tests span $W=\Span(e_1,e_2+e_3)$ and the next
two tests are
\[
 x=r_{11212}=e_2,\qquad y=r_{12121}=-e_1+e_2+e_3+e_4+e_5.
\]
Directly from the placements, $\bfil_0[\lambda]=\Span(e_3+e_4+e_5,e_4)$
and $x=C_{11122}|_V/2\in\bfil_1[\lambda]$. Thus
$x-y\in W+\bfil_0[\lambda]$, whereas $(0,1,-1,0,1)$ annihilates this
sum and takes value $1$ on both $x$ and $y$.
By~\eqref{eq:weightcriterion} whichever occurs first gets degree $1$
and the other gets degree $0$. Each group has only one tableau.
The interchange changes both Schur coefficients predicted by the
rule, although both groups have $Q=2$ and the sum weighted by $q^Q$
is unchanged. We can check the two coefficients directly. For $011$
there is just one word $11212$ of content $(3,2)$ and no word of
content $(4,1)$. For $100$ the corresponding lists are $12121,12211$
and $12111$. By~\eqref{eq:triple} only $11212$ has $I=1$, and the
other three have $I=0$. Taking the two-letter difference as at the
start of this section gives
\[
 \bigl([s_{(3,2)}]\mathcal G_{\mu,011},[s_{(3,2)}]\mathcal G_{\mu,100}\bigr)
  =(t-0,2-1)=(t,1).
\]
\end{example}

\subsection{A formulation using only filling records}\label{sec:allwords}
The refined rule has a version in which the tests on a given $T$ do
not refer to the other standard tableaux. On the row side use all
$B_f$, $f\in\F_\lambda$, ordered by $(D(f),f)$ with the same bit
convention and with the row-order word used to compare fillings.
Ask for the first difference at $f=w(T)$.

On the column side each cell independently selects a subset of the
cells strictly above it. For each column record the multiset of pairs
\[
             (\text{color of the cell},\,\text{size of its selection}).
\]
A profile $\gamma$ consists of one such multiset per column.
Write $C_\gamma$ for the number of ways to obtain the profile, and
$|\gamma|$ for the sum of the sizes selected. Extend the counts
additively to multisets. Let $P,Q$ range over multisets of words
in $\F_\lambda$, each word used at most $L$ times in each multiset,
with $L$ as in~\eqref{eq:bound}. Require $E_j(P)=E_j(Q)$ for every
$j$ and require the first difference of the $B_f$ counts in the
order above to occur at $f=w(T)$. Put
\begin{equation}\label{eq:alternative}
 B^\circ_\mu(T)=
    \min_{P,Q}\ \max_{\gamma:\,C_\gamma(P)\ne C_\gamma(Q)}
           (v-|\gamma|).
\end{equation}
For fixed $P,Q$, the maximum counts the unselected vertical pairs
in a smallest profile distinguishing $P$ from $Q$. The minimum
makes this first distinguishing size as large as possible.
The profile with every available cell selected recovers the entire filling, so some column
profile must distinguish distinct multisets.

\begin{corollary}\label{cor:direct}
One has $B^\circ_\mu(T)=v-A_{\mu'}(\rho_\mu T)$, and hence
\[
 K_{\lambda\mu}(q,t)=
   \sum_{T\in\T_\lambda}q^{A_\mu(T)}t^{B^\circ_\mu(T)} .
\]
\end{corollary}

\begin{proof}
The proof of Theorem~\ref{thm:refined} gives an expansion of $B_f|_V$
in $\segrec_S|_V$ with $D_\mu(S)\subseteq D(f)$. Suppose a nonzero
coefficient has $w(S)>_{\rm lex} f$ and choose the largest such word.
Evaluation on $p_S$ kills all earlier terms by~\eqref{eq:triangular}
and gives one on $\segrec_S$. Yet $B_f(p_S)=0$ since $f$ is the
largest word in the support of $B_f$. This contradiction shows that
every term also satisfies $w(S)\le_{\rm lex}f$. Both comparisons
respect the order of the tests. Inserting the extra tests therefore
preserves the prescribed first difference.
Apply the bound of Section~\ref{sec:witness} to the two bases
$(\segrec_T|_V)$ and $(C_U|_V)$. Splitting the resulting integral
witness into its positive and negative parts gives admissible
$P,Q$ attaining the latest first column response $\rho_\mu T$.

The profiles of size at most $b$ span $\bfil_b$ on $M_\lambda$.
Indeed, on a fiber of fixed column contents the products
$\prod_i\binom{\eta_i}{k_i}$ with $\sum k_i\le b$ span the
polynomials of the specified degree at $y_r=r-1$. Symmetrizing within
each color in each column gives, up to a positive factor, exactly the
profile counts. Conversely each such count has that expression.
It follows from~\eqref{eq:colspan} that vanishing of all profiles of
size at most $b$ on a difference in $V$ is equivalent to vanishing of
all column records of degree at most $b$. The latest possible first
difference has degree $A_{\mu'}(\rho_\mu T)$. Taking its complement in
$v$ gives~\eqref{eq:alternative}.
\end{proof}

\begin{example}
Return to $\lambda=(4,2)$ and $\mu=(3,3)$ at the beginning of this
section. For $w(T)=112112$ we have $w(\rho_\mu T)=111122$.
Since $A_\mu(T)=2$ and $v=3$, the summands given by $\pi_\mu$ and
$\rho_\mu$ in the original normalization are $q^2t^2$ and $q^2t^3$,
respectively. For $121211$ these two summands are interchanged.
\end{example}

\section{Hooks and the Hall--Littlewood specialization}\label{sec:hooks}

For a hook $\lambda=(n-k,1^k)$ Macdonald's product
formula~\cite[\S6, item~(6)]{Mac88} reads
\[
 K_{(n-k,1^k),\mu}(q,t)=[u^k]\prod_{(r,c)\in\mu\setminus\{o\}}
       (t^{r-1}+u q^{c-1}).
\]
Which term in this product belongs to a given tableau under
$\rho_\mu$? In $S(T)$ replace each $(r,c)$ with $c>1$ by
$(r,\mu_r-c+2)$, leaving the first column fixed. Choose
$u q^{c-1}$ at the resulting cells and $t^{r-1}$ elsewhere,
as follows from Theorem~\ref{thm:hook}. For instance,
when $\mu=(5,2)$ and $w(T)=1123111$, the selected cells $(1,3)$
and $(1,4)$ give modified weight $q^{3+2}t^0$.

We prove the theorem by a change of basis preserving each row
prefix. Corollary~\ref{cor:hookelw} gives a termwise bijection
to the standard fillings of Egge, Loehr and Warrington~\cite{ELW}.
We also determine which orders within each descent class preserve
the individual degrees. At $q=0$ we compare the two rules with
cocharge, giving explicit bijections for hooks and for
$\lambda=(n-2,2)$.

\subsection{Selected cells and exterior powers}\label{sec:selected}
Fix $\lambda=(n-k,1^k)$, put $H=\ell(\mu)$ and write $S=S(T)$
as in Theorem~\ref{thm:hook}. For $s=(r,c)\in\mu$ put
\[
 \omega_\mu(s)=\begin{cases}
  0&c=1,\\
  \mu_r-c+1&c>1,
 \end{cases}
 \qquad d(S)=\sum_{(r,c)\in S}(r-1).
\]
Since the nonunit letters in $w(T)$ increase strictly,
\begin{equation}\label{eq:hookD}
 D_\mu(T)=\{(r,c-1):(r,c)\in S,\ c>1\},\qquad
 A_\mu(T)=\sum_{s\in S}\omega_\mu(s).
\end{equation}
For the second degree use the dual of the usual exterior-power model
of a hook Specht module~\cite[(3) and the reference there]{DH}.
Let $E=\Q^\mu/\Q\mathbf1$ be the space of functions on the word
positions, identified with the cells of $\mu$, modulo constants.

\begin{lemma}\label{lem:hookwedge}
For $f\in\F_\lambda$ let $x_i(f)$ be the position of its unique
letter $i+1$, $1\le i\le k$. There is an isomorphism
\[
 \bigwedge\nolimits^k E\longrightarrow V_\lambda^*,\qquad
 g_1\wedge\cdots\wedge g_k\longmapsto
  \left.\left(f\longmapsto\prod_{i=1}^k g_i(x_i(f))\right)\right|_{V_\lambda}.
\]
Under this identification, with the factors ordered in row order,
\begin{equation}\label{eq:hooksuffix}
 r_S:=\segrec_T|_{V_\lambda}=\bigwedge_{(r,c)\in S}F_{r,c},\qquad
 F_{r,c}(i,j)=[i=r][j\ge c].
\end{equation}
\end{lemma}
\begin{proof}
For $U\in\T_\lambda$ write $S(U)=\{y_1,\ldots,y_k\}$ in row order
and $y_0=o$. The only possibly nonsingleton column of $U$ is the
first, with entries at positions $y_0,\ldots,y_k$. Set $g_0=1$.
Alternating in these positions as in~\eqref{eq:polyt} gives
\[
 \sum_f p_U(f)\prod_{i=1}^k g_i(x_i(f))
 =\det[g_i(y_j)]_{i,j=0}^k
 =\det[g_i(y_j)-g_i(o)]_{i,j=1}^k.
\]
For the last equality subtract the first column from the others.
The expression is alternating and multilinear in the classes of
$g_i$ modulo constants. The wedges of the point indicators away
from $o$ give the basis dual to $(p_U)_U$.

After the cuts in~\eqref{eq:hookD} a segment containing a letter
larger than $1$ starts with that letter and contains only $1$'s
thereafter. Prescribing the position of each such letter within its
own segment, with no further restriction, is equivalent to prescribing
all the segment contents. In a row with selected columns
$c_1<\cdots<c_s$, the segment indicators for these letters are
$F_{r,c_1}-F_{r,c_2},\ldots,F_{r,c_{s-1}}-F_{r,c_s},F_{r,c_s}$.
Their wedge is the wedge of the suffix indicators,
proving~\eqref{eq:hooksuffix}. The empty wedge is $1$.
\end{proof}

\begin{proof}[Proof of Theorem~\ref{thm:hook}]
It remains to compute $\beta_\rho$. Make the change
\begin{equation}\label{eq:hookchange}
 L_{r,c}(i,j)=[j\ge c]\binom{i-1}{r-1}
  =\sum_{s=r}^{\mu'_c}\binom{s-1}{r-1}F_{s,c}(i,j),
 \qquad L_S=\bigwedge_{(r,c)\in S}L_{r,c}.
\end{equation}
The indicator $[j\ge c]$ is a polynomial in the horizontal coordinate
$j-1$ by interpolation. The binomial is a polynomial of degree $r-1$
in the vertical coordinate $i-1$. Since the letters $2,\ldots,k+1$
each occur once, the product in Lemma~\ref{lem:hookwedge} is a
polynomial in the coordinates of their labels, invariant under
permutations of the labels of color $1$. Thus $L_S\in\bfil_{d(S)}[\lambda]$.

The diagonal term of $L_S$ is $r_S$ with coefficient $1$. Every other
nonzero term moves one or more selected cells down in their own
columns, with distinct final positions. Its value of $d$ increases
strictly. If a move occurs outside the first column, the first change
in the descent bits deletes a $1$ by~\eqref{eq:hookD}. Indeed, in
every column the number selected in an initial interval can only
decrease. Thus the first changed cell outside the first column loses
its selection. If only first-column cells move, the bits stay fixed
and the first changed letter becomes $1$. In both cases the resulting
tableau is earlier. Consequently the $L_S$ and $r_S$ have the same
span on every row prefix.

For the column steps, apply~\eqref{eq:hookD} on $\mu'$. Reverse the
cells after the first cell of each row of $\mu'$ and transpose back
to $\mu$. This bijects selected sets and takes the first degree on
$\mu'$ to $d$ on $\mu$. Hence
\begin{align*}
 \dim\bfil_b[\lambda]&=\#\{U\in\T_\lambda:A_{\mu'}(U)\le b\}
     =\#\{S:d(S)\le b\}\\
 &=\dim\Span\{L_S:d(S)\le b\}.
\end{align*}
The first equality is~\eqref{eq:colspan}, the last is triangularity.
The span on the right is contained in the space on the left, so
they are equal. In this common basis the current vector belongs to
the sum of the preceding prefix and $\bfil_b[\lambda]$ exactly when
$d(S)\le b$. Formula~\eqref{eq:weightcriterion} finishes the proof.
\end{proof}

\begin{corollary}[A fixed descent set]\label{cor:hookD}
For $D\subseteq\museams$ put $d_D=\sum_{(r,c)\in D}(r-1)$. Then
\begin{equation}\label{eq:hookcoeff}
 [s_{(n-k,1^k)}]\mathcal G_{\mu,D}(X;t)
    =t^{d_D}e_{k-|D|}(t,t^2,\ldots,t^{H-1}),
\end{equation}
where $e_0=1$ and the elementary symmetric function is zero outside
the range $0\le k-|D|\le H-1$.
\end{corollary}
\begin{proof}
The selected cells off the first column are prescribed
by~\eqref{eq:hookD}. The remaining $k-|D|$ cells can be chosen
freely in rows $2,\ldots,H$ of the first column. Their degrees are
$1,\ldots,H-1$. Apply Theorems~\ref{thm:refined} and~\ref{thm:hook}.
\end{proof}

When $k=|D|$ the right side of~\eqref{eq:hookcoeff} is
$t^{d_D}$. We will use this case in Section~\ref{sec:strips}
to compute the coefficient of a single column.

Haglund, Haiman and Loehr~\cite[Proposition~6.1 and (51)]{HHL}
recover the hook product by superization. For cell selections in
Macdonald cumulants see Do\l\k{e}ga~\cite[Theorem~6.1]{Dol}.
Egge, Loehr and Warrington~\cite[\S9, Theorem~24]{ELW} express
the hook coefficient as a sum over standard fillings with a specified
inverse descent set. Related hook extractions for LLT polynomials
and their cumulants appear in Huh, Nam and Yoo~\cite[Proposition~A.2]{HNY}
and Do\l\k{e}ga and Kowalski~\cite[Theorems~27--28]{DK}. We can
identify the filling in the rule of~\cite{ELW} for each individual
tableau in Theorem~\ref{thm:hook}.

\begin{corollary}[Comparison with standard fillings]\label{cor:hookelw}
Read the French diagram of $\mu'$ from the top row down, each row
from left to right. There is a bijection $T\mapsto\sigma_T$ from
$\T_{(n-k,1^k)}$ to bijective fillings of $\mu'$ whose reading words
$w$ satisfy $\Des(w^{-1})=\{n-k,\ldots,n-1\}$. It has
\[
 \Des(\sigma_T)=\widehat{D_\mu(T)},\qquad
 \bigl(\maj(\sigma_T),\inv(\sigma_T)\bigr)=\bigl(A_\mu(T),\beta_\rho(T)\bigr).
\]
\end{corollary}
\begin{proof}
Map the selected cells to marked cells of $\mu'$ by
\[
 (r,c)\longmapsto\begin{cases}
 (c,r),&c>1,\\
 (1,H+1-r),&c=1.
 \end{cases}
\]
The possible marks are all cells except the last in reading order.
In that order fill the unmarked cells with $1,\ldots,n-k$ and the
marked cells with $n,n-1,\ldots,n-k+1$. The last letter is $n-k$.
Conversely, the inverse descent condition forces the two subwords
$1,\ldots,n-k$ and $n,\ldots,n-k$ in the indicated orders. Their
common last letter must end the word, so the positions of the $k$
largest entries recover the marks and hence $T$.

A cell exceeds every later entry if marked and is smaller than every
later entry otherwise. Thus the descents are precisely the marks
above the bottom row, as in~\eqref{eq:hookD}. A mark $(c,r)$ above
that row contributes $\mu_r-c+1$ to $\maj$. Its attacking inversions
to the right cancel its arm, leaving the $r-1$ cells strictly to its
left in the row below. A bottom mark $(1,H+1-r)$ contributes just
the $r-1$ inversions to its right. Summing gives the two degrees by
Theorem~\ref{thm:hook}.
\end{proof}

\begin{example}[Two weights of a hook]\label{ex:hookweights}
Return to $\mu=(5,2)$, $\lambda=(5,1,1)$ and $w(T)=1123111$.
Theorem~\ref{thm:hook} gives $\beta_\rho(T)=0$. To check $\beta_\pi(T)$,
put $U=U_{\prec T}$ in~\eqref{eq:pi}. The space $V_\lambda$ has
dimension $\binom62=15$. In the order $(A_\mu,w)$ the ten preceding
words are
\[
 \begin{array}{ccccc}
 1111123&1111231&1111213&1112131&1112113\\
 1112311&1121131&1121113&1121311&1211131.
 \end{array}
\]
Here are the ranks before and after adjoining $R_T$, computed on
the $p_S$ as in Example~\ref{ex:fivecheck}.
\[
 \begin{array}{cccc}
 \toprule
 b&\dim\bfil_b[\lambda]&\dim(U+\bfil_b[\lambda])&
 \dim(U+\bfil_b[\lambda]+\Q R_T)\\
 \midrule
 0&6&14&15\\
 1&14&15&15\\
 \bottomrule
 \end{array}
\]
Thus~\eqref{eq:weightcriterion} gives $\beta_\pi(T)=1$. The two terms
in the modified normalization are $q^5$ for $\rho$ and $q^5t$ for $\pi$.
\end{example}

\subsection{Orders within a descent class}\label{sec:hookorders}
Fix the bit order of the groups and write
$J(S)=\{r:(r,1)\in S\}\subseteq\{2,\ldots,H\}$. In a given group
the selected cells off the first column are fixed. Let $T_S$ be
the tableau indexed by $S$.

\begin{proposition}\label{prop:hookorders}
The individual degrees $d(S)$ of Theorem~\ref{thm:hook} are preserved
by a choice of orders within the groups if and only if, whenever
$r\in J(S)$, $r<H$ and $r+1\notin J(S)$, the tableau obtained by
replacing $r$ by $r+1$ in $J(S)$ comes before $T_S$.
\end{proposition}
\begin{proof}
In~\eqref{eq:hookchange} the terms changing any selection off the
first column belong to earlier groups. A set of distinct first-column
destinations obtained by moving down can be reached by successive
allowed one-step moves. Indeed, sort the initial and final rows in
increasing order. Each final row is at least its corresponding
initial row, since the number selected in every top interval can
only decrease. Move the bottom selection first and proceed upwards.
The stated condition therefore makes the change to $(L_S)_S$
triangular in the new order. The proof of Theorem~\ref{thm:hook}
then applies.

Conversely, suppose an allowed one-step move places $T_{S'}$ later.
The coefficient of $r_{S'}$ in $L_S$ is $\pm\binom{r}{r-1}=\pm r$.
Indeed the total displacement is one, so the indicated move is the
only contribution. Take the last nonzero term $r_{S''}$ of $L_S$
in the new order. It comes after $r_S$, and $d(S'')>d(S)$. Solving
for that term expresses it in the sum of the earlier prefix and
$\bfil_{d(S)}[\lambda]$. By~\eqref{eq:weightcriterion} its degree
is at most $d(S)$, as required for a contradiction.
\end{proof}

For instance, with $\lambda=(3,1,1)$ and $\mu=(1^5)$ write $ij$ for
the first-column selection $\{i,j\}$. The order $45,35,34,25,24,23$
and the one interchanging $34$ and $25$ are the two possibilities in
Proposition~\ref{prop:hookorders}.

\begin{proposition}[Reverse word order]\label{prop:hookreverse}
Let $\rho_\mu^-$ use decreasing row words within each descent class
and leave the bit and column orders unchanged. Then
\[
 \beta_{\rho^-}(T)=\sum_{\substack{(r,c)\in S(T)\\c>1}}(r-1)
      +\sum_{r\in J(S(T))}(H+1-r).
\]
\end{proposition}
\begin{proof}
Keep~\eqref{eq:hookchange} for $c>1$. For $2\le r\le H$ replace its
first-column factor by
\[
 L^-_{r,1}(i,j)=\frac{i-1}{r-1}\binom{H-i}{H-r}
    =F_{r,1}(i,j)+\sum_{s=2}^{r-1}\frac{s-1}{r-1}
          \binom{H-s}{H-r}F_{s,1}(i,j).
\]
It is $1$ in row $r$, zero in row $1$ and below $r$, and of vertical
degree $H+1-r$. Terms changing the first column alone move selections
upwards. Their words are larger and hence earlier in the reversed
order. The leading coefficient remains $1$. Reflection
$r\mapsto H+2-r$ of the first-column choices permutes the possible
sets within each group, so the displayed degrees have the same
multiset as $d(S)$. The dimension argument after~\eqref{eq:hookchange}
proves the claim.
\end{proof}

\subsection{The common specialization at zero}\label{sec:hookzero}
Return for a moment to arbitrary $\lambda$. For
$P\in\SSYT(\lambda,\mu)$ let $\operatorname{std} P$ be obtained by
numbering the occurrences of each letter from left to right, in order
of increasing letter. Equal letters occupy distinct columns. Their row
indices weakly decrease from left to right. Consequently standardization
gives a bijection
\[
 \SSYT(\lambda,\mu)\longleftrightarrow\{T\in\T_\lambda:A_\mu(T)=0\}.
\]
Indeed, the absence of descents within a block makes it a horizontal
strip, so replacing the numbers of each block by its index inverts
the map.

\begin{proposition}\label{prop:commonzero}
For all shapes, $\pi_\mu T=\rho_\mu T$ if $A_\mu(T)=0$.
For such $T=\operatorname{std} P$, put
$\beta(P)=\beta_\pi(T)=\beta_\rho(T)$. Then
\begin{equation}\label{eq:cocharge}
 \sum_{P\in\SSYT(\lambda,\mu)}t^{\beta(P)}
     =\KK_{\lambda\mu}(0,t)
     =\sum_{P\in\SSYT(\lambda,\mu)}t^{\operatorname{cc}(P)}.
\end{equation}
If $\lambda$ is a hook, reflect the set of entries strictly below
the corner of $P$ by $r\mapsto H+2-r$, sort them and fill the top
row with the remaining content in weakly increasing order. The
resulting tableau $P^*$ satisfies
\[
 \beta(P)=\operatorname{cc}(P^*),\qquad
 \beta_{\rho^-}(\operatorname{std}P)=\operatorname{cc}(P).
\]
\end{proposition}
\begin{proof}
The zero rows form the same initial segment, ordered by $w(T)$, in
both lists. All marks vanish and each row is a single segment. Thus
$R_T$ is a positive multiple of $\segrec_T$, the factor being the
product of the color multiplicity factorials within rows. Every prefix
of this initial segment is the same for both rules. The column lists
agree, so~\eqref{eq:pivot} gives equality of the partners. Now apply
Theorem~\ref{thm:main} at $q=0$ and the cocharge
formula~\cite[Proposition~7.1]{HHL}.

For clarity, we use the convention of~\cite[(55) and the following
extraction rule]{HHL}. Read the English tableau from the bottom row
up, each row from left to right. Starting at the right, select a $1$
and then successive letters by scanning left and wrapping around when
needed. Remove the selected subword and repeat. In a pass of length
$m$, the contribution is the sum of $m-i$ over $i$ for which $i+1$
was selected to the left of $i$.

For a hook the entries below the corner form precisely $J(S)$. They
occur in decreasing order at the start of the reading word. In the
first pass $r$ is selected to the left of $r-1$ exactly when
$r\in J(S)$. Otherwise all copies of $r$ are in the top row to the
right of the selected $r-1$. The remaining word is weakly increasing.
Thus
\[
 \operatorname{cc}(P)=\sum_{r\in J(S)}(H+1-r)
   =\beta_{\rho^-}(\operatorname{std}P),\qquad
 \operatorname{cc}(P^*)=\sum_{r\in J(S)}(r-1)=\beta(P).
\]
The reflection is an involution since every letter $2,\ldots,H$
occurs in the content and each is used at most once in the leg. Here
we reverse the interval $2,\ldots,H$ within itself. In
Corollary~\ref{cor:hookelw} the same interval was sent in reverse
order to $1,\ldots,H-1$, omitting the last cell of the reading word.
\end{proof}

\subsection{Two cells in the second row}\label{sec:twocells}
The next family illustrates a different relation to cocharge.
We give both the degree assigned by the common rule at $q=0$ and a
bijection that realizes it as cocharge.

\begin{proposition}\label{prop:twocells}
Let $n\ge4$, $\lambda=(n-2,2)$, and let $\mu$ be any partition of
$n$. Set
\[
 m=\ell(\mu)-1,\qquad p=\#\{i\ge2:\mu_i\ge2\},\qquad \delta=[\mu_1=1].
\]
If $P\in\SSYT(\lambda,\mu)$ has bottom row $(x+1,y+1)$, then
\begin{equation}\label{eq:twodegree}
 \beta(P)=x+y-[x>p]-\delta[x=1].
\end{equation}
There is an explicit bijection $P\mapsto P^\dagger$ of this set
with $\beta(P)=\operatorname{cc}(P^\dagger)$.
\end{proposition}
\begin{proof}
The pair determines the top row. Its range is $1\le x\le y\le m$,
with equality $x=y$ allowed only for $x\le p$. If $\mu_1\ge2$, the
first two entries of the top row are $1$, so both column conditions
hold. If $\delta=1$, all letters are distinct. We must then exclude
$(1,2)$, the only pair leaving no second top entry smaller than
$y+1$. We may assume that at least one pair is admissible.

\para{The degree bound}
Write $d$ for the right side of~\eqref{eq:twodegree}. For a filling
of content $\lambda$ let $z,w$ be the row numbers of the two
occurrences of color $2$, each decreased by one. These are the
vertical coordinates of the two labels of color $2$. Symmetry in
them makes a polynomial invariant under $H_\lambda$, so a symmetric
polynomial of degree at most $d$ belongs to $\bfil_d$
by~\eqref{eq:filtrations}. The row test at $\operatorname{std}P$ is,
up to a positive factor, the indicator of the unordered pair
$\{z,w\}=\{x,y\}$, with multiplicities. Indeed, the block for letter
$i$ in $w(\operatorname{std}P)$ begins with one $2$ for each copy of
$i$ in the bottom row and ends with the remaining $1$'s. At the
first block where two pairs differ, the larger pair in lexicographic
order puts fewer $2$'s there, hence gives the earlier word.
By~\eqref{eq:weightcriterion} it suffices to produce a polynomial
whose restriction to $V_\lambda$ is a nonzero multiple of the
indicated test plus tests for larger pairs.

Put $(z)_a=z(z-1)\cdots(z-a+1)$. In the first two cases below use
\[
 F(z,w)=\begin{cases}
 (z)_x(w)_y+(w)_x(z)_y,&x\le p,\\[4pt]
 \dfrac{(z)_x(w)_y-(w)_x(z)_y}{w-z},&x>p,\quad\delta[x=1]=0.
 \end{cases}
\]
The second numerator is alternating, so the quotient is a symmetric
polynomial. The respective degree bounds are $x+y$ and $x+y-1$.
For $0\le z\le w$ and $(z,w)<_{\rm lex}(x,y)$ both products vanish,
since $z<x$ or $z=x$ and $w<y$. At $(x,y)$ the first product equals
$x!\,y!$. In the quotient case $x<y$, so the second product is zero at
the target. For a feasible repeated row number $z=w=r$ in that case,
$0\le r\le p<x$. The numerator has the factor $(z-r)(w-r)$, which
is coprime to $w-z$. The quotient still vanishes there. These checks
include all pairs involving the first row.

It remains to treat $\delta=1$, $x=1$, $y\ge3$. Put
\[
 P_0(s)=\prod_{j=2}^{y-1}(s-j),\qquad
 g(s)=\frac{P_0(s)-P_0(0)}{s},\qquad F(z,w)=zw\,g(z+w-1).
\]
Its degree is $y-1=d$. It vanishes at $z=0$, and
$F(1,j)=P_0(j)-P_0(0)$ is constant for $2\le j<y$ and takes a
different value at $j=y$. In this single column, write $c_{ij}$ for
the coefficient of the filling with the two $2$'s in positions
$i,j$ of a balanced packet, setting $c_{ij}=c_{ji}$. Balance gives
$\sum_{j\ne i}c_{ij}=0$ for every $i$. Hence
\[
 \sum_{1<i<j}c_{ij}=\tfrac12\sum_i\sum_{j\ne i}c_{ij}-\sum_{j>1}c_{1j}=0.
\]
Thus on $V_\lambda$ we can add $P_0(0)$ times the indicator
$[z>0][w>0]$ without changing the functional. This removes the
excluded pair $(1,2)$ as well as every smaller admissible pair.
The target value becomes $P_0(y)\ne0$. We have proved $\beta(P)\le d$
in all cases.

\para{Cocharge at the image}
For a tableau with bottom row $(X+1,Y+1)$ the extraction in
Proposition~\ref{prop:commonzero} gives
\begin{equation}\label{eq:twocc}
 \operatorname{cc}=\begin{cases}
  2m+2-X-Y,&Y\ge X+2,\\
  m+1-X,&Y=X+1,\ Y>p,\\
  m+p+2-X-Y,&X=Y\text{ or }Y=X+1\le p.
 \end{cases}
\end{equation}
In the first case the scan reaches each bottom letter from a
predecessor in the top row on the first pass, of length $m+1$.
Indeed after taking the first bottom letter it wraps to the top row
for the intervening letter. Both steps into the bottom row go to
the left, contributing $m+1-X$ and $m+1-Y$. In the second case
the successor has no second copy. The scan wraps to the right-hand
bottom letter, so only $m+1-X$ is paid. In the last case either the
bottom letters are equal, or the successor has a top copy that is
selected on wrapping. One bottom letter remains for the second pass,
of length $p+1$, and contributes $p+1-Y$. The remaining word is
weakly increasing.

\para{The bijection}
Translate the pair to $(a,b)=(x,y-[x>p]-\delta[x=1])$, so $d=a+b$.
For $a\le p$ the range is $a\le b\le m$, and for $a>p$ it is
$a\le b\le m-1$, except that for $\delta=1$ the row $a=1$ ends at
$m-2$. Put $s=m+p+2-d$. Use the first applicable line of
\begin{equation}\label{eq:twomap}
 (X,Y)=\begin{cases}
 (m-b,m+2-a),&a\ge2,\ b\le m-1,\\
 (m+1-d,m+2-d),&d\le m-p+1,\\
 (\lfloor s/2\rfloor,\lceil s/2\rceil),&\text{otherwise}.
 \end{cases}
\end{equation}
The first line sends $2\le a\le b\le m-1$ onto
$1\le X\le Y-2\le m-2$, with inverse $(a,b)=(m+2-Y,m-X)$.
Along the remaining boundary $a=1$ or $b=m$, the sums $d$ occur
once each from $2$ to $m+p$, ending instead at $m-1$ if $\delta=1$.
Indeed the row $a=1$ contributes the initial interval and the
points $(a,m)$ with $2\le a\le p$ supply the rest. The second line
runs once through the consecutive pairs with $Y>p$, avoiding
$(1,2)$ when $\delta=1$. For the last line $s$ runs through
$2,\ldots,2p$ in reverse order, giving exactly the equal or
consecutive pairs with $Y\le p$. This proves bijectivity.
Substitution in~\eqref{eq:twocc} gives $d$ on each line.
We now have $\beta(P)\le\operatorname{cc}(P^\dagger)$ for every $P$.
The sums agree by~\eqref{eq:cocharge}, differentiated at $t=1$, so
all inequalities are equalities.
\end{proof}

\begin{example}\label{ex:cycle}
For $\lambda=(3,2)$ and $\mu=(2,1,1,1)$ the three tableaux give
\[
 \begin{array}{cccc}
 \toprule
 P&112/34&113/24&114/23\\
 \midrule
 \beta(P)&4&3&2\\
 \operatorname{cc}(P)&2&4&3\\
 P^\dagger&113/24&114/23&112/34\\
 \bottomrule
 \end{array}
\]
The values in each row of degrees are distinct. Thus the required
bijection is forced to be this three-cycle. In particular the hook
involution in Proposition~\ref{prop:commonzero} cannot extend to an
involution of every set $\SSYT(\lambda,\mu)$ preserving the two
weights in the indicated sense.
\end{example}

\section{Vertical-strip LLT polynomials and the longest first row}\label{sec:strips}

We compute the coefficient of the highest power of one letter
in $\mathcal G_{\mu,D}$ twice, first on fillings and then on
tableaux. We now write $q$ for the LLT parameter called $t$
in~\eqref{eq:refined}.

\subsection{Column lengths and attacks}
Delete empty components, which do not affect the relative order.
The empty tuple contributes $1$. Write $\boldsymbol\nu=(\nu^{(1)},\ldots,\nu^{(k)})$
for the remaining tuple of $n>0$ cells. We use the inversion
statistic of~\cite[Definition~3.2]{HHL}, with the opposite sign
for the content. For a cell $u$ in row $r$, column $s$ of $\nu^{(i)}$, put
\[
 c(u)=s-r,\qquad \widetilde c(u)=c(u)+i\varepsilon,
 \qquad 0<k\varepsilon<1.
\]
A pair $(u,v)$ attacks if
$0<\widetilde c(v)-\widetilde c(u)<1$. Thus
\[
 \inv(f)=\sum_{(u,v)\ \mathrm{attacking}}[f(u)>f(v)],\qquad
 G_{\boldsymbol\nu}(X;q)=\sum_f q^{\inv(f)}X^f.
\]
The sum is over fillings strictly increasing down each column.
Put
\[
 c_0=\max_u c(u),\qquad d(u)=c_0-c(u),\qquad
 J_i=\{d(u):u\in\nu^{(i)}\}.
\]
Two occupied rows $r<s$ of the same strip $\xi/\eta$ have
content difference $\xi_r-\xi_s+s-r\ge1$, with equality precisely
for consecutive rows in one column. Since each column occupies
consecutive rows, the levels in $J_i$ are distinct and their
maximal consecutive intervals, in increasing order, are the
columns from right to left.

For $i<j$ let $u$ lie in component $i$ and $v$ in component $j$.
The two possible contributions are
\[
 [d(v)=d(u)][f(u)>f(v)]
 \quad\text{and}\quad
 [d(v)=d(u)+1][f(v)>f(u)].
\]
Indeed, $\widetilde c(v)-\widetilde c(u)=d(u)-d(v)+(j-i)\varepsilon$.
There are no attacks within a component. The total number of
attacking pairs is therefore
\begin{equation}\label{eq:vatt}
 A(J)=\sum_{i<j}\bigl(|J_i\cap J_j|+|(J_i+1)\cap J_j|\bigr),
 \qquad J_i+1=\{d+1:d\in J_i\}.
\end{equation}

\para{Required descents and exact descent sets}
What if we require descents at the gaps in $E\subseteq\E_\mu$
but allow others? Join cells separated by gaps in $E$. Turn each
resulting interval $[l,h]$, including a singleton, into a column
with contents $1-l,\ldots,1-h$ from top to bottom. Read rows from
top to bottom and intervals in each row from right to left. Let
$V_{\mu,E}$ be the LLT polynomial of this tuple of columns. With
$a_\mu(D)=\sum_{(r,c)\in D}(\mu'_{c+1}-r)$ as in~\eqref{eq:ribbonshift},
we have
\begin{equation}\label{eq:requiredgaps}
 V_{\mu,E}(X;q)
  =\sum_{D\supseteq E}q^{a_\mu(D)}\mathcal G_{\mu,D}(X;q).
\end{equation}
Indeed, column strictness says $E\subseteq D(f)$. Intervals in
the same row do not attack, since at a common boundary the larger
content comes later. Between rows we get the first two comparisons
in~\eqref{eq:triple}, omitting the second at $c=1$. Each ascent at
$(r,c)$ was subtracted once per lower row reaching column $c+1$,
giving the correction $a_\mu(D)$. Thus Theorem~\ref{thm:refined}
gives $[s_\lambda]V_{\mu,E}$ by retaining the $T$ with
$D_\mu(T)\supseteq E$, each of degree $\beta_\rho(T)+a_\mu(D_\mu(T))$.

In the other direction, inversion of~\eqref{eq:requiredgaps} gives
\[
 q^{a_\mu(D)}\mathcal G_{\mu,D}(X;q)
   =\sum_{E\supseteq D}(-1)^{|E|-|D|}V_{\mu,E}(X;q).
\]
Already for $\mu=(3)$, requiring the first ascent gives $e_2e_1$,
while prescribing it as the only ascent gives $e_2e_1-e_3=s_{(2,1)}$.
The following extraction uses no cancellation.

\subsection{The largest multiplicity of a letter}\label{sec:vletter}
Choose a partition $\gamma$ with $k$ rows such that $\gamma_i\ge d+2$
for every $d\in J_i$. One may take the rectangle $(L^k)$ with
$L=2+\max\bigcup_i J_i$. Put $N=|\gamma|$ and $M=N-n$.
Place the cell of level $d\in J_i$ at $(i,d+2)$, and call the other
$M$ cells auxiliary. The prescribed gaps and their row sum
as in Corollary~\ref{cor:hookD} are
\[
 D_J=\{(i,d+1):d\in J_i\},\qquad
 d_{D_J}=\sum_{j=1}^k(j-1)|J_j|=\sum_{i<j}|J_j|.
\]
Write $D=D_J$ and $\Delta_J=d_D-A(J)$. Introduce a new least
letter $\star$ with variable $z$, keeping $0<\star$ in
the boundary convention of~\eqref{eq:triple}.

\begin{lemma}\label{lem:vtop}
The highest power of $z$ that occurs in $\mathcal G_{\gamma,D}(z,X;q)$
is $M$, and
\begin{equation}\label{eq:vtop}
 [z^M]\mathcal G_{\gamma,D}(z,X;q)
                  =q^{\Delta_J}G_{\boldsymbol\nu}(X;q).
\end{equation}
The shift $\Delta_J$ may be negative.
\end{lemma}
\begin{proof}
Every original cell ends a prescribed strict ascent. Hence none
can hold $\star$. At multiplicity $M$ all auxiliary cells hold
$\star$. Each maximal interval of original cells now starts
just after a $\star$, and its entries must increase strictly.
There are no further restrictions, since a gap ending in $\star$
cannot be an ascent. Inserting the $\star$'s thus gives a bijection
$f\mapsto F$ from semistandard fillings of $\boldsymbol\nu$ to
the fillings counted on the left. This also covers several
intervals in one row.

For rows $i<j$ use~\eqref{eq:triple} through column $\gamma_j$.
The first column contributes zero. Let $m$ be the number of
original cells in row $i$ through column $\gamma_j$. In columns
$2,\ldots,\gamma_j$, the first bracket counts the equal-level
inversions and $m-|J_i\cap J_j|$ comparisons of an old letter
with $\star$. The second counts the adjacent-level inversions
and $|J_j|-|(J_i+1)\cap J_j|$ such comparisons. The last bracket
subtracts exactly $m$, since each original cell ends an ascent.
The excess for these two rows is therefore
$|J_j|-|J_i\cap J_j|-|(J_i+1)\cap J_j|$. Summing gives
\begin{equation}\label{eq:vinv}
 I(F)=\inv(f)+d_D-A(J).
\end{equation}
This proves~\eqref{eq:vtop}, interpreted in the Laurent polynomial
ring. Fillings exist, for instance by using successive positive
integers in each column.
\end{proof}

Conversely let $D\subseteq\E_\gamma$ be arbitrary and put
$J_i=\{c-1:(i,c)\in D\}$. To realize levels $d_1<\cdots<d_s$
in one component, take outer row lengths $h+r-d_r$ for
$1\le r\le s$ and inner lengths one less. A common integer $h$
at least as large as every level makes these partitions. The
contents are $h-d_r$. The proof permits $c_0=h$ even when it
exceeds the largest content, and also permits empty $J_i$, keeping
their row indices in $d_D$. Thus the largest multiplicity is
$|\gamma|-|D|$ for every $D$, including $D=\varnothing$.

\subsection{Deleting a first row}
Return to the tuple $\boldsymbol\nu$. For $T\in\A_\lambda(\delta)$
put the letters of $w(T)$, increased by one, in the original cells
of $\gamma$ in row order. This reads the intervals in precisely
the order used to define $\delta$. Put $1$ in each auxiliary cell.
Denote the tableau with this row word by $\widehat T$.

\begin{lemma}\label{lem:vlift}
If $S\in\SYT(\tau)$ has $D_\gamma(S)=D$, then $\tau_1\le M$.
For every $\lambda\vdash n$ the map $T\mapsto\widehat T$ gives a
bijection
\begin{equation}\label{eq:vlift}
 \A_\lambda(\delta)\ \longrightarrow\
 \{S\in\SYT((M,\lambda)):D_\gamma(S)=D\}.
\end{equation}
For $\lambda_1>M$ we take the target to be empty.
\end{lemma}
\begin{proof}
In $w(S)$ the letter $1$ can occupy only auxiliary cells, proving
the bound. In the proposed lift each interval contains at
most one $2$. Pair each such $2$ with the $1$ immediately preceding
its interval. These $1$'s are distinct and earlier, so every prefix
has at least as many $1$'s as $2$'s. The remaining ballot
inequalities follow from $w(T)$. In particular $\lambda_1\le M$,
and the lift is standard with exactly the required ascents.
Conversely equality $\tau_1=M$ forces all the auxiliary letters to
be $1$. Delete them and decrease each remaining letter by one.
The resulting ballot word increases strictly on the required
blocks and recovers $T$.
\end{proof}

For the statistic in Theorem~\ref{thm:vstrips}, use first the
rectangle in Section~\ref{sec:vletter}. Put
$\beta_\gamma(S)=A_{\gamma'}(\rho_\gamma S)$, using the segment
tests of~\eqref{eq:simplerecord}, and set
\begin{equation}\label{eq:vweight}
 \boxed{\operatorname{wt}_{\boldsymbol\nu}(T)
       = A(J)-d_D+\beta_\gamma(\widehat T).}
\end{equation}
One can also use~\eqref{eq:weightcriterion} or the expression
$\beta_\gamma(\widehat T)=n(\gamma)-B^\circ_\gamma(\widehat T)$
of Corollary~\ref{cor:direct}.

\begin{proof}[Proof of Theorem~\ref{thm:vstrips}]
By Theorem~\ref{thm:refined} and Lemma~\ref{lem:vlift}, every Schur
summand $s_\tau$ in $\mathcal G_{\gamma,D}$ has $\tau_1\le M$.
The smallest letter of a semistandard tableau can occur only in
the first row. Thus $[z^M]s_\tau(z,X)$ vanishes for $\tau_1<M$.
For $\tau_1=M$ the first row must consist entirely of least
letters and can be deleted, leaving $s_{(\tau_2,\tau_3,\ldots)}(X)$.
Combining this observation with~\eqref{eq:vtop} gives
\begin{equation}\label{eq:vschur}
 q^{\Delta_J}[s_\lambda]G_{\boldsymbol\nu}
  =[s_{(M,\lambda)}]\mathcal G_{\gamma,D}
  =\sum_{T\in\A_\lambda(\delta)}q^{\beta_\gamma(\widehat T)},
\end{equation}
with the middle expression interpreted as zero if $\lambda_1>M$.
This proves the formula. The powers of $q$ in $G_{\boldsymbol\nu}$
lie between $0$ and $A(J)$. A change of basis independent of $q$
cannot enlarge this range. Since the sum in~\eqref{eq:vschur} has
no cancellation, every weight lies in this range.

For the bijection first insert the $\star$'s as in
Lemma~\ref{lem:vtop}. Apply Theorem~\ref{thm:descentpath} in
content $(M,\alpha)$, restricted to descent set $D$. In the resulting
pair $(\widehat U,S)$, the $M$ least letters of $\widehat U$
force the common first row to have length at least $M$. By
Lemma~\ref{lem:vlift} it has length exactly $M$. Delete this row
of $\widehat U$ and undo the lift of $S$ on row words. This gives
$(U,T)$, with $\inv(f)=\operatorname{wt}_{\boldsymbol\nu}(T)$
by~\eqref{eq:vinv}. Both deletions are reversible. The inverse
uses the same matching of Section~\ref{sec:descentmatching}. No
Schur coefficients are needed to choose its edges.
\end{proof}

\para{The coefficient of a column}
For $\lambda=(1^n)$ the shape $(M,\lambda)$ is a hook. Since
$|D|=n$, Corollary~\ref{cor:hookD} gives
$[s_{(M,1^n)}]\mathcal G_{\gamma,D}(X;q)=q^{d_D}$.
The shift in~\eqref{eq:vschur} therefore gives
\begin{equation}\label{eq:columncheck}
 [s_{(1^n)}]G_{\boldsymbol\nu}(X;q)=q^{A(J)}.
\end{equation}
Thus the upper bound on the weight is attained for every
tuple. In Section~\ref{sec:shuffle} we will use this identity
to recover the diagonal inversions of a path.

\begin{samepage}
\begin{example}[A strip with two columns]\label{ex:vgap}
Take $\boldsymbol\nu=((2,1)/(1),(1,1))$. Then $J_1=\{0,2\}$,
$J_2=\{1,2\}$ and $\delta=(1,1,2)$. For $\gamma=(4,4)$ the
auxiliary cells and the four entries are
\[
 \begin{array}{cccc}
 \star&a&\star&b\\
 \star&\star&c&d
 \end{array}
 \qquad c<d,\qquad \inv=[c>a]+[b>d].
\]
There is no comparison between $a$ and $b$. Here $A(J)=d_D=2$.
For example $w(T)=1213$ gives $w(\widehat T)=12131124$.
The five comparisons give
\[
 \begin{array}{c@{\qquad}ccccc}
 \toprule
 w(T)&1112&1212&1123&1213&1234\\
 w(\rho_\gamma\widehat T)&11212132&11212133&11212134&11211342&11211345\\
 \midrule
 \operatorname{wt}_{\boldsymbol\nu}(T)&0&0&1&1&2\\
 \bottomrule
 \end{array}
\]
Thus $G_{\boldsymbol\nu}=s_{(3,1)}+s_{(2,2)}
                +2q s_{(2,1,1)}+q^2s_{(1^4)}$.
\end{example}
\end{samepage}

\subsection{Independence of auxiliary cells}
Equation~\eqref{eq:vschur} gives independence of the multiset of
degrees. In fact each degree is unchanged.

\begin{proposition}\label{prop:vstable}
Fix the ordered nonempty components and use the order on the
tests in Theorem~\ref{thm:descentpath}. The weight~\eqref{eq:vweight}
of each $T$ is independent of the choice of $\gamma$. It is
unchanged if the occupied levels are relabeled by nonnegative
integers in increasing order, preserving which successive levels
differ by one.
\end{proposition}
\begin{proof}
First suppose one realization embeds in the other by an increasing
map on column indices. Each cell stays in its row, original cells
correspond in order, and all new cells are auxiliary. Suppose the
intervals and the two kinds of attacks are preserved. Use a superscript
$+$ for the larger realization. Write $\tau=(M,\lambda)$ and
$\tau^+=(M^+,\lambda)$, assuming $\A_\lambda(\delta)$ is nonempty.
Inserting $1$'s in the new positions gives a linear map
\[
 \iota:W_\tau\longrightarrow W_{\tau^+}.
\]
Each $E_j$ changes a letter $j+1$, so commutes with insertion,
using the same insertion on the target content. Consequently
$\iota(V_\tau)\subseteq V_{\tau^+}$.

Use $y_r=r-1$ on both diagrams. On the dual spaces restriction
along $\iota$ takes the column step $\bfil_b[\tau^+]$ into
$\bfil_b[\tau]$. Indeed, in a column test sum first over the
assignments of particles of color $1$ to the new positions. For
each assignment their contribution is a scalar. The remaining
particles give a column test on the old positions of no greater
price, since the retained columns have unchanged row coordinates.
Apply Lemma~\ref{lem:fiber}.

For a segment test, remove a $1$ from the prescribed multiset
for each new position in its segment. This gives zero if some
segment has too few $1$'s. Otherwise the result is the indicator
of the remaining multisets, with a cut between successive retained
cells in a row whenever a cut separated them before restriction.
In particular the test of $\widehat T^+$ restricts to that of
$\widehat T$.

We need the same restriction for the span of earlier tests. Suppose
first that the cut set $E^+$ precedes $D^+$ lexicographically.
The first differing bit is a missing cut immediately before an
original cell. That cell has a retained predecessor in its row,
since the first retained cell is auxiliary. Between this predecessor
and the missing cut all preceding bits are zero, since the
intervening cells are auxiliary. Thus the induced cut set still
precedes $D$. Apply~\eqref{eq:idealbasis} to the lower ideal of
sets preceding $D$. For cut set $D^+$ itself all tests are indexed
by lifts by Lemma~\ref{lem:vlift}. Inserting the same $1$'s in
their words preserves the lexicographic order.

Restricting the relation in~\eqref{eq:weightcriterion} now gives
\[
 \beta_\gamma(\widehat T)\le
                  \beta_{\gamma^+}(\widehat T^+).
\]
For a fixed $\lambda$ the sums on the right of~\eqref{eq:vschur}
agree in the two realizations, since the attacks, the intervals
and $d_D$ are unchanged. Hence equality holds for every $T$.

For two arbitrary realizations, first compress the occupied levels
by starting at zero and replacing each successive difference greater
than one by two. Write $K_i$ for the resulting sets and use
\[
 \gamma_i^0=2+\max\bigcup_{j\ge i}K_j .
\]
This diagram embeds in each realization. Match first columns and
corresponding occupied columns, placing the single intermediate
column in any available space whenever the compressed difference
is two. The last column of row $i$ is occupied in some row
$j\ge i$, so its image lies in row $i$ as well, by the partition
condition. Apply the preceding comparison twice.
\end{proof}

If there are $h$ distinct occupied levels, this choice uses at most
$2h$ columns. In particular $|\gamma^0|\le2n^2$ after empty
components are removed. The number of tableaux used in the
comparison can still be large.

\subsection{Semistandard tableaux and horizontal strips}
Transposition complements the descent set of a standard tableau.
Thus $T\in\A_\lambda(\delta)$ precisely when $T'$ has no descent
inside a block. Replacing the entries of each block of $T'$ by
its index identifies this set with $\SSYT(\lambda',\delta)$,
as in Section~\ref{sec:hookzero}. The standardization argument uses
only the block lengths, so applies equally to a composition.
In particular the value of $[s_\lambda]G_{\boldsymbol\nu}$ at $q=1$
is the coefficient of $s_\lambda$ in $\prod_j e_{\delta_j}$.

\begin{corollary}[Horizontal strips]\label{cor:hstrips}
Let $\boldsymbol\nu^\dagger$ be obtained by transposing each strip
and reversing the tuple. For a partition $\kappa\vdash n$,
\[
 [s_\kappa]G_{\boldsymbol\nu^\dagger}(X;q)
  =\sum_{P\in\SSYT(\kappa,\delta)}
           q^{\,d_D-\beta_\gamma(\widehat{T(P)})},
 \qquad T(P)=(\operatorname{std}P)' .
\]
\end{corollary}
\begin{proof}
By the remark following Lemma~10.1 of~\cite{HHL}
(see also~\cite[(2.8)]{Tom}),
$G_{\boldsymbol\nu^\dagger}(X;q)
 =q^{A(J)}\omega G_{\boldsymbol\nu}(X;q^{-1})$.
Apply~\eqref{eq:vweight} and $\omega s_\lambda=s_{\lambda'}$.
The upper bound on the vertical weight gives nonnegativity.
\end{proof}

\section{Schur coefficients in the shuffle theorem}\label{sec:shuffle}

We use the normalization $\nabla\HH_\mu=q^{n(\mu')}t^{n(\mu)}\HH_\mu$.
Following Haglund~\cite[(6.8)--(6.9)]{Hag}, we first fix the path.

\subsection{One path at a time}
Let $P$ be a path from $(0,0)$ to $(n,n)$ with north and east
steps, weakly above $y=x$, where $n\ge1$.
The level of a north step starting at $(x,y)$ is $d=y-x$,
and $\operatorname{area}(P)$ is the sum of the levels. A word
parking function on $P$ assigns a positive integer to each north
step, strictly increasing up each vertical run. For two steps in
different runs, write $u$ for the step farther right and $v$ for
the one farther left. Count one diagonal inversion if
\[
 \begin{array}{ll}
 d(v)=d(u)   &\text{and } f(u)>f(v),\\
 \text{or}\quad d(v)=d(u)+1&\text{and } f(v)>f(u).
 \end{array}
\]
Write $\operatorname{dinv}(f)$ for this count and
$F_P(X;q)=\sum_f q^{\operatorname{dinv}(f)}X^f$.

Number the runs from right to left and let $J_i$ be the interval
of levels in run $i$. For each $d\in J_i$ take a cell in row
$d+1$, column $1$, of content $-d$. Increasing up a run becomes
increasing down a column. The two comparisons above are the
two attacks of Section~\ref{sec:strips}, so
$F_P(X;q)=G_{\boldsymbol\nu(P)}(X;q)$ as in~\cite[Remark~6.5]{Hag}.
Use~\eqref{eq:vweight} for this tuple.

\begin{proposition}[A fixed path]\label{prop:onepath}
For every $\lambda\vdash n$,
\begin{equation}\label{eq:onepath}
 [s_\lambda]F_P(X;q)
  =\sum_{U\in\SSYT(\lambda',\delta(P))}
       q^{\operatorname{wt}_P((\operatorname{std}U)')}.
\end{equation}
In particular $[s_{(1^n)}]F_P=q^{\operatorname{dinv}(P)}$, where
$\operatorname{dinv}(P)$ counts pairs satisfying either level
condition, ignoring the labels.
\end{proposition}
\begin{proof}
Equation~\eqref{eq:onepath} follows from Theorem~\ref{thm:vstrips}
by standardization and transposition. The second assertion is
\eqref{eq:columncheck}, since $A(J)=\operatorname{dinv}(P)$.
\end{proof}

\begin{example}[Two runs of length two]\label{ex:twovertical}
Take $P=NNEENNEE$ as in~\cite[Example~6.7]{Hag}.
Both intervals are $\{0,1\}$. We have $\gamma=(3,3)$, $M=2$,
$A(J)=3$ and $d_D=2$. The comparison gives
\[
 \begin{array}{cccccc}
 \toprule
 \lambda&w(T)&w(\widehat T)&w(\rho_\gamma\widehat T)&
       \beta_\gamma(\widehat T)&\operatorname{wt}_P(T)\\
 \midrule
 (2,2)&12\,|\,12&123\,123&112233&0&1\\
 (2,1,1)&12\,|\,13&123\,124&112234&1&2\\
 (1^4)&12\,|\,34&123\,145&112345&2&3\\
 \bottomrule
 \end{array}
\]
Thus $F_P=q s_{(2,2)}+q^2s_{(2,1,1)}+q^3s_{(1^4)}$.
Since the three shapes have $2,3,1$ standard tableaux, respectively,
the six standard labelings contribute $2q+3q^2+q^3$ to the
coefficient of $X_1X_2X_3X_4$. Here $\Delta_J=-1$, so we add
one to the degree read from the pairing.
\end{example}

\subsection{Bidegrees and prescribed contacts}
\begin{proof}[Proof of Corollary~\ref{cor:shuffle}]
A standard parking function uses each of $1,\ldots,n$ once.
Read the north steps in decreasing level and, within a level,
from right to left. For either kind of diagonal inversion the
earlier label in this order must be larger. Standardize labels
in increasing order, breaking ties in reading order. Ties create
no new diagonal inversions. For a standard parking function
$\sigma$ let $\operatorname{ides}(\sigma)$ be the descent set of
the inverse of its reading word.

Conversely replace $1,\ldots,n$ in $\sigma$ by a weakly increasing
sequence that increases strictly at each position of
$\operatorname{ides}(\sigma)$. Every block of equal labels occurs
in reading order. Two steps in the same run have increasing numbers
from bottom to top but are read in the opposite order. Thus they
cannot receive equal labels. This proves
\[
 F_P=\sum_{\sigma:\,\operatorname{path}(\sigma)=P}
 q^{\operatorname{dinv}(\sigma)}F_{n,\operatorname{ides}(\sigma)},
\]
where $F_{n,S}$ is the sum of $X_{i_1}\cdots X_{i_n}$ over
$i_1\le\cdots\le i_n$ with $i_j<i_{j+1}$ for $j\in S$.

The shuffle theorem of Carlsson and Mellit~\cite{CMshuffle},
in the notation of~\cite[\S3.1]{vW}, now gives
\begin{equation}\label{eq:shufflepath}
 \nabla e_n=\sum_P t^{\operatorname{area}(P)}F_P(X;q).
\end{equation}
Insert~\eqref{eq:onepath} and take the indicated coefficient.
\end{proof}

For the compositional version use the operators of Haglund,
Morse and Zabrocki~\cite[(3.2)]{HMZ}. In plethystic notation,
for $m\ge1$,
\[
 (\mathbb C_m F)[X]
  =\left(-\frac1q\right)^{m-1}
    [z^m]\left(F\left[X+\frac{q^{-1}-1}{z}\right]
                    \sum_{j\ge0}h_j[X]z^j\right).
\]
Write $\operatorname{touch}(P)$ for the composition of $n$ whose
parts count the north steps between consecutive contacts of $P$
with the diagonal, starting at the origin. These parts need not
be the lengths of the vertical runs.

\begin{corollary}[Prescribed contacts]\label{cor:contacts}
For a composition $\eta=(\eta_1,\ldots,\eta_k)$ of $n$, restrict
the count in Corollary~\ref{cor:shuffle} to paths with
$\operatorname{touch}(P)=\eta$. The result is
\[
 [t^a q^b s_\lambda]\,\nabla\mathbb C_{\eta_1}\cdots
                         \mathbb C_{\eta_k}(1).
\]
\end{corollary}
\begin{proof}
The compositional shuffle theorem~\cite[Theorem~7.5]{CMshuffle}
in the form of~\cite[Conjecture~4.5]{HMZ} gives
\[
 \nabla\mathbb C_{\eta_1}\cdots\mathbb C_{\eta_k}(1)
   =\sum_{\operatorname{touch}(P)=\eta}
                 t^{\operatorname{area}(P)}F_P(X;q).
\]
Indeed, the operators denoted by $\nabla$ in degree $n$ and by
$C_m$ in~\cite[\S2.1]{CMshuffle} are $(-1)^n\nabla$ and
$(-1)^m\mathbb C_m$ in our notation. The signs cancel since
$\sum_i\eta_i=n$. The column inequalities and the two label
comparisons in~\cite[\S2.2]{CMshuffle} are reversed. Reversing a
finite alphabet interchanges the conventions and permutes the
variables, leaving each symmetric function $F_P$ unchanged.
Now apply~\eqref{eq:onepath}.
\end{proof}

\para{One bidegree}
Which pairs contribute to $[t^2q^2s_{(2,1,1)}]\,\nabla e_4$?
There are three Dyck paths of semilength four and area two.
For each we list the admissible words of shape $(2,1,1)$ in
blocks of lengths $\delta(P)$. We use the rectangle of
Section~\ref{sec:vletter} in each case.
\[
 \begin{array}{cccccc}
 \toprule
 \text{levels}&\operatorname{touch}(P)&w(T)&w(\widehat T)&
 w(\rho_\gamma\widehat T)&\operatorname{wt}_P(T)\\
 \midrule
 0011&(1,3)&1\,|\,12\,|\,3&112\,123\,141&111\,123\,421&1\\
     &&1\,|\,23\,|\,1&112\,134\,121&111\,122\,314&1\\
 0101&(2,2)&12\,|\,13&123\,124&112\,234&2\\
 0110&(3,1)&1\,|\,1\,|\,23&121\,112\,134&111\,212\,134&3\\
     &&1\,|\,2\,|\,13&121\,113\,124&111\,231\,214&2\\
 \bottomrule
 \end{array}
\]
Prescribing the contacts $(3,1)$ retains the last two rows. We get
\[
 [t^2s_{(2,1,1)}]\,\nabla\mathbb C_3\mathbb C_1(1)=q^2+q^3,
 \qquad
 [t^2s_{(2,1,1)}]\,\nabla e_4=2q+2q^2+q^3.
\]
Thus the coefficient of $t^2q^2s_{(2,1,1)}$ in $\nabla e_4$ is
two. Both pairs use the tableau with row word $1213$, once with
the path of levels $0101$ and once with that of levels $0110$.

\appendix
\section{A signed matching proof of Theorem~\ref{thm:path}}\label{sec:matching}

For this proof take~\eqref{eq:max} as the definition of the pairing.
We use the counts, orders, and elementary lemmas of
Sections~\ref{sec:common} and~\ref{sec:mixed}. We will prove that
the maximum is well defined, construct the bijection, and then
obtain~\eqref{eq:positive} in Appendix~\ref{sec:integral}. Neither
\eqref{eq:pi} nor~\eqref{eq:hhl} is required for this argument.

The proof has two parts. We first show that the lists $\mathcal L_k$
have the least possible total price when the column tests of price
less than $k$ are free. We then construct a family of packets on
which a test of insufficient price has zero response. Together
these facts give the matchings required in Lemma~\ref{lem:paths}.

We give the switchings explicitly so that each vanishing and each
nonzero count can be checked with finite signed sets alone. The net
below is the Leibniz expansion of a determinant. The table gives the
corresponding linear results for comparison. For the involution
principle see Garsia and Milne~\cite{GMmethod,GM}. For constructions
with signed sets see Fischer and Konvalinka~\cite{FK}.

\begin{center}
\small
\begin{tabular}{@{}p{.46\linewidth}p{.49\linewidth}@{}}
\toprule
Signed enumeration & Linear interpretation in the main text\\
\midrule
Net of a square board & Determinant of signed counts\\
Complete list & Basis in word coordinates\\
Composition and blank packets
  (\ref{lem:compose}, \ref{lem:blank})
 & Cauchy--Binet and adjugates (\ref{lem:evaluation})\\
Certificates (\ref{lem:latest})
 & Duals of simultaneously adapted bases (\ref{lem:adapt})\\
$d_k(\A\mid\B)$ and $M(\A,\B)$ (\ref{prop:cost})
 & Quotient degrees and mixed moment (\ref{lem:adapt})\\
Transport and merging (\ref{lem:transport}, \ref{lem:merge})
 & Collisions of coordinates (\ref{lem:collision})\\
Swap prices (\ref{lem:marg}) & Degrees for disjoint swaps (\ref{lem:marglin})\\
Local bound (\ref{lem:signedlocal}) & Local swap count (\ref{lem:swap})\\
Lists at each threshold (\ref{prop:upper}, \ref{thm:exact})
 & Mixed bases (\ref{lem:mixedbasis})\\
Marked boards (\ref{lem:small}, \ref{prop:R})
 & Alternating coordinates and bases (\ref{lem:alt}, \ref{lem:basis})\\
Recolored packets (\ref{lem:Recolor})
 & Restriction and recoloring (\ref{lem:restrict})\\
Recolored certificate (\ref{prop:certificate})
 & Degrees of the dual basis (\ref{lem:duallin})\\
\bottomrule
\end{tabular}
\end{center}

\subsection{Two switchings}
Let $W$ be a finite ordered set with $N$ elements. On a board with
$m$ slots and $m$ targets, both ordered, each edge has a finite
signed set of decorations. A matching uses every slot and every
target once and chooses a decoration on each edge. Its sign is
the sign of the bijection times the product of the decoration signs.
Write $\net$ for the number of positive matchings minus the number
of negative ones. The empty board has net one.

Replacing the decorations on an edge by their signed count does not
change the net, by pairing opposite decorations. We may take signed
unions of choices in a whole slot and expand according to the choice
of summand. Two identical slots give net zero by exchanging their
targets with decorations. Permuting slots or targets multiplies the
net by the sign of the permutation. A triangular board has net the
product of its diagonal counts. More generally, if one block of
slots can only use an equally large block of targets, group those
slots and targets first. The net then factors into the two block
counts, up to the sign of the grouping. All these assertions also hold
with slots and targets interchanged.

For a list $D$ of $m$ tests and a subset $S\subseteq W$ with
$|S|=m$, write $\Delta_D(S)$ for the net on the board with
targets $f\in S$ in the induced order and counts $D_i(f)$.
A list of $N$ tests is \emph{complete} on $W$ if
$\Delta_D=\Delta_D(W)\ne0$. Define completeness of a list of
packets in the same way. A packet can be used as a test and conversely.

\begin{lemma}[Composition]\label{lem:compose}
For $m$ tests $D_i$ and $m$ packets $Z_j$ on $W$, the board of
responses $\resp{D_i}{Z_j}$ has net
\begin{equation}\label{eq:composition}
 \sum_{\substack{S\subseteq W\\|S|=m}}\Delta_D(S)\Delta_Z(S).
\end{equation}
In particular for $m=N$ the net is $\Delta_D\Delta_Z$.
\end{lemma}
\begin{proof}
On the edge $i\to j$ choose a middle word $f$, a test decoration at
$f$ and a packet decoration at $f$. If any word is used twice, take
the lexicographically first pair of slots using the same word.
Exchange the two ends $j$ with their packet decorations. This reverses
the sign and leaves the middle words in place, so the same switch
undoes itself. Otherwise the middle words form $S$, and the two
bijections to $S$ determine the matching. Their signs multiply to
the required sign.
\end{proof}

One consequence for $m\le N$ is useful. Matching a list against
itself through $W$ gives a sum of squares. A single choice of $S$
with nonzero net ensures that this sum is positive.

\begin{lemma}[One blank slot]\label{lem:blank}
For a complete list $D$ there are packets $D_i^*$ satisfying
\begin{equation}\label{eq:blank}
 \resp{D_j}{D_i^*}=[i=j]\Delta_D,\qquad
 \Delta_D\,u(f)=\sum_i\resp{u}{D_i^*}D_i(f)
\end{equation}
for every test $u$ and every $f\in W$.
\end{lemma}
\begin{proof}
Leave slot $i$ blank, match the others to $W\setminus\{f\}$,
and count with the sign obtained by inserting an undecorated edge
$i\to f$. This defines $D_i^*(f)$. The first assertion follows by
filling the blank with $D_j$ and switching identical slots if $j\ne i$.

In a term on the right of the second identity, slot $i$ now uses $u$
in place of $D_i$, and a detached $D_i$ decorates $f$. If $u$ is at
$f$, restore $D_i$ there and detach $u$. These are the terms on the
left. Otherwise let $j$ be the slot using $f$. Put $u$ with its
target and decoration in slot $j$, use the detached $D_i$ at $f$
in slot $i$, and detach the old $D_j$ decoration. This moves the
replacement from $i$ to $j$ and transposes two targets. The operation
is its own inverse.
\end{proof}

Thus every nonempty packet after opposite copies are canceled is
seen by some member of a complete list, by using singleton tests
for $u$. The packets $D_i^*$ are complete by
Lemma~\ref{lem:compose}. Lists on disjoint sets can be joined,
extending by zero. Complete lists on several sets can also be
multiplied on their Cartesian product, using independent decorations
and all tuples of indices. Indeed the responses against products
of the corresponding blank packets form a diagonal board with
nonzero diagonal, so composition gives completeness.

\subsection{Two lists of prices}
Let $\A,\B$ be finite collections of tests with nonnegative integer
prices, each containing a complete list. Write $d_k(\A\mid\B)$ for
the minimum total price of a complete list chosen from $\A$ with
any members of $\B$ of price $<k$ available free of charge.
Set $d_0(\A)=d_0(\A\mid\B)$ and
\begin{equation}\label{eq:M}
 M(\A,\B)=\sum_{k\ge1}d_k(\A\mid\B).
\end{equation}
Only finitely many terms can be nonzero. Signed unions of free
tests may be admitted for free, since a nonzero net after expansion
requires some nonzero summand.

To bound $d_k(\A\mid\B)$ from below, we look for packets that no
free test can detect. If all tests in $\A$ of price less than $a_i$
also miss such a packet, matching it costs at least $a_i$.
A \emph{certificate} is a complete list of packets $Z_i$ with
nonnegative integer labels $(a_i,b_i)$ such that
\begin{align}
 \resp{D}{Z_i}=0\quad &\text{if }D\in\A\text{ has price }<a_i
              \text{ or }D\in\B\text{ has price }<b_i,
 \label{eq:blind}\\
 \sum_i a_i&=d_0(\A),\qquad \sum_i b_i=d_0(\B).\label{eq:sums}
\end{align}
The same test can be offered at more than one price.

\begin{lemma}[Certificates]\label{lem:latest}
Every pair $\A,\B$ as above has a certificate.
\end{lemma}
\begin{proof}
Choose minimum-price complete lists $D,E$ from $\A,\B$ and sort by
price. Each detects every nonempty packet by Lemma~\ref{lem:blank},
and its blank packets realize all first responses. Apply
Lemma~\ref{lem:first} to $D,E$.
Take one maximizing packet for each $i$. Their responses
against $D$ are triangular with nonzero diagonal, so they are complete.
Label them by the prices at $i,j(i)$. If $u\in\A$ is cheaper than
$D_l$, then $\resp{u}{D_l^*}=0$ by minimality, since this count
is the net after replacement. If $u$ costs less than $D_i$, then
\begin{align*}
 \Delta_D\resp{u}{Z_i}
 &=\sum_{l<i}\resp{u}{D_l^*}\underbrace{\resp{D_l}{Z_i}}_{0}
   +\sum_{l\ge i}\underbrace{\resp{u}{D_l^*}}_{0}\resp{D_l}{Z_i}
   =0 .
\end{align*}
Here~\eqref{eq:blank} gives the first equality. The first sum
vanishes by the prescribed lead and the second by the price order.
The same proof works with $E$. Thus~\eqref{eq:blind} holds, and
\eqref{eq:sums} follows from the choice of lists and the permutation.
\end{proof}

\begin{proposition}[Threshold costs]\label{prop:cost}
For every certificate one has
\begin{equation}\label{eq:cert}
 d_k(\A\mid\B)=\sum_{b_i\ge k}a_i,\qquad
 M(\A,\B)=\sum_i a_i b_i=M(\B,\A).
\end{equation}
Moreover the prices in any minimum-price complete list from $\A$
have multiset $\{a_i\}$, and likewise for $\B$.
\end{proposition}
\begin{proof}
By composition, a complete list has a matching to the packets with
all responses nonzero. No free test can meet a packet with $b_i\ge k$.
The remaining tests pay at least $a_i$ each on those packets. For
a minimum-price list from $\A$ alone, every edge in such a matching
pays exactly $a_i$, by~\eqref{eq:sums}. This proves the assertion
about prices, and the same holds for $\B$.

Put $H=\{i:b_i\ge k\}$ and $L=[N]\setminus H$. Write $A,B$ for
the response boards of minimum-price lists from $\A,\B$ against
the packets. For slots $S$ and packets $J$ of equal cardinality
write $A[S,J]$ for the induced board. Grouping the matchings of $A$
by the set $S$ of slots sent to $H$ gives
\[
 0\ne\net A
 =\sum_{|S|=|H|}(-1)^{\sum_{i\in S}i+\sum_{j\in H}j}
       \net A[S,H]\,\net A[S^c,L].
\]
The sign moves $S$ and $H$ to the front in their respective
orders. Choose a nonzero summand. Its two block matchings combine
to a matching of $A$, so the slots $S$ cost exactly $\sum_{i\in H}a_i$.
In $B$ the slots $T$ of price $<k$ number $|L|$ and miss $H$.
Factoring the net gives $\net B[T,L]\ne0$. Use the slots $S$
from $A$ and the free slots $T$ from $B$. Their combined response
board has net $\pm\net A[S,H]\,\net B[T,L]\ne0$, so the list is
complete. This proves the upper bound. Consequently
\[
 M(\A,\B)=\sum_{k\ge1}\sum_{i:b_i\ge k}a_i
          =\sum_i a_i b_i
          =\sum_{k\ge1}\sum_{i:a_i\ge k}b_i=M(\B,\A).
\]
\end{proof}

For a fixed set $\C$ of free tests, let $d(\A\mid\C)$ denote the
same minimum with exactly these free options.

\subsection{Moving marks}
We shall bound the total number of marks by counting what remains
after two colors are merged. The equality case will allow us to
change the numbers of labels available to the marks.
A signed family of objects with $d$ marks colored from a finite
ordered set $J$ has a net count at each vector
$\mathbf m=(m_i)_{i\in J}$ of color multiplicities, $\sum_i m_i=d$.
We call this its array. Each occurrence of a mark can be distinguished.
For $i<j$ distinguish $k$ of the $i$-marks and then merge the colors
$i,j$ into a single color $\bar i$. Retain all marks, including
the distinguished ones, and forget their identities. If $\bar{\mathbf
m}$ denotes the merged vector, the new array is
\[
 (L_{ij,k}U)(\mathbf b)=
 \sum_{\bar{\mathbf m}=\mathbf b}\binom{m_i}{k}U(\mathbf m).
\]
Write $S_i$ for adding a mark of color $i$.
\begin{lemma}[Transport]\label{lem:transport}
Suppose $L_{ij,k}U=0$ whenever $0\le k<e_{ij}$, where $e_{ij}$
are nonnegative integers. Put $e=\sum_{i<j}e_{ij}$.
If $d<e$, then $U=0$. If $d=e$, its counts can be obtained from
one signed multiplicity $c$ on the empty object by making $e_{ij}$
independent choices between adding $i$ with sign $+$ and adding
$j$ with sign $-$, for every $i<j$. In particular, if a mark of
color $i$ can receive any of $x_i$ labels independently, the
decorated net in the equality case is
\begin{equation}\label{eq:transport}
 c\prod_{i<j}(x_i-x_j)^{e_{ij}}.
\end{equation}
\end{lemma}
\begin{proof}
Take a pair $i,j$ with $e_{ij}>0$. Fix all other counts and write
$M=m_i+m_j$. Along the chain $m_i=0,\ldots,M$ the signed sum is
zero. Pair positive copies to negative copies and travel from the
negative member to the positive member along the chain. Each step
from $a$ to $a+1$ records a positive object with $a$ marks of color
$i$ and $M-a-1$ of color $j$. A step in reverse records a negative
one. Interior endpoints cancel, giving a unique array $V$ with
\begin{equation}\label{eq:primitive}
 U=(S_i-S_j)V.
\end{equation}
Indeed the count on each edge is the negative of the partial sum
up to its lower endpoint. In particular a difference of the two
shifts is injective on finite arrays. For $d=0$ the zero sum
already gives $U=0$.

With $k\ge1$ the choices missing the new mark cancel between
the two shifts. For an object of $V$ with $m_i$ marks of color $i$
the survivor count and resulting identity are
\begin{align}
 \binom{m_i+1}{k}-\binom{m_i}{k}
   &=\binom{m_i}{k-1},&
 L_{ij,k}(S_i-S_j)V&=S_{\bar i}L_{ij,k-1}V.
 \label{eq:transportstep}
\end{align}
The extra mark is retained in the merged multiplicity, which accounts
for $S_{\bar i}$. If one indexed the counts by the other colors alone,
this shift would be invisible. Since $S_{\bar i}$ is injective,
$L_{ij,k-1}V=0$ for $1\le k<e_{ij}$.
Take another pair $a<b$ and write a bar for the image of a color
after merging $a,b$. Then $\bar i\ne\bar j$, and
\begin{align*}
 L_{ab,k}U={}&(S_{\bar i}-S_{\bar j})L_{ab,k}V\\
 &+\bigl([i=a]S_{\bar i}-[j=a]S_{\bar j}\bigr)L_{ab,k-1}V,
\end{align*}
with the last term zero for $k=0$. The second line counts choices
using the new mark. Induction on $k$ and injectivity show that
$L_{ab,k}V=0$ for all $k<e_{ab}$. Hence one step reduces $d$ and
$e_{ij}$ by one, leaving every other requirement unchanged.
Iteration proves the claims. Giving the new mark its labels at
each step yields~\eqref{eq:transport}.
\end{proof}

\subsection{Merging positions}
Use the particle tests $\X,\Y$ of Section~\ref{sec:tests} on
$W=\F_\alpha$, with distinct nonnegative integer sizes in each
direction. Write $N=|W|$.
For $c<e$ let $\Hor^{ce}$ use the disjoint swaps of the two cells
in columns $c,e$ of each common row. Choose an exceptional subset
of the swaps and take the indicator of any orbit under all remaining
swaps. Its price is the size of the exceptional subset. The
collection contains singleton tests by excepting every swap.
Define $\Ver^{ij}$ the same way for rows $i<j$ in their common
columns. Any integer count invariant under all but a specified set
of swaps is a signed union of orbit indicators at the corresponding
price, by grouping the words in orbits.

\begin{lemma}[Cost of a merge]\label{lem:merge}
Keep a set $\C$ of free tests fixed independently of the $x_c$.
Any complete list of row tests with these free options has total
row price at least
\begin{equation}\label{eq:rowbound}
 \sum_{c<e} d(\Hor^{ce}\mid\C).
\end{equation}
If it attains this bound at one choice of distinct sizes, the same
list remains complete at every choice of distinct sizes. The analogous
statements hold for column tests and $\Ver^{ij}$.
\end{lemma}
\begin{proof}
Form the signed array of matchings against $W$ before assigning
labels to the marks of the paid tests. Count each placement once
and record the landing column of each mark, even when that column
has label size zero. Keep the free tests unchanged. The array is
nonzero, since assigning the labels independently at the given sizes
recovers the nonzero net of the list.

Merge $c,e$ and distinguish $k$ marks in column $c$. Fix the
identities of these marks and the merged multiplicities separately
in each paid slot. If a slot has $u$ distinguished marks, its
placement count is invariant under all the swaps of $\Hor^{ce}$
except possibly those in rows containing the $u$ specified marks.
Indeed one can swap the landing cells of the particles in any other
such row. The exceptional rows are known from the particles before
placing them. This count therefore expands into orbit tests of
price at most $u$. The total price after expansion is at most $k$.
If $k<d(\Hor^{ce}\mid\C)$ all the resulting boards have net zero.
Summing over the choices fixed above gives the vanishing required
by Lemma~\ref{lem:transport}. The price bound follows. In case of
equality, formula~\eqref{eq:transport} has a nonzero constant, so
all distinct sizes work. The column argument interchanges rows and
columns.
\end{proof}

\begin{lemma}[Swap prices]\label{lem:marg}
For a collection of $l$ disjoint swaps the minimum total price of
its orbit tests is $Nls$. Consequently
\[
 \sum_{c<e}d_0(\Hor^{ce})=Nhs,\qquad
 \sum_{i<j}d_0(\Ver^{ij})=Nvs .
\]
\end{lemma}
\begin{proof}
In a fixed orbit let $m$ of the swaps exchange unequal colors.
Orient each pair and encode a strict inversion on it by $1$.
The orbit consists of all subsets of $[m]$. For each $S\subseteq[m]$
use the test requiring all coordinates of $S$ to be $1$, restricted
to this orbit, at price $|S|$. The list is triangular under inclusion.
Use also the packets
\[
 Z_S=\sum_{U\subseteq S}(-1)^{|S|-|U|}\{U\}.
\]
They are triangular and every cheaper test misses $Z_S$ since
some coordinate of $S$ can be toggled. Taking all orbits gives
a complete list and complete packets. Composition forces every
complete list to pay at least $\sum |S|$, which the indicated tests
attain. The sum counts all strict inversions on the specified edges
over all words. Each edge gives $Ns$.
\end{proof}

\subsection{Thresholds on fillings}\label{sec:signedcost}
\begin{lemma}[Large sizes]\label{prop:upper}
For fixed distinct $y_r$ and $x_c=l^c$ for sufficiently large
integers $l$, all lists $\mathcal L_k$ in~\eqref{eq:lists} are
complete, and
\begin{equation}\label{eq:UB}
 d_k(\X\mid\Y)\le U_k,\qquad d_0(\X)=Nhs,\qquad d_0(\Y)=Nvs .
\end{equation}
\end{lemma}
\begin{proof}
The longest choices in~\eqref{eq:lists} have a nonzero signed count
by Lemmas~\ref{lem:long} and~\ref{lem:columns} and the triangular
rule. If their length is $d>0$, the shorter choices after writing the
strings have absolute net at most their number times $l^{d-1}$.
Thus the longest choices prevail for large $l$, simultaneously for
the at most $v+2$ lists. For $d=0$ the assertion is immediate.
Expanding each $G_g$ into free tests gives the upper bound.
The two end lists give
\[
 Nhs\le d_0(\X)\le\sum_f Q(f)=Nhs,\qquad
 Nvs\le d_0(\Y)\le\sum_f I(f)=Nvs,
\]
where the lower bounds are Lemmas~\ref{lem:merge} and~\ref{lem:marg}.
\end{proof}

\begin{lemma}[The local bound]\label{lem:signedlocal}
The mixed cost of the swaps satisfies
\[
 \sum_{c<e,\ i<j}M(\Hor^{ce},\Ver^{ij})\ge\sum_f Q(f)I(f).
\]
\end{lemma}
\begin{proof}
\para{Components}
Fix $c<e$ and $i<j$. Draw all the swap edges for these two pairs.
Condition on the multiset in each connected component. The remaining
choices form a product, with a uniform filling on each factor.
In every component use a certificate for its two collections of
orbit tests, as in Lemma~\ref{lem:latest}. Multiply the packets
and add their labels. Take the union over all choices of the
component multisets.

This is a certificate for the whole diagram. Indeed completeness
follows from the product and disjoint union rules after
Lemma~\ref{lem:blank}. Each orbit indicator factors on its component
multisets with the price distributed among components. If its price
is less than the sum of the labels, then in one component its
response vanishes. Finally the two sums of labels count strict
inversions on the respective edges by Lemma~\ref{lem:marg}, first
conditionally and then over all fillings. This verifies both
minimum totals.

By~\eqref{eq:cert}, the mixed cost divided by $N$ is the mean of
the product of the sums of the two labels. Between different
components the conditional means multiply. Expanding them as sums
over edges and averaging shows that each such horizontal-vertical
pair contributes $p$. The mixed components are shown in
Figure~\ref{fig:local}.

In a corner with three different colors, take all six permutations
with their signs. This packet has zero response to every test of
price zero on either side, by a swap. Hence at least one unit of
horizontal price is required when vertical tests of price zero
are free. Indeed an entire complete list cannot miss the packet.
Dividing by six and averaging over contents gives a lower bound $r$,
since a strict decreasing triple requires distinct colors.

\para{Squares}
Fix the multiset in a square. Use $H,V$ for its two collections
and $N_0$ for its number of fillings. For $a,b\in\{0,1\}$ let
$\delta_{ab}$ be the least number of additional arbitrary tests
needed to make a complete list from horizontal tests of price
at most $a$ and vertical tests of price at most $b$. In a
minimum-price list with vertical tests of price $\le b$ free,
the number of horizontal tests of price $>a$ is at least
$\delta_{ab}$. Counting a price of two twice gives
\begin{equation}\label{eq:def}
 M(H,V)\ge\delta_{00}+\delta_{01}+\delta_{10}+\delta_{11}.
\end{equation}

Use $d_0,d_2,R,\delta$ from~\eqref{eq:table}. We claim
\begin{equation}\label{eq:delta}
 \delta_{00}\ge N_0-2d_0+1,\qquad
 \delta_{01},\delta_{10}\ge d_2-R,\qquad \delta_{11}\ge\delta.
\end{equation}
For the first bound the $d_0$ top-row indicators and $d_0$
left-column indicators each sum to one. Using all $2d_0$ leaves
a repeated slot in every summand after expressing one indicator
by the others. For the last bound, the alternating packet on four
distinct entries is missed by any test leaving a swap available.

For the middle bound take the $d_2$ vertical orbits of size four
and in each use the alternating packet for both swaps, with signs
$+,-,-,+$. Complete these packets by singleton words, omitting one
word in each of the chosen orbits. This list is complete by the
triangular rule. Every vertical test of price at most one has zero
response on all $d_2$ designated packets. On these packets the
responses to complementary top-row indicators agree, since the
simultaneous vertical swap has positive sign. The sum of all top-row
indicators has zero response as well. Consequently at most $R$
such slots can enter a block with nonzero net against the designated
packets. Indeed equal rows cancel, and using one of each class gives
a relation with multiplicities one or two. Multiplying one row by
its multiplicity and expanding it in the remaining rows makes
every resulting board have a repeated row. Group the matchings by
the slots assigned to the designated packets. Some such block has
nonzero net, so at least $d_2-R$ arbitrary tests are necessary.
Transposition gives the other middle bound.
Combining the four bounds gives
\[
 M(H,V)\ge N_0-2d_0+1+2(d_2-R)+\delta
          =L_\square=N_0(s+4r-p)
\]
conditionally on each multiset. Average and sum the corners and
squares as in Section~\ref{sec:corners}. Lemma~\ref{lem:overlap}
gives the stated lower bound.
\end{proof}

\begin{proposition}[Exact lists]\label{thm:exact}
For any distinct nonnegative sizes in each direction, the list
$\mathcal L_k$ is complete for every $k\ge0$, and
\begin{equation}\label{eq:exact}
 d_k(\X\mid\Y)=U_k,\qquad d_0(\X)=Nhs,\qquad d_0(\Y)=Nvs.
\end{equation}
\end{proposition}
\begin{proof}
Start with the large sizes of Lemma~\ref{prop:upper}. Use
Lemma~\ref{lem:merge} with column tests free below each threshold,
then exchange the collections by Proposition~\ref{prop:cost} and
use the same argument with horizontal swap tests free. This gives
\begin{align}
 \sum_f Q(f)I(f)
   &=\sum_{k\ge1} U_k\ \ge\ M(\X,\Y)
        \ \ge\ \sum_{c<e} M(\Hor^{ce},\Y) \notag\\
   &=\sum_{c<e} M(\Y,\Hor^{ce})
        \ \ge\ \sum_{c<e,\ i<j} M(\Hor^{ce},\Ver^{ij})
        \ \ge\ \sum_f Q(f)I(f).\label{eq:chain}
\end{align}
The last step is Lemma~\ref{lem:signedlocal}. In the first two
inequalities each threshold contributes a nonnegative difference.
Since their sums over $k\ge1$ vanish, we obtain
\begin{equation}\label{eq:fixedk}
 U_k=d_k(\X\mid\Y)=\sum_{c<e}d_k(\Hor^{ce}\mid\Y).
\end{equation}
For $k=0$ use Lemmas~\ref{prop:upper} and~\ref{lem:marg}.
The last quantity in~\eqref{eq:fixedk} is independent of the
$x_c$. Enlarge the free tests of price $<k$ in $\Y$ by the actual
$G_g$ for $I(g)<k$. This does not change any minimum, by the
expansion of Lemma~\ref{lem:columns}. The specific list
$\mathcal L_k$ therefore attains the bound of
Lemma~\ref{lem:merge}. It remains complete for every choice of
distinct $x_c$, in particular for $x_c=c-1$. Expansion and the
same lower bound give~\eqref{eq:exact} at those sizes, as required.
\end{proof}

\subsection{Marked placements on balanced packets}\label{sec:packets}
Specialize to~\eqref{eq:sizes} and $\alpha=\lambda$. Use $p_S,m,g$
from Section~\ref{sec:ballot}. Recall that $N=|\F_\lambda|$.
A permutation of the positions preserves balance and is reversible.
Thus the
$p_S$ may be replaced simultaneously by their images under a
fixed permutation without affecting whether a square response board
has zero net. Indeed expand each new packet by Lemma~\ref{lem:ballot}. In the
expansion of a net all repeated packets cancel, and the remaining
terms are signed copies of the original net. Use the inverse
permutation for the converse.

\begin{lemma}[The marked board]\label{lem:small}
A board of $m$ row particle tests against $(p_S)_{S\in\T_\lambda}$
has zero net if its total price is less than $hg$. In case of
equality, a nonzero net at one set of label sizes remains nonzero
when the sizes are changed arbitrarily, provided sizes within each
row are distinct.
\end{lemma}
\begin{proof}
Use a separate label size for each cell. Form the array before
assigning labels, counting each placement once and coloring each
mark by its landing cell, including cells of label size zero.
For two cells of a row merge their colors and distinguish $k<g$
marks of the first color.
Fix the distinguished marks and the merged counts in every test
separately. At most $k$ tests contain distinguished marks.
Every other resulting count is invariant under interchanging the
two cell positions, by moving the particles with their marks.

Permute all the packets as above, sending positions $1,2$ to
these two positions. There are $g$ packets negated by the swap
because $1,2$ in the same column of a standard tableau contribute
a sign change. An invariant count has zero response on each of
them. Fewer than $g$ remaining slots cannot accommodate these
$g$ packets. The net is therefore zero, also before the permutation.
This holds for every distribution of the distinguished marks
and merged counts, as needed for Lemma~\ref{lem:transport}.
There are $h$ pairs of cells in a row, counted over all rows.
Use $e_{ij}=g$ on these pairs and zero elsewhere. The assertions
now follow from that lemma, including the fact that sizes in
different rows may coincide.
\end{proof}

\begin{proposition}[Marked counts]\label{prop:R}
Both marked response boards on $(p_S)$ have nonzero net. For
a balanced packet $z$ with first row response $T$, every row
particle test of price $<A_\mu(T)$ has zero response on $z$.
The column assertion holds with $\mu'$.
\end{proposition}
\begin{proof}
First take the ordinary particle tests $D_{w(T)}$ in the rows.
Their total price is $hg$. For string labels of
Lemma~\ref{lem:long}, their longest choices on a target word
are a positive multiple of $B_{w(T)}$ when the target is in its
support. The largest word in that support is $w(T)$, whereas
the smallest in $p_S$ is $w(S)$. Order both sets of tableaux
by increasing row word. The longest choices give a triangular
response board with positive diagonal, since on the diagonal
the only common word is $w(T)$. Thus the net is nonzero at large
sizes and, by Lemma~\ref{lem:small}, at~\eqref{eq:sizes}.

Now in each $R_T$ order the chosen subsets, multiplying the slot
by $\prod_i d_i!$. This gives the same particle test except
that labels of the marks of a particle must be distinct.
Use inclusion-exclusion over pairs of marks on the same particle
that receive equal labels. Each nonempty choice of equalities
identifies marks in groups, with one free label per group, and
therefore gives an ordinary particle test of strictly lower price.
In the net of the whole list, every term involving such a reduction
vanishes by Lemma~\ref{lem:small}. Only the ordinary list just
proved complete on the $p_S$ remains. Removing the positive
factorials proves the first row assertion.

Replacing $R_T$ by any row particle test of price $<A_\mu(T)$
likewise gives net zero, since even the largest total price is
now less than $hg$. Apply the blank-slot identity~\eqref{eq:blank}
to the list of tests on the index set $\T_\lambda$ given by
$S\mapsto\resp{R_T}{p_S}$. In expressing the responses of a
particle test of price $a$, only slots with $A_\mu(T)\le a$ can
contribute, after multiplication by the nonzero net. By
Lemma~\ref{lem:ballot} this also holds on every balanced packet,
giving the assertion about the first row response. Transposition
permutes the word positions. The permutation argument at the
beginning of this subsection gives the column assertions.
\end{proof}

\para{The first responses and the bound}
By Lemma~\ref{lem:ballot}, arbitrary signed multiplicities on
$\T_\lambda$ correspond to balanced packets via the $p_S$.
The two complete response boards of Proposition~\ref{prop:R}
detect every nonzero packet, and every first index occurs by
Lemma~\ref{lem:blank}. Lemma~\ref{lem:first} proves that
\eqref{eq:max} defines a permutation. Transposition interchanges
the lists and preserves balance, giving $\pi_{\mu'}=\pi_\mu^{-1}$.

We can also recover the bound~\eqref{eq:bound} by counting
placements. Work on the $m$ targets $S$. Each row placement
determines its word and hence contributes with coefficient
$0,\pm1$ in $p_S$ before the subsets are chosen. There are at most
$\prod_r\mu_r!$ placements and at most $2^h$ subset choices per
placement. Including the transposed bound gives
\[
 |R_V(p_S)|,\ |C_V(p_S)|\le
 C_0=\max\left\{2^h\prod_r\mu_r!,\ 2^v\prod_c\mu'_c!\right\},
 \qquad L=m!C_0^{m-1}.
\]
For a maximum $U$ at $T$ take as
constraints the tests before $R_T$ and those before $C_U$.
Complete a list using as many constraints as possible and singleton
tests for the remaining slots. Each blank packet at a singleton
slot misses every constraint, by maximality. Some such packet is
seen by $R_T$, since otherwise~\eqref{eq:blank} would force $R_T$
to miss the original witness. Its first responses must then be $T,U$.
The blank has at most $(m-1)!C_0^{m-1}$ signed copies at each $S$.
Replacing $S$ by $p_S$ gives a balanced witness with
$|z(f)|\le L$.

\subsection{Recoloring and the perfect matchings}\label{sec:recolors}
Return to arbitrary content $\alpha$. In the incidence relation
$\mathcal R_P$ from Section~\ref{sec:pathspec} every allowed pair
has multiplicity one. It commutes with simultaneous permutations
of positions. Write $\mathcal R_P^\leftarrow$ for the reverse
relation. Pair packets by $\resp{z}{u}=\sum_f z(f)u(f)$.

\begin{lemma}[Recolored packets]\label{lem:Recolor}
The list of packets
\begin{equation}\label{eq:all}
 (\mathcal R_Pp_T:\ \lambda\vdash n,\
      P\in\SSYT(\lambda,\alpha),\ T\in\T_\lambda)
\end{equation}
is complete on $\F_\alpha$.
\end{lemma}
\begin{proof}
By the Robinson--Schensted--Knuth correspondence on words
\cite[Theorem~7.11.5]{Sta}, the list has $N=|\F_\alpha|$ members.
We prove that its response board against itself has nonzero net.

Let $P,Q$ have respective shapes $\lambda,\nu$ and let
$T\in\T_\lambda$. Consider the two steps
$\mathcal R_Q^\leftarrow\mathcal R_Pp_T$.
The final word has content $\nu$. If it has a repeated letter
within a column of $T$, choose the first such pair in a fixed
order and exchange these two positions in the original and
intermediate words. Both recolorings are preserved, the final
word is fixed, and the sign is reversed. Without a repetition,
at most $\sum_c\min(j,\lambda'_c)=\sum_{i\le j}\lambda_i$
final letters can be at most $j$. Thus the result vanishes unless
$\nu\le\lambda$ in dominance order, meaning
$\sum_{i\le j}\nu_i\le\sum_{i\le j}\lambda_i$ for every $j$.

When $\nu=\lambda$, equality for every $j$ forces each column
of height $l$ to use exactly the letters $1,\ldots,l$. All such
words form the support of $p_T$. Permuting positions within a
column carries recoloring histories to histories, changing signs
by the sign of the permutation. Hence
\begin{equation}\label{eq:scalar}
 \mathcal R_Q^\leftarrow\mathcal R_Pp_T=h_{PQ}p_T
\end{equation}
for an integer $h_{PQ}$ independent of $T$. To see the independence,
match the positions of two standard tableaux by the cells of
their common shape.

Put $D_{P,T}=\mathcal R_Pp_T$ and $J_{TS}=\resp{p_T}{p_S}$
when $T,S$ have the same shape. Matching through the intermediate
word gives
\[
 \resp{D_{P,T}}{D_{Q,S}}
 =\resp{\mathcal R_Q^\leftarrow\mathcal R_Pp_T}{p_S}
 =\begin{cases}
    h_{PQ}J_{TS},&\lambda=\nu,\\
    0,&\lambda\ne\nu.
   \end{cases}
\]
For a nonzero count the two directions would require
$\nu\le\lambda$ and $\lambda\le\nu$. This explains the zero block.
Within a shape let $p$ denote the list $(p_T)_T$ and put
$S_0=\{w(T):T\in\T_\lambda\}$. By Lemma~\ref{lem:compose} and
triangularity in the word order,
\[
 \net(J_{TS})=\sum_{|S|=m}\Delta_p(S)^2\ge\Delta_p(S_0)^2=1 .
\]
Fix $T_0\in\T_\lambda$. The triangular selection of targets in
Lemma~\ref{lem:recoltri} shows by the same sum of squares that the
self-response board of $(\mathcal R_Pp_{T_0})_P$ has positive net.
With $d=|\SSYT(\lambda,\alpha)|$, this gives
\[
 0<\net\bigl(\resp{D_{P,T_0}}{D_{Q,T_0}}\bigr)_{P,Q}
    =J_{T_0T_0}^{\,d}\net(h_{PQ})_{P,Q},
 \qquad J_{T_0T_0}=\prod_c\lambda'_c! .
\]

Within each shape, the board with entries
$h_{PQ}\resp{p_T}{p_S}$ is therefore complete by the product
rule after Lemma~\ref{lem:blank}. Combine the disjoint blocks and
apply Lemma~\ref{lem:compose} to the full list against itself.
\end{proof}

\begin{proposition}[Recolored certificate]\label{prop:certificate}
The packets $Z_{P,T}$ with labels $(a_{P,T},b_{P,T})$
of~\eqref{eq:Z} form a certificate for $\X,\Y$.
\end{proposition}
\begin{proof}
In the unique expansions $z_T=\sum_S k_{TS}p_S$, the square
board $(k_{TS})$ has nonzero net. Indeed, forming the responses
of the $R_U$ to $z_T$ through the index $S$ gives a triangular
board with nonzero diagonal, so composition proves the claim.
For every $P$, make the same replacements in~\eqref{eq:all}.
Composition, with one block $(k_{TS})$ per $P$, preserves
completeness.
By Lemma~\ref{lem:pull} a row test of price below $a_{P,T}$ pulls
back to tests of the same price. Each misses $z_T$ by
Proposition~\ref{prop:R}. Likewise a column test of price below
$b_{P,T}$ misses $Z_{P,T}$. This gives~\eqref{eq:blind}.

Standardizing equal letters from left to right preserves the descents
of $f$ and its RSK recording tableau $T$. Thus $f_i>f_{i+1}$ if and
only if $i\in\Des(T)$~\cite[Lemmas~7.11.6 and~7.23.1]{Sta}.
Consequently, as RSK ranges over all words of content $\alpha$,
\begin{align*}
 \sum_{P,T}a_{P,T}
 &=\sum_f\sum_{(r,c)\in\museams}(\mu_r-c)[f_{rc}>f_{r,c+1}]
   =Nhs=d_0(\X),\\
 \sum_{P,T}b_{P,T}
 &=\sum_{P,T}A_{\mu'}(T)=Nvs=d_0(\Y).
\end{align*}
Here the second line permutes $T$ at fixed $P$ and then uses blocks
of lengths $\mu'_c$ in the same word calculation. The last equalities
are~\eqref{eq:exact}. This proves~\eqref{eq:sums}.
\end{proof}

\begin{proof}[Signed proof of Theorem~\ref{thm:path}]
By Proposition~\ref{thm:exact}, Proposition~\ref{prop:certificate}
and Lemma~\ref{lem:compose}, there is a matching of $\mathcal L_k$
to the packets with all responses nonzero.
The $G_g$ with $I(g)<k$ can only go to
packets with $b<k$. These sets have the same size. Indeed, for
the complete list of all $G_g$, a matching to the packets has
$b\le I(g)$ on each edge, and the totals on both sides are $Nvs$.
Thus $I(g)$ and $b$ have the same multiset.

Consequently the remaining slots of $\mathcal L_k$ yield the required
perfect matching $M_k$ in~\eqref{eq:graph}. For \emph{any} perfect
matching of this restricted graph, each edge has $Q(f)\ge a_{P,T}$
by~\eqref{eq:blind}. But
\[
 \sum_{I(f)\ge k}Q(f)=U_k=d_k(\X\mid\Y)
       =\sum_{b_{P,T}\ge k} a_{P,T}
\]
by Propositions~\ref{thm:exact} and~\ref{prop:cost}. Equality
therefore holds on every edge of the chosen perfect matching.
Lemma~\ref{lem:paths} gives the required bijection.
\end{proof}

\subsection{Deterministic choices}\label{sec:deterministic}
The preceding proof works for any witnesses and any perfect
matchings at the prescribed thresholds. We finish by making
deterministic choices of both, without using the bound on witnesses.
Start with the $p_S$ in increasing word order. At each row test
in order choose the first remaining packet $z$ it sees, and set it
aside. For each other remaining packet $u$ replace it by
\begin{equation}\label{eq:cancel}
 \resp{R}{z}u-\resp{R}{u}z
\end{equation}
where $R$ is the current test. A packet already missed can be left
unchanged. Common multiplicities may be divided out. This procedure
cannot get stuck. In the row response board, these replacements
preserve nonzero net by expansion and cancellation of repeated
columns. After the earlier slots are set aside, those earlier tests
miss every remaining packet. Thus a current packet must be seen.
This gives one packet with each row lead.

Process the packets in reverse order of row lead. Whenever the
first column response agrees in location with that of an already
processed packet, cancel it using~\eqref{eq:cancel} with the
column test and the processed packet in place of $R,z$. The row
lead is unchanged and the column lead strictly increases.
The resulting column leads form a permutation. Each is bounded
above by its own maximum, and the maxima form a permutation too.
Consequently all these leads are maximal. In particular the
packets $z_T$ can be constructed using signed copies of words alone.
Any balanced packets realizing the prescribed first responses may
be used. The graph in~\eqref{eq:graph} may depend on this choice,
but the proof applies to every such choice.

To fix the convention, remove common positive factors after each
nontrivial cancellation and leave packets with zero response unchanged.
Order the left vertices by increasing row word and the right vertices
first by decreasing lexicographic order of $\lambda$, then by increasing
lexicographic row order of $P$, and finally by $\prec_\mu$ on $T$.
At each threshold start with the empty matching. Insert the left
vertices in order and flip the first augmenting path found by
breadth-first search, visiting neighbors in order and keeping the
first predecessor of each vertex.

To see that the search succeeds, restrict the perfect matching
of Section~\ref{sec:recolors} to the left vertices inserted so far.
It has one more edge than the current matching. By Berge's
criterion~\cite[Theorem~1]{Ber}, the graph on these vertices and all
right vertices has an augmenting path, necessarily starting at the
new vertex.
These conventions give Example~\ref{ex:path}.

\section{Identification of the filling series}\label{sec:integral}

We deduce the filling formula~\eqref{eq:hhl} from the signed matching
proof of Theorem~\ref{thm:path} in Appendix~\ref{sec:recolors}.
Haglund, Haiman and Loehr~\cite[\S\S3--5]{HHL} obtain symmetry of
the filling series from that of LLT polynomials and prove the two
triangularity conditions by separate involutions. Here both symmetry
in $X$ and the interchange of $q$ and $t$ under conjugation follow
from the bijection. The latter property reduces the proof to one
triangularity condition, for which we use their second
involution~\cite[Lemma~5.2]{HHL}.

Let $P_\mu(X;q,t)$ denote the monic Macdonald symmetric function.
In Macdonald's notation~\cite[Chapter~VI, (8.1), (8.3)]{Mac},
the integral form in~\eqref{eq:K} is
\begin{equation}\label{eq:J}
 c_\mu(q,t)=\prod_{s\in\mu}(1-q^{a(s)}t^{l(s)+1}),\qquad
 J_\mu(X;q,t)=c_\mu(q,t)P_\mu(X;q,t).
\end{equation}
In the English diagram, $a(s)$ and $l(s)$ count the cells strictly
to the right of $s$ in its row and strictly below $s$ in its column.
Brackets denote plethystic substitution, so that
$p_k[X/(1-t)]=p_k[X]/(1-t^k)$.
Thus the normalization of Section~\ref{sec:rule} gives
\begin{equation}\label{eq:modified}
 \HH_\mu[X;q,t]=t^v J_\mu[X/(1-t^{-1});q,t^{-1}],
 \qquad \KK_{\lambda\mu}(q,t)=t^v K_{\lambda\mu}(q,t^{-1}).
\end{equation}

\subsection{Two orientations}
For this section draw a partition $\rho$ in French notation, with
rows numbered from the bottom. A leg counts cells above. Read from
the top row downwards, and from left to right within each row.
An attacking pair is in one row or in consecutive rows with the
upper cell strictly to the right of the lower. For a positive
filling $\sigma$ let a descent be a cell whose entry exceeds the
one directly below. Define
\begin{align*}
 \maj(\sigma)&=\sum_{s\text{ a descent}}(l(s)+1),\\
 \inv(\sigma)&=\#\{\text{attacking pairs decreasing in reading order}\}
                         -\sum_{s\text{ a descent}}a(s),\\
 F_\rho[X;q,t]&=\sum_{\sigma:\rho\to\Z_{>0}}
                      q^{\inv(\sigma)}t^{\maj(\sigma)}X^\sigma,
 \qquad X^\sigma=\prod_{s\in\rho} X_{\sigma(s)} .
\end{align*}
Transpose the English diagram of $\mu$ by sending $(r,c)$ to
row $c$ from the bottom and column $r$ of the French diagram of
$\mu'$. The major index is $Q$. In~\eqref{eq:triple} the first
two terms count attacks in one row and in adjacent rows, and the
last subtracts the arm contribution of a descent. The column-one
comparisons become the bottom-row inversions. Thus $I$ is the
inversion statistic. Summing over the semistandard tableaux
in the bijection of Appendix~\ref{sec:recolors} gives
\begin{equation}\label{eq:F}
 F_{\mu'}[X;t,q]
   =\sum_{\lambda\vdash n}s_\lambda[X]
       \sum_{T\in\T_\lambda}q^{A_\mu(T)}t^{A_{\mu'}(\pi_\mu T)}
   =F_\mu[X;q,t].
\end{equation}
For the last equality apply the first to $\mu'$ with $q$ and $t$
interchanged. In the sum for $\mu'$, put $U=\pi_\mu T$. The inverse
property proved in Appendix~\ref{sec:packets} gives $\pi_{\mu'}U=T$.
Thus the filling series is symmetric in $X$ and the two parameters
are interchanged under conjugation.

\para{A bijection exchanging the two statistics}
Let $\Psi_\mu$ be transposition from French shape $\mu'$ to English
shape $\mu$ followed by~\eqref{eq:path}, with choices fixed for
each shape. Then
\begin{gather*}
 \sigma\ \xmapsto{\ \Psi_\mu\ }\ (P,T)
     \longmapsto (P,\pi_\mu T)
     \ \xmapsto{\ \Psi_{\mu'}^{-1}\ }\ \sigma',\\
 (\inv(\sigma),\maj(\sigma))
     =(A_{\mu'}(\pi_\mu T),A_\mu(T))
     =(\maj(\sigma'),\inv(\sigma')) .
\end{gather*}
The first tableau retains the content. The second equality in
the last line uses $\pi_{\mu'}\pi_\mu T=T$, which also shows that
interchanging the shapes gives the inverse.
Gillespie~\cite[Problem~1.15]{GilSym} asked for a bijection
with these properties. She constructed one for hook
shapes~\cite[Corollary~4.8]{GilSym}. For a bijective proof at
$q=1$ see Gillespie, Kaliszewski and Morse~\cite[Theorem~3.1]{GKM}.
Hawkes~\cite{Haw} and Loehr~\cite{Loe} gave other bijective
proofs for arbitrary shapes.

\subsection{Triangularity}

\begin{proof}[Conclusion of the signed proof of Theorem~\ref{thm:main}]
Our $F_\rho$ is the filling series $C_\rho$ of~\cite[Definition~2.1]{HHL}.
By~\eqref{eq:F} it is symmetric in $X$, so we may apply the
superization rule~\cite[Corollary~2.4.3]{HHLRU} and the
standardization argument of~\cite[\S4, Propositions~4.2 and~4.3]{HHL}.
With the order $<_{2}$ of~\cite[(30)]{HHL} and weights $tX_i$ and
$-X_i$ for $i$ and $\bar i$, respectively, this gives the signed
filling expansion~\cite[(41)]{HHL} of $F_\rho[X(t-1);q,t]$.

By~\cite[Lemma~5.2, (45)]{HHL}, only signed fillings whose entries
in row $i$ have absolute value at least $i$ survive the cancellation.
Thus all entries of absolute value at most $j$ lie in the bottom
$j$ rows. If the monomial $X^\nu$ occurs, with $\nu$ a partition,
then $\nu_1+\cdots+\nu_j\le\rho_1+\cdots+\rho_j$ for every $j$.
Hence, in dominance order,
\[
 F_\rho[X(t-1);q,t]\in
   \Span_{\Q(q,t)}\{m_\nu[X]:\nu\le\rho\}.
\]
Taking $\rho=\mu$ gives (A2) of~\cite[(39)]{HHL}. Applying the
same inclusion to $\mu'$ with the parameters interchanged, we
obtain from~\eqref{eq:F}
\[
 F_\mu[X(q-1);q,t]=F_{\mu'}[X(q-1);t,q]
   \in\Span_{\Q(q,t)}\{m_\nu[X]:\nu\le\mu'\}.
\]
This is (A1). The constant filling with entry $1$ gives
$F_\mu[1;q,t]=1$. Haiman's characterization
\cite[Proposition~2.1.1]{Hai}, in the form~\cite[(4), (39)]{HHL},
now yields $F_\mu[X;q,t]=\HH_\mu[X;q,t]$.

Comparing Schur coefficients in~\eqref{eq:F}
gives~\eqref{eq:tableau-modified}. By~\eqref{eq:modified},
\[
 K_{\lambda\mu}(q,t)=t^v\KK_{\lambda\mu}(q,t^{-1})
   =\sum_{T\in\T_\lambda}
       q^{A_\mu(T)}t^{\,v-A_{\mu'}(\pi_\mu T)} .
\]
Since $A_{\mu'}(U)\le\sum_c\binom{\mu'_c}{2}=v$ for every $U$,
this proves~\eqref{eq:positive} with nonnegative exponents.
\end{proof}

\section*{Acknowledgments}

N.J.\ is partially supported by the Simons Foundation
(No.~\mbox{MP-TSM-00002518}).
N.L.\ is supported by the National Natural Science Foundation of China
(No.~12626701), the Beijing Natural Science Foundation (No.~1264053)
and the Fundamental Research Funds for the Central Universities
(No.~JZ2026HGTS0237).

\section*{Generative AI Disclosure}
ChatGPT is used as an auxiliary tool for mathematical discussions, editorial revision and checks of references.

\renewcommand{\bibliofont}{\linespread{.96}\footnotesize}

\end{document}